%% file: main.tex
\documentclass[11pt,letterpaper,twoside,english]{amsart}

\usepackage{amsmath,amsthm,amssymb}
\usepackage{xcolor}
\usepackage{graphicx}
\usepackage{tikz,tikz-cd}
\usepackage[unicode,hidelinks]{hyperref}
\DeclareTextSymbolDefault{\textsection}{OMS}
\hypersetup{pdftitle={Definability of Kato--Usui spaces and extended period maps},
  pdfauthor={Haohua Deng}}
\ifdefined\pdfgentounicode
  \input{glyphtounicode}
\fi

\ifdefined\XeTeXversion
  \PassOptionsToPackage{backend=bibtex}{biblatex}
\else
  \PassOptionsToPackage{backend=biber}{biblatex}
\fi
\usepackage[style=alphabetic,maxnames=5]{biblatex}
\newtheorem{theorem}{Theorem}[section]
\newtheorem{prop}[theorem]{Proposition}

\newtheorem{lemma}[theorem]{Lemma}
\newtheorem{corollary}[theorem]{Corollary}

\theoremstyle{remark}
\newtheorem{definition}[theorem]{Definition}
\newtheorem{remark}[theorem]{Remark}
\newtheorem{example}[theorem]{Example}

\numberwithin{equation}{section}

\input{macros.tex}

\title{Definability of Kato--Usui spaces\\ and extended period maps}
\author{Haohua Deng}
\date{\today}

\begin{document}

\begin{abstract}
It is well known that pure and mixed Hodge varieties carry natural
definable structures for which period maps of admissible variations
over complex algebraic varieties are definable. We consider Kato--Usui
spaces whose fans consist of the zero cone and finitely many orbits
of rays. Under mild arithmetic hypotheses, we use the strong topology on the underlying locally ringed spaces to glue the structures on the open and boundary
strata into an intrinsic $\bR_{\mathrm{an,exp}}$-definable structure
on the whole Kato--Usui space. We show that the extended period maps are definable
with respect to this structure.
\end{abstract}
\maketitle


\enlargethispage{2pt}
\tableofcontents

\input{sections/sec1-introduction}

\input{sections/sec2-preliminaries-on-logarithmic-hodge-theory}

\input{sections/sec3-definable-structures-on-the-strata}

\input{sections/sec4-fundamental-domains-for-the-space-of-nilpotent-orbits}

\input{sections/sec5-the-definability-result-for-extended-period-maps}

\input{sections/sec6-uniform-estimates-for-nilpotent-orbits-in-siegel-sets}

\input{sections/sec7-a-chart-lemma-for-definable-lac-spaces}

\clearpage
\appendix
\input{sections/sec8-table-of-notation}

\clearpage
\printbibliography

\bigskip

\noindent\textsc{Haohua Deng}\\
Department of Mathematics, Dartmouth College\\
\texttt{haohua.deng@dartmouth.edu}

\end{document}

%% file: macros.tex
\def\bs{\backslash}

\DeclareFontFamily{U}{mathx}{}
\DeclareFontShape{U}{mathx}{m}{n}{<-> mathx10}{}
\DeclareSymbolFont{mathx}{U}{mathx}{m}{n}
\DeclareMathAccent{\widecheck}{\mathord}{mathx}{"71}

\def\a{\alpha}
\def\d{\delta}
\def\e{\varepsilon}

\def\s{\sigma}
\def\z{\zeta}
\def\bC{\mathbb{C}}
\def\bQ{\mathbb{Q}}
\def\bR{\mathbb{R}}
\def\bZ{\mathbb{Z}}

\def\bG{\mathbb{G}}

\def\bfG{\mathbf{G}}
\def\bfP{\mathbf{P}}
\def\bfQ{\mathbf{Q}}
\def\bfU{\mathbf{U}}
\def\bfL{\mathbf{L}}
\def\bfA{\mathbf{A}}
\def\bfM{\mathbf{M}}

\def\cA{\mathcal{A}}
\def\cB{\mathcal{B}}
\def\cU{\mathcal{U}}
\def\cV{\mathcal{V}}
\def\cH{\mathcal{H}}

\def\cF{\mathcal{F}}
\def\cC{\mathcal{C}}
\def\cM{\mathcal{M}}
\def\cE{\mathcal{E}}
\def\cL{\mathcal{L}}
\def\cD{\mathcal{D}}
\def\cU{\mathcal{U}}

\def\cZ{\mathcal{Z}}
\def\cT{\mathcal{T}}

\def\cW{\mathcal{W}}
\def\bi{\mathbf{i}}

\def\fg{\mathfrak{g}}
\def\fF{\mathfrak{F}}
\def\fL{\mathfrak{L}}

\def\fsl{\mathfrak{sl}}

\def\fS{\mathfrak{S}}
\def\tAd{\mathrm{Ad}}

\def\tId{\mathrm{Id}}

\def\tSL{\mathrm{SL}}

\def\tStab{\mathrm{Stab}}

\usepackage[mathscr]{eucal}

\def\sA{\mathscr{A}}
\def\sH{\mathscr{H}}

\def\olB{\overline B}

%% file: sections/sec1-introduction.tex
\section{Introduction}\label{S:sec01}

\subsection{Background}
Period maps, introduced by Griffiths \cite{Gri70}, originate in the study of periods on algebraic varieties. A smooth projective
family over a smooth complex algebraic variety $S$ gives rise, through
its primitive cohomology, to an integral polarized variation of Hodge
structure ($\bZ$-PVHS) and a horizontal period map
$\Phi:S^{\mathrm{an}}\to\Gamma\backslash D$,
where $D$ is the corresponding period domain and $\Gamma$ is an
arithmetic group containing the monodromy group. Two central questions
are the algebraicity of period images and the extension of period maps
across degenerations.

One line of work addresses algebraicity through asymptotic Hodge theory
and o-minimal geometry. The multivariable $\mathrm{SL}_2$-orbit theorem
of Cattani--Kaplan--Schmid \cite{CKS86} was a key ingredient in
Cattani--Deligne--Kaplan's proof of the algebraicity of Hodge loci
\cite{CDK95}. Using Hodge-norm estimates and reduction theory,
Bakker--Klingler--Tsimerman \cite{BKT20,BKT23} constructed natural
semialgebraic structures on arithmetic quotients and proved the
$\mathbb{R}_{\mathrm{an},\exp}$-definability of period maps of polarized
integral variations over smooth algebraic varieties. Together with
Peterzil--Starchenko's definable Chow theorem \cite{PS09}, this gives
a new proof of the Cattani--Deligne--Kaplan theorem.
Bakker--Brunebarbe--Klingler--Tsimerman \cite{BBKT24} extended
definability to admissible variations of graded-polarized integral mixed
Hodge structure. Bakker--Brunebarbe--Tsimerman \cite{BBT22} developed
o-minimal GAGA and proved Griffiths' conjecture on the quasi-projectivity
of period images, together with the ampleness of the Griffiths line bundle.

A parallel line of work seeks proper extensions of period maps that
retain the limiting Hodge data. Building on the nilpotent-orbit and
$\mathrm{SL}_2$-orbit theorems \cite{Sch73,CKS86},
Kato--Usui \cite{KU08} constructed partial compactifications
$\Gamma\backslash D_\Xi$ by adjoining nilpotent orbits and interpreted
them as moduli spaces of polarized logarithmic Hodge structures.
Kato--Nakayama--Usui \cite{KNU13} extended this theory to logarithmic
mixed Hodge structures with polarized graded quotients. These spaces
provide targets for boundary extensions when the local monodromy cones
are compatible with the chosen fan. In general, however, Kato--Usui
spaces are logarithmic manifolds rather than ordinary complex analytic
spaces. This raises the question of extending the o-minimal theory of
period maps to Kato--Usui spaces and their extended period maps.

For a nilpotent cone of dimension one, the boundary stratum is an
arithmetic quotient of a space of nilpotent orbits. The definability
of mixed period maps already enters the study of individual strata
in \cite{DT25}. Here we are concerned with neighborhoods meeting both
the open stratum and a boundary stratum. Even if the two strata have
been given their respective definable structures, one still has to
construct a finite collection of charts which are open for the strong
topology and which induce these structures on the two strata.

For higher-dimensional monodromy cones, the Kato--Usui construction
adjoins nilpotent orbits in several variables. Kato--Nakayama--Usui
\cite[\S2.2.3]{KNU13} allow the fan to be replaced by a \emph{weak fan},
in which two distinct cones may have intersecting relative interiors
only if no single filtration generates nilpotent orbits for both.
In \cite{Den22}, the author constructed a fan for the two-parameter
family of Calabi--Yau threefolds studied by Hosono and Takagi.
Robles and the author \cite[Theorem~1.16]{DR23} proved that every
period map of a $\bZ$-PVHS with neat monodromy over a smooth
quasi-projective surface admits a compatible weak fan for a suitable
compactification of the base. For bases of dimension at least three,
the existence of such a weak fan remains open in general. A separate
open question is whether $\Gamma\backslash D_\Xi$ and the extended
period map are definable for weak fans $\Xi$ containing cones of
dimension greater than one.

\subsection{Definable locally analytically constructible (LAC) spaces}

To study the definability of Kato--Usui spaces and extended period maps,
we adapt the definitions of definable spaces and morphisms given by
van den Dries \cite[Chap.~10]{vdD98} and Bakker--Brunebarbe--Tsimerman
\cite[\S2]{BBT22} to the category of locally analytically constructible
(LAC) spaces.
The strong topology (see Definition~\ref{D:StrongTopology}) on a chart
can be strictly finer than
the subspace topology induced by the ambient analytic space
\cite[\S\S3.1--3.2]{KU08}. We therefore retain the strong topology and
the given structure sheaf and impose definability conditions on the
chart images, the transition maps and the local expressions of morphisms.

\begin{definition}[LAC space]
\label{def:LAC}
A \emph{locally analytically constructible space}, or \emph{LAC space},
is a Hausdorff locally ringed space over $\bC$ admitting
an open atlas
\[
  X=\bigcup_{i\in I}U_i,
  \ \varphi_i:
  (U_i,\mathcal O_X|_{U_i})
  \xrightarrow{\sim}
  (V_i,\mathcal O_{Z_i}|_{V_i})
\]
with local presentations
\[
  V_i\subset S_i\subset Z_i\hookrightarrow\Omega_i
  \subset\mathbb C^{n_i},
  \ \Omega_i\text{ open},
  \ Z_i\text{ closed analytic in }\Omega_i,
\]
satisfying the following conditions.
\begin{enumerate}
\item Locally we have
\[
  S_i=
  \bigcap_{\nu=1}^{m_i}
  \bigl((Z_i\setminus A_{i\nu})\cup B_{i\nu}\bigr),
  \ B_{i\nu}\subset A_{i\nu}\subset Z_i
  \ \text{closed analytic},
\]
as in the definition of analytic constructibility in \cite[\S3.1.4]{KU08}.
\item Endow $S_i$ with the strong topology as a subset of $Z_i$
\cite[Definition~3.1.1]{KU08} and the open subset $V_i\subset S_i$ with the induced topology
$\tau_i$. For each $i\in I$, $\varphi_i:U_i\xrightarrow{\sim}V_i$ is a homeomorphism.
\item For $\iota_i:V_i\hookrightarrow Z_i$ and $j_i:Z_i\hookrightarrow\Omega_i$,
\cite[\S3.2.4]{KU08} gives
\[
  \begin{gathered}
    \mathcal O_{Z_i}|_{V_i}
    =\iota_i^{-1}\mathcal O_{Z_i}
    =(j_i\circ\iota_i)^{-1}(\mathcal O_{\Omega_i}/\mathcal I_{Z_i}),\\
    \varphi_i^\#:\varphi_i^{-1}(\mathcal O_{Z_i}|_{V_i})
    \xrightarrow{\sim}\mathcal O_X|_{U_i}.
  \end{gathered}
\]
\item For $i,j\in I$, put
$V_{ij}:=\varphi_i(U_i\cap U_j)$. Restricting $\varphi_i$ and $\varphi_j$
to $U_i\cap U_j$ gives the isomorphism of locally ringed spaces over $\bC$
\[
  g_{ij}:
  (V_{ij},\tau_i|_{V_{ij}},\mathcal O_{Z_i}|_{V_{ij}})
  \xrightarrow{\sim}
  (V_{ji},\tau_j|_{V_{ji}},\mathcal O_{Z_j}|_{V_{ji}}),
\]
where $g_{ij}:=\varphi_j\circ(\varphi_i|_{U_i\cap U_j})^{-1}$.
\end{enumerate}
\end{definition}
Complex manifolds arise by taking
\[
  V_i=S_i=Z_i=\Omega_i,
\]
in which case the strong topology coincides with the ordinary analytic topology
\cite[\S3.1.1]{KU08}.

Following \cite[Definitions~2.1--2.2]{BBT22}, we require a finite atlas with definable chart images and stratumwise definable transition maps.

\begin{definition}[Definable LAC space]
\label{def:definable-LAC}
Fix an o-minimal expansion $\mathcal R\supset\mathbb R_{\mathrm{an}}$.
A finite atlas $\mathscr A=\{(U_i,\varphi_i)\}_{i\in I}$ on an LAC space
$X$ as in Definition~\ref{def:LAC} is \emph{$\mathcal R$-definable} if
it satisfies (1) and (2) below.
\begin{enumerate}
\item The sets $V_i$ and $V_{ij}$ are $\mathcal R$-definable for all $i,j\in I$.
\item For each transition map $g_{ij}$ of Definition~\ref{def:LAC}~(4),
there exist compatible finite partitions (called stratifications here) by $\mathcal R$-definable locally closed complex
submanifolds,
\[
  V_{ij}=\bigsqcup_{\alpha=1}^{m_{ij}}V_{ij,\alpha},
  \ V_{ji}=\bigsqcup_{\alpha=1}^{m_{ij}}V_{ji,\alpha},
\]
such that
\[
  g_{ij}|_{V_{ij,\alpha}}:
  V_{ij,\alpha}\xrightarrow{\sim}V_{ji,\alpha}
\]
is an $\mathcal R$-definable biholomorphism for every $\alpha$.
\item For two finite $\mathcal R$-definable atlases $\mathscr A,\mathscr A'$ on $X$, set
\[
  \mathscr A\sim\mathscr A'
  \quad\Longleftrightarrow\quad
  \mathscr A\cup\mathscr A'\ \text{satisfies (1) and (2)}.
\]
\end{enumerate}
An \emph{$\mathcal R$-definable LAC space} is an LAC space $X$ equipped
with a finite $\mathcal R$-definable atlas, up to the equivalence in (3).
\end{definition}
Throughout this paper a definable LAC space is a locally ringed space
over $\bC$ with a finite definable atlas, and logarithmic structures
play no role beyond the review in Section~\ref{S:sec02}. Every complex algebraic variety is naturally an $\mathcal R$-definable
LAC space: a finite affine atlas gives charts with
$V_i=S_i=Z_i$ closed algebraic in $\Omega_i=\bC^{n_i}$, and the
transition maps are algebraic.

\begin{definition}[Morphisms of definable LAC spaces]
\label{def:definable-LAC-morphism}
Let $X$ and $Y$ be $\mathcal R$-definable LAC spaces with atlases
$\{\varphi_i:U_i\to V_i\}$ and $\{\varphi'_j:U'_j\to V'_j\}$.
A \emph{morphism of $\mathcal R$-definable LAC spaces} $f:X\to Y$
is a morphism of locally ringed spaces over $\bC$ such that, for all
$i$ and $j$, the set $\varphi_i(U_i\cap f^{-1}(U'_j))\subset V_i$
and the coordinate map below are $\mathcal R$-definable
\[
  \varphi'_j\circ f\circ\varphi_i^{-1}:
  \varphi_i\bigl(U_i\cap f^{-1}(U'_j)\bigr)\longrightarrow V'_j.
\]
\end{definition}

Since the transition maps are definable and the atlases are finite,
this definition is independent of the choice of representative atlases.

\subsection{Main results}

We first recall two results based on the work of Bakker--Brunebarbe--Klingler--Tsimerman
in the notation of Section~\ref{S:sec03}.
Let $D$ be a mixed period domain with weight filtration $W$ and graded
polarizations $\{Q_m\}$, and let $\Gamma$ be an arithmetic subgroup of
the group preserving $W$ and the $Q_m$.

\begin{theorem}[cf.~\cite{BBKT24}, Theorems 6.4 and 4.4]\label{T:RalgdefmanifoldBKT}
\begin{enumerate}
\item Every connected graded-polarizable mixed Hodge variety
$\Gamma_{\bfP}\bs\cD^+$ admits an $\bR_{\mathrm{alg}}$-definable
analytic space structure, functorial for morphisms of mixed Hodge
varieties. On $\Gamma\bs D$ this structure is given componentwise
by the $\mathfrak{sl}_2$-splitting.
\item Let $\cV$ be an admissible graded-polarized $\bZ$-VMHS on a
reduced complex algebraic variety $B$ with monodromy in $\Gamma$.
Then the associated period map
$\Phi:B\to\Gamma\bs D$ is $\bR_{\mathrm{an,exp}}$-definable.
\end{enumerate}
\end{theorem}

When $D$ is pure, Theorem~\ref{T:RalgdefmanifoldBKT} recovers the results
of Bakker--Klingler--Tsimerman \cite{BKT20,BKT23}. For details, see
Section~\ref{S:sec03}.

For the remainder of the introduction, let $D$ be the pure period domain for $(V_\bZ,Q)$ and let $\Gamma\leq G(\bZ)$ be a neat arithmetic subgroup, where $G=\operatorname{Aut}(V_\bQ,Q)$.
By restriction to a stratum we mean the induced atlas on its locally closed chart images with their reduced complex analytic structures. The inverse image of the ambient structure sheaf would retain germs in the normal directions.
\begin{theorem}\label{T:Mainthm1}
    Let $\Xi$ be a fan in $\fg_\bR$ consisting of rational nilpotent cones of dimension at most one, which is strongly compatible with $\Gamma$ and has only finitely many $\tAd_\Gamma$-orbits. 
\begin{enumerate}
\item The Kato--Usui space $\Gamma\bs D_\Xi$ admits the structure of an $\bR_\mathrm{an, exp}$-definable LAC space. 
\item Its restriction to every stratum, including the open stratum
$\Gamma\bs D$, agrees with the extension to $\bR_{\mathrm{an,exp}}$ of the
$\bR_{\mathrm{alg}}$-definable structure of Theorem~\ref{T:RalgdefmanifoldBKT}~(1).
\end{enumerate}
\end{theorem}

Theorem~\ref{T:KUSpaceDef} gives the precise formulation of
Theorem~\ref{T:Mainthm1}. It identifies the definable structure on
each stratum in \eqref{E:KUStrata} and specifies when two atlases
inducing these structures are equivalent.

Let $\olB$ be a smooth projective compactification of a smooth
quasi-projective variety $B$ with simple normal crossings boundary.
For a period map $\Phi:B\rightarrow\Gamma\bs D$, denote by
$B^{\leq 1}\subset\olB$ the union of $B$ and the boundary strata
whose local monodromy cones have dimension at most one. This is a
Zariski open subset of $\olB$.

\begin{theorem}\label{T:MainExtended}
Let $\Phi:B\rightarrow\Gamma\bs D$ be the period map of a $\bZ$-PVHS
on $B$ whose monodromy group is contained in $\Gamma$. Suppose that
$\Xi$ is as in Theorem~\ref{T:Mainthm1} and contains all the
one-dimensional local monodromy cones of $\Phi$ along $\olB\setminus B$.
Then the Kato--Usui extension
\[
 \Phi^{\mathrm{KU}}:B^{\leq 1}\longrightarrow\Gamma\bs D_\Xi
\]
is a morphism of $\bR_{\mathrm{an,exp}}$-definable LAC spaces.
\end{theorem}

In the same arithmetic setting, we state and prove
Theorem~\ref{T:MainExtended} as Theorem~\ref{T:KUMapDef}, with
$\Gamma\bs D_\Xi$ equipped with the canonical definable LAC structure
of Theorem~\ref{T:KUSpaceDef}.

In particular, several irreducible components of $\olB\setminus B$
may meet at a point of $B^{\leq 1}$. When $B$ is a curve, we have
$B^{\leq 1}=\olB$ and obtain the following consequence.

\begin{corollary}\label{T:Mainthm2}
Let $B$ be a smooth quasi-projective curve with smooth projective compactification $\olB$, and let $\Phi: B\rightarrow \Gamma\bs D$ be the period map of a $\bZ$-PVHS on $B$ whose monodromy group is contained in $\Gamma$. Let $\Xi$ be a fan as in Theorem \ref{T:Mainthm1} containing the rays spanned by the nonzero local monodromy logarithms of $\Phi$ at the points of $\olB\setminus B$. Then the Kato--Usui extension $\Phi^{\mathrm{KU}}: \olB\rightarrow \Gamma\bs D_\Xi$ of $\Phi$ is a morphism of $\bR_\mathrm{an, exp}$-definable LAC spaces.
\end{corollary}

Whenever $B^{\leq 1}=\olB$, the closure of $\Phi(B)$ in
$\Gamma\bs D_\Xi$ for the strong topology is therefore a definable
subset. Indeed, it is equal to $\Phi^{\mathrm{KU}}(\olB)$.

\subsection{Outline of the proof}
In Section~\ref{S:sec02} we recall the logarithmic period torsors of
Kato--Usui. In Section~\ref{S:sec03} we describe the definable structure
on each stratum. For a ray $\bR_{>0}N$ we first work with the space
$\cM_N$ of filtrations generating nilpotent orbits and then descend
Schmid's splitting to $\cB(N)=\exp(\bC N)\bs\cM_N$.

In Section~\ref{S:sec04} we construct distinguished neighborhoods in
the period torsor $E_N$. Following the proof of \cite[Theorem~6.12]{DR23}, we apply the comparison theorem of Orr and Schnell \cite[Theorem~1]{OS23} to the reductive quotients of the centralizer and the weight parabolic. This relates the
fundamental sets for $\bR$-split limiting mixed Hodge structures to
Siegel sets of $D$. This gives the finite cover in
Section~\ref{S:sec05}, where we reduce
Theorems~\ref{T:KUSpaceDef} and~\ref{T:KUMapDef} to the construction
of local charts in Proposition~\ref{P:DefLACCharts}.

In Section~\ref{SS:StrongOpenness} we use the one-variable
$\tSL_2$-orbit theorem to prove the uniform estimate needed in
Section~\ref{S:sec04}. We then prove that the distinguished
neighborhoods are strongly open in $E_N$.

Finally, in Section~\ref{S:chart-lemma} we prove the chart lemma
(Theorem~\ref{T:ChartLemma}) and apply it to slices of the
$\bC N$-torsor. It gives a finite cover of each slice by definable
strongly open subsets on which the map to $\Gamma\bs D_\Xi$ is
injective. The horn space also allows us to recover the graph of the
extended period map from its restriction to $B$.

\subsection*{Acknowledgments}
The author thanks Benjamin Bakker and Salim Tayou for fruitful
discussions. The author also benefited from OpenAI's academic
researcher program.

\subsection*{AI disclosure}
This paper grew out of a collaboration between the author and several
large language models. The author chose the problem, developed the
overall framework of the paper, identified definable LAC spaces as the
appropriate category, and formulated the main theorems. The principal
technical ideas behind the proofs are due entirely to the author.
In particular, the author devised the construction of distinguished
neighborhoods, recognized the need for a generalized chart lemma, and
proposed using Schubert cells to construct an atlas on the Kato--Usui
space.

ChatGPT~6 and ChatGPT~6.2-Astra worked out most of the technical
details in Sections~\ref{SS:StrongOpenness} and~\ref{S:chart-lemma}.
The author used Claude Opus~5.5 and Gemini~4 Carbon for extensive
proofreading and stylistic revision. ChatGPT~6.3-Astra prepared the
table of notation in Appendix~\ref{A:Notation}.

The author has thoroughly reviewed and revised the manuscript and
takes full responsibility for its correctness and readability.

%% file: sections/sec2-preliminaries-on-logarithmic-hodge-theory.tex
\section{Preliminaries on Logarithmic Hodge Theory}\label{S:sec02}

\subsection{Pure and mixed polarized Hodge structures}\label{SS:HodgeStructures}

Fix an integral lattice $V_\bZ$ and set
$V_A:=V_\bZ\otimes_\bZ A$ for $A=\bQ,\bR,\bC$. Given a polarization $Q$, a
weight $l$, and Hodge numbers $\{h^{p,q}\}_{p+q=l}$, a $\bZ$-polarized Hodge
structure ($\bZ$-PHS) will be denoted by its Hodge filtration $F$ on
$V_\bC$, or equivalently by its Hodge decomposition
\[
V_\bC=\bigoplus_{p+q=l}V^{p,q},
\ F^k=\bigoplus_{p\geq k}V^{p,l-p}.
\]

\begin{definition}
A $\bZ$-mixed Hodge structure ($\bZ$-MHS) on $V_\bZ$ is a pair
$(W,F)$ consisting of an increasing filtration $W$ on
$V_\bQ$ and a decreasing filtration $F$ on $V_\bC$ such that the
induced filtration on each $\operatorname{Gr}_m^W V_\bQ$ defines a pure Hodge
structure of weight $m$. It is \emph{graded-polarizable} if every
$\operatorname{Gr}_m^W V_\bQ$ is polarizable.
\end{definition}

\begin{definition}[Deligne splitting]\label{D:DeligneSplitting}
The Deligne splitting of a mixed Hodge structure $(W,F)$ is
the unique functorial decomposition
\[
V_\bC=\bigoplus_{p,q}I^{p,q},
\]
characterized by
\[
F^p=\bigoplus_{\substack{a\geq p\\b\in\bZ}}I^{a,b},
\ W_{m,\bC}=\bigoplus_{a+b\leq m}I^{a,b},
\ \overline{I^{p,q}}\equiv I^{q,p}
\pmod{\displaystyle\bigoplus_{a<q,\,b<p}I^{a,b}}.
\]
The mixed Hodge structure is said to split over $\bR$ if
$\overline{I^{p,q}}=I^{q,p}$ for all $p,q$; see \cite[Sec. 2]{CKS86}.
\end{definition}

\begin{definition}[Grading element]\label{D:MHSGradingElement}
Let $(W,F)$ be a mixed Hodge structure with Deligne splitting
$V_\bC=\bigoplus_{p,q}I^{p,q}$. Its associated \emph{grading element} $Y=Y_{(W,F)}$ is the
semisimple endomorphism
\[
Y_{(W,F)}\in\operatorname{End}(V_\bC),
\
Y_{(W,F)}\vert_{I^{p,q}}=(p+q)\tId.
\]
Thus, if $E_m(Y_{(W,F)})$ denotes its $m$-eigenspace, then
\[
W_{m,\bC}=\bigoplus_{j\leq m}E_j(Y_{(W,F)}).
\]
For $A=\bR$ or $\bQ$, the element $Y_{(W,F)}$ is defined over $A$ if and
only if $(W,F)$ splits over $A$, that is, if it is isomorphic over $A$ to the
direct sum of its pure weight-graded pieces.
\end{definition}

\begin{definition}\label{D:GradedPolarizedMHS}
A \emph{graded polarization} of a mixed Hodge structure
$(V_\bZ,W,F)$ is a collection of nondegenerate rational
bilinear forms
\[
Q_m:\operatorname{Gr}_m^W V_\bQ\times
\operatorname{Gr}_m^W V_\bQ\longrightarrow\bQ,
\ m\in\bZ,
\]
such that $Q_m(u,v)=(-1)^mQ_m(v,u)$ and $Q_m$ polarizes the pure Hodge
structure of weight $m$ induced by $F$ on
$\operatorname{Gr}_m^W V_\bQ$. A mixed Hodge structure equipped with such a
collection $\{Q_m\}_{m\in\bZ}$ is called a \emph{graded-polarized mixed Hodge
structure}.
\end{definition}

For the pure period domain $D$, let $G=\operatorname{Aut}(V_\bQ,Q)$ be the corresponding $\bQ$-algebraic automorphism group. Write $\fg:=\operatorname{Lie}(G)$. For a graded-polarized mixed period domain $\cM$ we use the group preserving $W$ and the graded polarizations, denoted by $\bG$.

\begin{definition}\label{D:NpolarizedLMHS}
Fix a polarized lattice $(V_\bZ,Q)$ of weight $l$, and let
$N\in\fg_\bQ$ be a rational nilpotent element. Let $W=W(N)[-l]$ be the monodromy weight filtration centered
at $l$. Let $F\in\check D$, the compact dual of $D$. A triple $(W,F,N)$ is called an
\emph{$N$-polarized limiting mixed Hodge structure} of weight $l$ if:
\begin{enumerate}
\item $(W,F)$ is a mixed Hodge structure;
\item $N(W_m)\subset W_{m-2}$, $N(F^p)\subset F^{p-1}$, and, for every
$j\geq0$, the map
\[
N^j:\operatorname{Gr}_{l+j}^W V_\bQ
\xrightarrow{\sim}
\operatorname{Gr}_{l-j}^W V_\bQ
\]
is an isomorphism;
\item for every $j\geq0$, the primitive subspace
\[
P_{l+j}:=\ker\left(
N^{j+1}:\operatorname{Gr}_{l+j}^W V_\bQ
\longrightarrow\operatorname{Gr}_{l-j-2}^W V_\bQ
\right)
\]
with its induced Hodge structure of weight $l+j$ is polarized by
\[
Q_j^{\mathrm{prim}}(u,v):=Q(u,N^jv).
\]
\end{enumerate}
The primitive polarizations $Q_j^{\mathrm{prim}}$, together with the Lefschetz decomposition,
induce graded polarizations on all the spaces
$\operatorname{Gr}_m^W V_\bQ$; see \cite{CK82,CKS86}.
\end{definition}

\medskip
\noindent\emph{Convention on grading elements.}
Let $(W,F,N)$ be an $N$-polarized limiting mixed Hodge structure of weight
$l$. The grading element $Y_{(W,F)}$ of Definition \ref{D:MHSGradingElement}
acts on $I^{p,q}$ by $p+q$ and does not lie in $\fg_\bC$ unless $l=0$. In this situation
we always replace it by the shifted element
\[
Y:=Y_{(W,F)}-l\cdot\tId,
\]
which acts on $I^{p,q}$ by $p+q-l$, lies in $\fg_\bC$ (in $\fg_\bR$ when
$(W,F)$ splits over $\bR$), and satisfies $[Y,N]=-2N$. The shift changes
neither the adjoint action of the grading element nor its action on
$\check D$, and we still call $Y$ the grading element of $(W,F)$, or of the
nilpotent orbit $(N;F)$.
\medskip

\subsection{Variation of (mixed) Hodge structures and (mixed) period maps}\label{SS:PeriodMaps}

Let $B$ be a smooth quasi-projective variety. We recall the terminology for families of (mixed) Hodge structures varying over $B$.
\begin{definition}
A graded-polarizable variation of mixed Hodge structures ($\bZ$-VMHS) on $B$ consists of an integral local
system $\cV_\bZ$, an increasing filtration $W$ of
$\cV_\bQ$ by local subsystems, and a decreasing filtration
$\cF$ of $\cV_\bZ\otimes\mathcal O_B$ by holomorphic
subbundles, such that each fiber is a mixed Hodge structure,
\[
\nabla\cF^p\subset
\Omega_B^1\otimes\cF^{p-1},
\]
for the Gauss--Manin connection $\nabla$, and every
$\operatorname{Gr}_m^W\cV$ is a $\bZ$-PVHS. In particular, a
$\bZ$-PVHS is the pure case in which the weight filtration is concentrated in
one degree.
\end{definition}

\begin{remark}
Throughout this paper, every $\bZ$-VMHS is assumed to be admissible in the
sense of Kashiwara \cite{Kas86}. This is the standard condition ensuring
well-behaved degenerations, including the existence of relative monodromy
filtrations along boundary strata. All $\bZ$-VMHS coming from algebraic geometry are admissible.
\end{remark}

Now suppose $\olB$ is a smooth projective compactification of $B$ such that
$\olB\setminus B$ is a simple normal crossings divisor, and let
$\cV_\bZ$ be a $\bZ$-PVHS of the fixed type. After identifying a fiber
with $V_\bZ$, let
\[
\rho:\pi_1(B)\longrightarrow G(\bZ)
\]
be its monodromy representation. Let $\Gamma\leq G(\bZ)$ be a neat
arithmetic subgroup containing $\operatorname{im}(\rho)$.
The period map and its $\rho$-equivariant lift to the universal cover
are denoted by
\begin{equation}\label{periodmapgeneralform}
\Phi:B\longrightarrow\Gamma\bs D,
\ \widetilde\Phi:\widetilde B\longrightarrow D.
\end{equation}
Throughout the paper, period maps are denoted by $\Phi$, while
$\varphi,\varphi_0,\varphi',\ldots$ denote base points of $D$.

Near a boundary point, we write the local period map as
\begin{equation}\label{periodmaplocalform}
\Phi:(\Delta^*)^k\times\Delta^{n-k}\longrightarrow\Gamma\bs D.
\end{equation}
We denote the local monodromies by $T_1,\ldots,T_k$. They are quasi-unipotent,
hence unipotent because $\Gamma$ is neat, and we set
$N_j:=\log T_j\in\fg_\bQ$, where
$\fg:=\operatorname{Lie}(G)$. We briefly recall the associated
nilpotent-orbit construction.

Without loss of generality we may suppress the unpunctured coordinates and identify the universal cover of
$(\Delta^*)^k$ with $\mathfrak H^k$ by
$q_j=\exp(2\pi\bi z_j)$. The nilpotent orbit theorem in
\cite[Theorem~(4.12)]{Sch73} gives the following description of the limiting filtration.

\begin{theorem}\label{T:SchmidNilpotentOrbit}
The local monodromy logarithms $N_1,\ldots,N_k$ commute, and the untwisted map
\[
\psi(\mathbf q):=
\exp\!\left(-\sum_{j=1}^k z_jN_j\right)
\widetilde\Phi(\mathbf z)
\]
extends holomorphically to a map $\psi:\Delta^k\to\check D$. Moreover, if
$F:=\psi(0)$, then $N_j F^p\subset F^{p-1}$ for all $j,p$, and
\[
\theta(\mathbf z):=
\exp\!\left(\sum_{j=1}^k z_jN_j\right)F
\]
lies in $D$ whenever $\operatorname{Im}(z_j)\gg0$ for every $j$.
\end{theorem}

Abstracting this geometric construction, we make the following definition.
Throughout this paper, a nilpotent cone is understood to be open in its real
linear span. We denote its closure by $\overline\s$, and $\s_A$
denotes its linear span over $A=\bR,\bC$. We assume that
$\overline\s$ is sharp, i.e., $\overline\s\cap(-\overline\s)=\{0\}$.

\begin{definition}\label{D:NilpotentOrbit}
Let $N_1,\ldots,N_k\in\fg_\bQ$ be commuting nilpotent elements and
let $\s:=\sum_{j=1}^k\bR_{>0}N_j$. For $F\in\check D$, the pair $(\s;F)$ generates a
\emph{$\s$-nilpotent orbit} if
\begin{enumerate}
\item $N(F^p)\subset F^{p-1}$ for every $N\in\s$ and $p\in\bZ$;
\item We have
\[
\exp\!\left(\sum_{j=1}^k z_jN_j\right)F\in D
\]
whenever $\operatorname{Im}(z_j)\gg0$ for every $j$.
\end{enumerate}
We call $\s$ a \emph{nilpotent cone} if and only if its
\emph{polarization locus} is nonempty, i.e.,
\[
\cM_\s:=\{F\in\check D:(\s;F)\text{ generates a }
\s\text{-nilpotent orbit}\}\ne\emptyset.
\]
\end{definition}

\begin{remark}
For the zero cone, $\cM_{\{0\}}=D$.
For $F\in\cM_\s$ and $Z=\exp(\s_\bC)F\subset \check{D}$, we write $(\s; F)$ or $(\s; Z)$ for the $\s$-nilpotent orbit depending on whether the choice of base point $F$ needs to be emphasized.
\end{remark}

The relation with Definition \ref{D:NpolarizedLMHS} is given by the following
classical result; see \cite{CK82,CK89}.

\begin{theorem}\label{T:NilpotentOrbitLMHS}

For a nilpotent cone $\s$, the monodromy weight filtration
$W(N)$ is independent of the choice of $N\in\s$. We denote it by
$W(\s)$. More generally, whenever $W(N)=W(\s)$ is constant for
$N\in\s$, the pair $(\s;F)$ generates a nilpotent orbit if and only if
$(W(\s)[-l],F,N)$ is an $N$-polarized limiting mixed Hodge structure
for every $N\in\s$. For $N\in\fg_\bR$ we read the isomorphisms and
primitive polarizations in Definition \ref{D:NpolarizedLMHS} over $\bR$.
\end{theorem}

\subsection{Kato--Usui's construction}\label{S:KUmainthms}

Given a rational nilpotent cone $\s\subset \fg_\bR$, define
the space of $\s$-nilpotent orbits by
\[
\cB(\s):=\exp(\s_\bC)\bs \cM_\s.
\]
We also define the locus of $\bR$-split limiting mixed Hodge structures as
\[
\cM_{\s,\bR}:=
\{F\in \cM_\s:(W(\s)[-l],F)\text{ is split over }\bR\},
\]
and the corresponding subspace of nilpotent orbits by
\[
\cB_\bR(\s):=
\{Z\in \cB(\s):Z\cap \cM_{\s,\bR}\neq\emptyset\}.
\]
When $\s=\bR_{>0}N$ is one-dimensional, which is the only case used in this paper, we write $\cM_N$, $\cB(N)$, $\cM_{N,\bR}$ and $\cB_\bR(N)$ for these spaces. In this case, by \cite[Sec. 4]{KP16}, after restricting the acting groups to the subgroups preserving the respective components, each connected component of both $\cM_\s$ and $\cB(\s)$ admits a transitive $\cZ(\s)_\bR \cU(\s)_\bC$-action while each connected component of $\cM_{\s,\bR}$ and $\cB_\bR(\s)$ admits a transitive $\cZ(\s)_\bR$-action, where $\cZ(\s)\leq G$ is the centralizer of $\s$ and $\cU(\s)$ is its unipotent radical.

We recall the part of Kato--Usui's construction needed below; see \cite{KU08}.
Let $\Gamma\leq G(\bZ)$ be a neat arithmetic subgroup and let $\Sigma$ be a
collection of open rational nilpotent cones in $\fg_\bR$. For
$\s\in\Sigma$, set
\[
\Gamma(\s):=\Gamma\cap\exp(\overline\s),
\ \Gamma_\s:=\Gamma(\s)^{\mathrm{gp}}.
\]
We assume that $\Sigma$ is strongly compatible with $\Gamma$: it is stable
under $\tAd_\Gamma$, and
\[
\overline\s=\bR_{\geq0}\langle\log\Gamma(\s)\rangle
\ (\s\in\Sigma).
\]

\begin{definition}[\cite{KU08}]\label{D:KUfan}
A collection $\Sigma$ of open rational nilpotent cones is a \emph{fan} if
\begin{enumerate}
    \item $\Sigma$ is closed under taking the relative interiors of faces of the closed cones $\overline\s$, $\s\in\Sigma$;
    \item for any $\s, \tau\in \Sigma$, $\s\cap \tau=\emptyset$ unless $\s=\tau$.
\end{enumerate}
\end{definition}

\begin{definition}\label{D:KatoUsuiSpace}
Following \cite[Sec. 2.5]{KU08}, the \emph{Kato--Usui space of nilpotent
orbits} associated to $\Sigma$ is
\begin{equation}\label{defspaceofnilpotentorbits}
D_\Sigma:=\{(\s;Z):\s\in\Sigma,\ Z\in \cB(\s)\}
=\bigsqcup_{\s\in\Sigma}\cB(\s).
\end{equation}
\end{definition}

The zero cone identifies $D$ with the open stratum of $D_\Sigma$. When $\Sigma$ is a $\Gamma$-strongly compatible fan, the group $\Gamma$ acts on $D_\Sigma$ by
\begin{equation}\label{gammaactiononnilporbit}
\gamma\cdot(\s;Z):=(\tAd_\gamma\s;\gamma Z).
\end{equation}
For $\s\in\Sigma$, we write $D_\s$ for the space associated to the
fan consisting of the open faces of $\overline\s$.

The main results of \cite{KU08} may be summarized as follows.

\begin{theorem}[\cite{KU08}, Thm. A]\label{T:KUmainthmA}
Suppose that $\Gamma$ is neat and that $\Sigma$ is a strongly compatible fan.
Then $\Gamma\bs D_\Sigma$ is a Hausdorff logarithmic manifold, and for
every $\s\in\Sigma$ the natural map
\[
\Gamma_\s\bs D_\s\longrightarrow
\Gamma\bs D_\Sigma
\]
is a local isomorphism in the category of logarithmic manifolds.
\end{theorem}
By \cite[Theorem B]{KU08}, the space $\Gamma\bs D_\Sigma$ is moreover a fine moduli space of polarized logarithmic Hodge structures. Combined with the nilpotent orbit theorem, this gives the extension of period maps \cite[Sec. 4.3]{KU08}. Assuming the settings of Theorem \ref{T:KUmainthmA}, we have:
\begin{theorem}[\cite{KU08}, Thm. B and Thm. 4.3.1]\label{T:KUmainthmB}
Let $B$ be a complex manifold and let $\olB$ be a smooth partial compactification with normal crossings boundary, equipped with the associated log structure. Let
$\Phi:B\to\Gamma\bs D$ be a period map whose local monodromy cones
belong to $\Sigma$. Then $\Phi$ extends uniquely to a morphism of
logarithmic manifolds
\[
\Phi^{\mathrm{KU}}:\olB\longrightarrow\Gamma\bs D_\Sigma.
\]
In particular, if $\olB\setminus B$ is a smooth divisor, then $\Phi$ extends to a morphism of logarithmic manifolds from $\olB$ to the Kato--Usui space attached to the fan of all rational nilpotent cones of dimension at most one \cite[Theorem 4.3.1 (i)]{KU08}.
\end{theorem}
We call $\Phi^{\mathrm{KU}}$ the Kato--Usui extension of $\Phi$. In the setting of Theorem \ref{T:KUmainthmB}, we have the following result.
\begin{theorem}[\cite{Usu06}, \S5]
If $\olB$ is compact, then $\mathrm{Im}(\Phi^{\mathrm{KU}})$ is a compact analytic subspace of $\Gamma\bs D_\Sigma$. If, moreover, $\olB$ is Moishezon, then so is $\mathrm{Im}(\Phi^{\mathrm{KU}})$.
\end{theorem}

\subsection{Logarithmic period torsors}\label{S:KUtorsor}

To better understand the logarithmic manifold structure on $\Gamma\bs D_\Sigma$, we introduce the constructions of logarithmic period torsors following \cite[Chap. 3]{KU08}. These period torsors describe the local structure of Kato--Usui's space near the boundary. Given an open rational nilpotent cone $\s\subset \fg_\bR$, let
\begin{align}
&\mathrm{toric}_{\s}:=\mathrm{Spec}(\bC[\Gamma(\s)^{\vee}])^{\mathrm{an}}\\
\nonumber &\mathrm{torus}_{\s}:=\mathrm{Spec}(\bC[(\Gamma_{\s})^{\vee}])^{\mathrm{an}}
\end{align}
be the toric variety and its dense torus associated to the closed cone
$\overline\s$. For $q\in\mathrm{toric}_\s$, let $\s(q)$ be the
open face of $\overline\s$ corresponding to the torus orbit containing
$q$.\footnote{See, for example,
\cite[Chap. 3]{CLS11}.} Choosing the distinguished point of this
torus orbit as origin, the exponential map identifies $q$ with a class
\[
[q]\in\frac{\s_\bC}
{\s(q)_\bC+\log\Gamma_\s},
\]
and we denote any lift to $\s_\bC$ by $\log_\s q$. We define:
\begin{align}\label{E:KUPeriodTorsorsE}
\widecheck{E}_{\s}&:=\mathrm{toric}_{\s}\times \check{D}\\
\nonumber \widetilde{E}_{\s}&:=\{(q,F)\in \widecheck{E}_{\s} \ | \ NF^p\subset F^{p-1} \ \forall p\in\bZ, \ \forall N\in \s(q)\}\\
\nonumber E_{\s}&:=\{(q,F)\in \widetilde{E}_{\s} \ | \ (\s(q); \exp(\log_\s(q))F) \hbox{ is a } \s(q)-\hbox{nilpotent orbit} \}
\end{align}
We endow $\widetilde{E}_\s$ and $E_\s$ with the strong topology in
$\widecheck{E}_\s$ as in \cite[Definition~3.1.1]{KU08}.
\begin{definition}\label{D:StrongTopology}
    For a subset $X\subset S$ where $S$ is a complex analytic space, define the strong topology on $X$ as follows: It is the finest topology such that for any morphism of complex analytic spaces $f: T\rightarrow S$ with $f(T)\subset X$, the (set-theoretic) map $f: T\rightarrow X$ is continuous.
\end{definition}
Consider the map:
\begin{equation}\label{E:PeriodTorsorMap}
    \Theta_{\s}: E_{\s}\rightarrow \Gamma_{\s}\bs D_{\s}, \ (q, F)\longmapsto [(\s(q); \exp(\log_\s(q))F)]
\end{equation}
 which is the quotient of the action:
\begin{equation}\label{Eqn:torsoraction}
    \s_\bC\times E_{\s}\rightarrow E_{\s}, \ (a, (q,F))\longmapsto (\mathbf{e}(a)q, \exp(-a)F)
\end{equation}
where the map $\mathbf{e}(a)$ is defined by
\begin{equation}
    \mathbf{e}(z\log(\gamma))=\exp(2\pi \bi z)\otimes \gamma\in \mathrm{torus}_{\s}\ (\gamma\in\Gamma_\s).
\end{equation}
We endow $\Gamma_{\s}\bs D_{\s}$ with the quotient topology induced by $\Theta_\s$ and the strong topology on $E_\s$ as a subset of $\widecheck{E}_\s$.
\begin{prop}[\cite{KU08}, Sections 7.1--7.2, and \cite{KNU13}, Theorems 2.5.1 and 2.5.3]
\label{P:KUTorsor}
The space $E_\s$ is strongly open in $\widetilde{E}_\s$.
The map $\Theta_{\s}: E_{\s}\rightarrow \Gamma_{\s}\bs D_{\s}$ as in \eqref{E:PeriodTorsorMap} is a $\s_\bC$-torsor in the category of logarithmic manifolds.
\end{prop}
Let $\Sigma$ be a fan strongly compatible with $\Gamma$ and containing $\s$. There is a natural set-theoretical map
\[
\iota_\s: \Gamma_{\s}\bs D_{\s} \longrightarrow \Gamma\bs D_{\Sigma},
\]
which is not injective in general. The topology on $\Gamma\bs D_{\Sigma}$ is defined by the strongest one such that for every $\s\in \Sigma$ the map $\iota_\s$ is continuous. By \cite[Theorem A]{KU08}, if $\Gamma$ is neat then every $\iota_\s$ is a local isomorphism in the category of logarithmic manifolds.

We consider the one-dimensional nilpotent cone $\s=\bR_{>0}N$. Since $\Gamma$ is arithmetic and $N$ is rational, $\Gamma\cap\exp(\bR N)$ is an infinite cyclic group, and after rescaling $N$ by a positive rational number we may and do assume
\[
\Gamma\cap\exp(\bR N)=\exp(\bZ N).
\]
We call such an $N$ \emph{normalized} with respect to $\Gamma$. In this case we write
\begin{gather*}
\Gamma_N:=\Gamma_\s=\exp(\bZ N),\ D_N:=D_\s=D\sqcup\cB(N),\\
E_N:=E_\s,\ \widetilde{E}_N:=\widetilde{E}_\s,\ 
\Theta_N:=\Theta_\s,\ \iota_N:=\iota_\s .
\end{gather*}
Denote
$\mathrm{toric}_N\simeq\bC$ as the toric variety attached to the closure
$\overline\s=\bR_{\geq0}N$, with coordinate $q$.
Set
\[
\widecheck{E}_N:=\mathrm{toric}_N\times \check{D}\simeq \bC\times\check{D}.
\]
Then the subset $E_N\subset \widecheck{E}_N$ is described by:
\begin{equation}\label{E:KUPeriodTorsorOneDim}
E_N=\{(q,F), \ q\in \bC^*, \ \exp(\frac{\log(q)}{2\pi \bi}N)\cdot F\in D\}\sqcup (\{0\}\times \cM_N)=:E_N^*\sqcup E_N^0.
\end{equation}
Retaining only condition~(1) of Definition~\ref{D:NilpotentOrbit}, we put
\[
 \widecheck{\cM}_N:=\{F\in\check D:NF^p\subset F^{p-1}\text{ for all }p\}.
\]
Applying the definition of the strong topology to
$\{0\}\times\widecheck{\cM}_N\hookrightarrow\widetilde{E}_N$, we see that
$\cM_N$ is open in $\widecheck{\cM}_N$ for the ordinary topology.
The period torsor map \eqref{E:PeriodTorsorMap} reads
\begin{equation}\label{E:1dimtorsormap}
      \begin{gathered}
 \Theta_N(q,F)=[\exp(zN)\cdot F]_{\Gamma_N}\quad (q=e^{2\pi\bi z}\ne 0),\\
 \Theta_N(0,F)=(\bR_{>0}N;\exp(\bC N)\cdot F).
\end{gathered}
\end{equation}
Replacing $z$ by $z+m$ with $m\in\bZ$ leaves the class unchanged since $\exp(mN)\in\Gamma_N$.

%% file: sections/sec3-definable-structures-on-the-strata.tex
\section{Definable structures on the strata}\label{S:sec03}

We recall the definable structure of \cite{BKT20,BKT23} on $\Gamma\bs D$
and apply \cite[Sec.~6]{BBKT24} to the boundary strata. For a ray
generated by $N$ we describe the fundamental sets on $\cM_N$
and their images in
$\cB(N)=\exp(\bC N)\bs\cM_N$.

\subsection{The pure period domain}\label{S:classicalsiegel}

We recall the notation for Siegel sets \cite[\S2.B]{Orr18}.
Let $H$ be a connected reductive $\bQ$-group, $\bfP\leq H$ a minimal
$\bQ$-parabolic subgroup with unipotent radical $\bfU$, and
$K\leq H(\bR)$ a maximal compact subgroup. In the unique real Levi lift
of $\bfP/\bfU$ stable under the Cartan involution of $K$, let
$\bfA$ and $\bfM$ be the lifts of the maximal $\bQ$-split central
torus and of $\bigcap_{\chi\in X^*(\bfP/\bfU)_\bQ}\ker(\chi^2)$,
respectively. Write $P=\bfP(\bR)$, $U=\bfU(\bR)$, $M=\bfM(\bR)$
and $A=\bfA(\bR)^+=\bfA(\bR)^\circ$. The horospherical decomposition is
\[
 H(\bR)=PK=UMAK,\ 
 U\times (M/(M\cap K))\times A\xrightarrow{\sim}H(\bR)/K.
\]

\begin{definition}\label{D:Siegelset}
Let $\Delta$ be the simple roots of $A$ determined by $P$.
A \emph{Siegel set} for the \emph{Siegel triple} $(P,A,K)$ is a set
\[
 \fS=\Omega A_tK,\ 
 A_t=\{a\in A\mid \chi(a)>t\ \text{for all }\chi\in\Delta\},
\]
where $t>0$ and $\Omega$ is a relatively compact open subset of
$UM$ or of $P$.
\end{definition}

If $H$ is disconnected, we use the parabolic and root data of
$H^\circ$ and the full compact factor $K$. Indeed,
$H(\bR)=H^\circ(\bR)K$ and $K\cap H^\circ(\bR)$ is maximal compact
in $H^\circ(\bR)$ by the Cartan decomposition. Here $H^\circ$ denotes
the algebraic identity component and $H(\bR)^\circ$ the real Lie
group identity component.

For $\varphi\in D$ let $K_\varphi\leq G(\bR)$ be the maximal compact
subgroup defined by the Weil operator of $\varphi$. If $\fS\subset G(\bR)$
is a Siegel set with compact factor $K_\varphi$, we call
$\fS\cdot\varphi$ a \emph{Siegel set of $D$}.

One important role of Siegel sets in Hodge theory is to provide estimates for
local period maps, and in particular for nilpotent orbits, near the boundary.
The following theorem was proved in the one-dimensional case in
\cite[Sec. 5]{Sch73}, and in general in \cite[Theorem 1.5]{BKT20}.

\begin{theorem}[\cite{BKT20}, Theorem 1.5]\label{T:BKTmain}
    Let $\Phi:(\Delta^*)^n\to\Gamma\bs D$ be a local period map with lift
    $\widetilde\Phi:\mathfrak H^n\to D$. The local monodromies are
    unipotent as in Section~\ref{SS:PeriodMaps}. For $c,t>0$ put
    \begin{equation}\label{E:PeriodMapStrip}
        \mathfrak{H}^n_{c,t}:=\{\mathbf{z}\in \mathfrak{H}^n \ | \ |\operatorname{Re}(z_j)|\leq c, \ \operatorname{Im}(z_j)\geq t, \ 1\leq j\leq n\}.
    \end{equation}
    Then there exist finitely many Siegel sets
    $\{\fS_k\cdot\varphi_k\subset D\}$ such that
    \begin{equation}\label{eqn:singleperiodmapsiegelset}
        \widetilde{\Phi}(\mathfrak{H}^n_{c,t})
        \subset \bigcup_{k}\fS_k\cdot\varphi_k.
    \end{equation}
    In particular, when $n=1$, the right-hand side of
    \eqref{eqn:singleperiodmapsiegelset} can be replaced by a single set
    $\fS\cdot\varphi\subset D$.
\end{theorem}

Now let $\Gamma\leq G(\bZ)$ be a neat arithmetic subgroup and fix
$\varphi\in D$. By \cite[Theorems 2.2--2.3]{Orr18} and
\cite[Proposition 2.7]{BKT20}, with the compact factor $K_\varphi$
fixed as in \cite[\S1.1]{BKT23}, we may choose an open semialgebraic
Siegel set $\fS\subset G(\bR)$ and a finite set $C\subset G(\bQ)$
such that, for $\mathcal F=C\cdot\fS\cdot\varphi$,
\[
 D=\Gamma\cdot\mathcal F,\ 
 \#\{\gamma\in\Gamma\mid\gamma\mathcal F\cap\mathcal F\ne\emptyset\}<\infty.
\]
Here neatness gives $\Gamma\leq G^\circ(\bQ)$. Thus we may apply
reduction theory to $G^\circ$, multiply on the right by $K_\varphi$
and use $\tStab_{G(\bR)}(\varphi)\leq K_\varphi$.
\begin{theorem}[\cite{BKT20}, Theorem 1.1]\label{T:BKTmain2}
    The space $\Gamma\bs D$ admits an $\bR_{\mathrm{alg}}$-definable
    analytic space structure inherited from the surjective, finite-to-one map
    \[
    C\cdot\fS\cdot\varphi\twoheadrightarrow\Gamma\bs D.
    \]
\end{theorem}
\begin{remark}\label{R:SiegelBasePoint}
    The semialgebraic Siegel sets of $D$ induce a canonical
    $\bR_{\mathrm{alg}}$-definable structure on $\Gamma\bs D$
    independent of the base point $\varphi\in D$. The corresponding
    structure on $\Gamma\bs G(\bR)$ may depend on the choice of
    maximal compact subgroup $K$, see \cite[\S\S1.4--1.6]{BKT23}.
\end{remark}
Combining Theorem~\ref{T:BKTmain2} with \cite[Corollary~2.59]{BBT22}
and \cite[Theorem~1.3]{BKT20}, we obtain the following theorem.
\begin{theorem}\label{T:BKTsummary}
There exist finitely many $\bR_{\mathrm{alg}}$-definable Siegel sets
$\{\fS_k\subset G(\bR)\}$ with Siegel triples
$(P_k,A_k,K_\varphi)$ such that the images of their orbits
$\fS_k\cdot\varphi\subset D$ cover $\Gamma\bs D$ and give, after
restriction to finitely many open semialgebraic subsets on which
the projection is injective, an $\bR_{\mathrm{alg}}$-definable atlas of
$\Gamma\bs D$. With respect to this structure, the period map
$\Phi:B\rightarrow\Gamma\bs D$ of \eqref{periodmapgeneralform} is
$\bR_{\mathrm{an,exp}}$-definable.
\end{theorem}

\subsection{\texorpdfstring{The $\bR$-split retractions}{The R-split retractions}}\label{SS:SplitRetractions}
Let $\cM$ be a mixed period domain of graded-polarized mixed Hodge structures with weight filtration $W$. Write $\bG$ for the group preserving
$W$ and the graded polarizations, and $\cM_\bR$ for the $\bR$-split
locus. We recall two splittings from \cite{CKS86}.

For $F\in\cM$, let $V_\bC=\bigoplus I^{p,q}_{(F,W)}$ be its Deligne
splitting as in Definition \ref{D:DeligneSplitting} and set
\[
\Lambda^{-1,-1}_{(F,W)}
:=\left\{X\in\operatorname{End}(V_\bC):
X(I^{p,q}_{(F,W)})\subset
\bigoplus_{a<p,\,b<q}I^{a,b}_{(F,W)}\right\}.
\]
The following result is \cite[Propositions 2.20 and 2.24]{CKS86}.
\begin{prop}\label{P:DeltaSplitting}
For every real mixed Hodge structure $(W,F)$ there is a
unique element
\[
\d(F,W)\in
\Lambda^{-1,-1}_{(F,W)}\cap\operatorname{End}(V_\bR)
\]
such that $(W,\exp(-\bi\d(F,W))F)$ is split over $\bR$.
The construction is functorial and defines a $\bG(\bR)$-equivariant smooth
semialgebraic retraction
\[
r_\d:\cM\longrightarrow\cM_\bR,\ F\longmapsto \exp(-\bi\d(F,W))F.
\]
In particular, $\d(F,W)$ commutes with all morphisms of mixed Hodge structures.
\end{prop}
We call the map $r_\d$ the $\d$-splitting map. There is a second functorial splitting, which originates in the $\mathrm{SL}_2$-orbit theorem \cite[Sec. 5]{Sch73}, \cite[Sec. 3]{CKS86} and is the one used in \cite{BBKT24}. In the literature it is called the $\mathfrak{sl}_2$-splitting or the canonical splitting; see \cite[(3.31) and (6.60)]{CKS86}, \cite[Sec. 1]{KNU08}, \cite[Theorem 2.18]{BP13} and \cite[Sec. 4]{KPR19}. We will call it Schmid's splitting for the reason that this splitting gives the required approximation of Schmid's nilpotent orbit.
\begin{prop}\label{P:SchmidRealSplitting}
For every real mixed Hodge structure $(W,F)$ there is an element
\[
\z(F,W)\in
\Lambda^{-1,-1}_{(F,W)}\cap\operatorname{End}(V_\bR),
\]
given by universal Lie polynomials in the Hodge components of $\d(F,W)$
relative to $r_\d(F)$ and commuting with all morphisms of mixed Hodge
structures. Its $(-1,-1)$-component vanishes
\cite[\S1.2.3]{KNU11}. We have the following properties.
\begin{enumerate}
  \item The map
\[
r_{\mathrm{Sch}}:\cM\longrightarrow\cM_\bR,\ F\longmapsto \tilde{F}:=\exp(\z(F,W))\exp(-\bi\d(F,W))F
\]
is a $\bG(\bR)$-equivariant smooth semialgebraic retraction \cite[Corollary 3.12]{BBKT24}.
  \item Suppose $(W,F,N)$ is an $N$-polarized limiting mixed Hodge structure. Then so is $(W,\tilde{F},N)$, and there exist $a>0$ and a real analytic map $g: (a,\infty)\rightarrow \operatorname{Aut}(V_\bR,Q)$ satisfying
\[
\exp(\bi yN)F=g(y) \exp(\bi yN)\tilde{F}, \ g(y)=1+\sum_{k\geq 1}g_ky^{-k},
\ g_k\in\ker\bigl((\operatorname{ad}N)^{k+1}\bigr),
\]
where $\operatorname{ad}N$ acts on $\operatorname{End}(V_\bR)$ and the series converges for $y>a$. In particular, $g(y)$ converges to the identity as $y\rightarrow\infty$.
\end{enumerate}
\end{prop}

\begin{remark}\label{R:SchmidSplittingRemarks}
\begin{enumerate}
    \item The condition $\lim_{y\rightarrow\infty}g(y)=\tId$ alone does not characterize $\tilde{F}$. For every $t\in\bR$ there are elements $k(y)$ of the stabilizer of $\exp(\bi yN)\tilde{F}$ with $k(y)\rightarrow\exp(tN)$ as $y\rightarrow\infty$, and then $g'(y):=g(y)k(y)\exp(-tN)$ satisfies
    \[
    \exp(\bi yN)F=g'(y)\exp(\bi yN)\exp(tN)\tilde{F},
    \ \lim_{y\rightarrow\infty}g'(y)=\tId.
    \]
    Indeed, for the $\fsl_2$-triple $(N,Y,N^+)$ of $(N;\tilde F)$ we may take
    \[
      k(y)=\exp\bigl(tN-ty^{-2}N^+\bigr).
    \]
    To see this, $N-N^+$ fixes $\exp(\bi N)\tilde F$ infinitesimally,
    since $\exp(-\bi\operatorname{ad}N)(N-N^+)=-N^+-\bi Y$
    preserves $\tilde F$. Conjugating $\exp((t/y)(N-N^+))$ by
    $\exp(-\frac12\log(y)Y)$ gives $k(y)$.
    This is why $r_{\mathrm{Sch}}$ is defined through the element $\z(F,W)$.
    \item For the $\d$-splitting, put $g_\d(y):=g(y)\exp(\z(F,W))$,
    where $g(y)$ is as in Proposition~\ref{P:SchmidRealSplitting}~(2).
    Since $\z(F,W)$ commutes with $N$ and $g(y)\to\tId$, we have
    \[
    \exp(\bi yN)F=g_\d(y)\exp(\bi yN)r_\d(F),
    \ \lim_{y\to\infty}g_\d(y)=\exp(\z(F,W)).
    \]
    \item According to \cite{GGR14} and \cite{KP14}, for the LMHS $(W,F,N)$ we may define its reduced (or naive) limit as
    \[
    F_\infty:=\lim_{y\rightarrow \infty}\exp(\bi yN)F\in \overline{D}\subset \check{D}.
    \]
    Both $(W,r_{\mathrm{Sch}}(F), N)$ and $(W,r_\d(F), N)$ induce the same reduced limit as $(W,F,N)$, because $\exp(\Lambda^{-1,-1}_{(F,W)})$ preserves each step of the reduced limit,
    \[
    F_\infty^p=\bigoplus_{\substack{a,b\in\bZ\\ b\leq l-p}} I^{a,b}_{(F,W)}.
    \]
    Thus the reduced limit does not distinguish the two splittings. The choice of $r_{\mathrm{Sch}}$ is determined by the universal Lie polynomials for $\z$ in Proposition \ref{P:SchmidRealSplitting}.
\end{enumerate}
\end{remark}

\subsection{Mixed Hodge varieties and nilpotent orbits}
We now turn to the mixed Hodge varieties of
Bakker--Brunebarbe--Klingler--Tsimerman and their application to
spaces of nilpotent orbits.
\subsubsection{Fundamental sets for mixed Hodge varieties}\label{S:generalizedsiegel}

We use the terminology of
\cite[Definitions 6.1--6.2]{BBKT24}.
Let $\bfP$ be a connected linear $\bQ$-group with unipotent radical
$\bfU$ and let $X_{\bfP}$ be a $\bfP(\bR)\bfU(\bC)$-conjugacy class
of homomorphisms $h:\mathbb S_\bC\to\bfP_\bC$, where $\mathbb S$ is
the Deligne torus. The pair $(\bfP,X_{\bfP})$ is a \emph{mixed Hodge
datum} if the projection of $h$ to $\bfP/\bfU$ is defined over $\bR$,
the projection of $t\mapsto h(t,t)$ is defined over $\bQ$, and the
rational mixed Hodge structure induced by $\tAd\circ h$ satisfies
$W_{-1}\operatorname{Lie}\bfP=\operatorname{Lie}\bfU$.
We keep assuming that the mixed Hodge structures are graded-polarizable.

\begin{definition}\label{D:MixedHodgeDomain}
A connected component $\cD^+$ of the space of Hodge filtrations so
obtained is a \emph{mixed Hodge domain}. For an arithmetic subgroup
$\Gamma_{\bfP}\leq\bfP(\bQ)$ preserving $\cD^+$, we call
$\Gamma_{\bfP}\bs\cD^+$ a \emph{mixed Hodge variety}.
\end{definition}

Let $\pi_{\mathrm{gr}}:\bfP\to\bfP/\bfU$ be the quotient map and
let $\cD^+_{\mathrm{quot}}$ be the pure domain of the associated graded.
The projection
\[
 p:\cD^+\longrightarrow\cD^+_{\mathrm{quot}},\quad
 F\longmapsto \operatorname{Gr}F
\]
is equivariant for $\pi_{\mathrm{gr}}$. Let
\[
 \Gamma_{\mathrm{gr}}:=\pi_{\mathrm{gr}}(\Gamma_{\bfP})
 \leq(\bfP/\bfU)(\bQ).
\]

Fix $F_0\in\cD^+_\bR$ and let $\bfL_0\leq\bfP_\bR$ be the Levi
subgroup fixing the grading of $W$ determined by $F_0$. We denote by
\[
 \cD^+_{\mathrm{gr}}:=\bfL_0(\bR)^\circ\cdot F_0\subset\cD^+_\bR
\]
the pure subdomain determined by this grading. The restriction of $p$
identifies $\cD^+_{\mathrm{gr}}$ with $\cD^+_{\mathrm{quot}}$.
The action of $\bfU(\bR)$ gives the identification
\[
 \cD^+_{\mathrm{gr}}\times\bfU(\bR)\overset{\sim}{\longrightarrow}\cD^+_\bR,\ 
 (F,u)\longmapsto u\cdot F.
\]

For a Siegel set $\fS'$ in $(\bfP/\bfU)(\bR)$ and a bounded open
subset $\Omega_U\subset\bfU(\bR)$, we call
\[
 \Omega_U\cdot(\pi_{\mathrm{gr}}|_{\bfL_0})^{-1}(\fS')
 \subset\bfP(\bR)
\]
a \emph{generalized Siegel set} with respect to the Levi lift $\bfL_0$
\cite[\S6.2]{DR23}.

Choose a finite union $\fL^{\mathrm{quot}}$ of open semialgebraic
Siegel sets with a common compact factor such that
$\fL^{\mathrm{quot}}\cdot\operatorname{Gr}F_0$ is a fundamental set
in the sense of \cite[Definition~2.1]{BBKT24} for
$\Gamma_{\mathrm{gr}}$ on $\cD^+_{\mathrm{quot}}$, restricting the
sets to the stabilizer of this component if necessary.
Denote by $\fL$ the union of their lifts to $\bfL_0(\bR)$, so that
\[
 \fL:=(\pi_{\mathrm{gr}}|_{\bfL_0})^{-1}(\fL^{\mathrm{quot}}),\ p(\fL\cdot F_0)=\fL^{\mathrm{quot}}\cdot\operatorname{Gr}F_0.
\]
Take a bounded open semialgebraic fundamental set
$\Omega_U$ for $\Gamma_{\bfP}\cap\bfU(\bQ)$ in $\bfU(\bR)$ and put
\begin{equation}\label{E:FundSetMixPerDomain}
 \fF:=\Omega_U\cdot\fL,\ \fF\cdot F_0=(\fL\cdot F_0)\times\Omega_U.
\end{equation}
We recall the following results of \cite{BBKT24}, together with the
construction of fundamental sets used in their proofs.

\begin{prop}[\cite{BBKT24}, Theorem 6.4, Proposition 6.5 and Lemma 6.6]
\label{P:MixedHodgeVarietyDef}
Schmid's splitting $r_{\mathrm{Sch}}:\cD^+\to\cD^+_\bR$ is a
semialgebraic retraction equivariant for the stabilizer of $\cD^+$
in $\bfP(\bR)$. It commutes with morphisms of mixed Hodge domains.
The sets $\fF\cdot F_0$ and $r_{\mathrm{Sch}}^{-1}(\fF\cdot F_0)$
are semialgebraic fundamental sets on $\cD^+_\bR$ and $\cD^+$,
respectively. The latter induces an $\bR_{\mathrm{alg}}$-definable
analytic structure on $\Gamma_{\bfP}\bs\cD^+$, functorial for
morphisms of mixed Hodge varieties.
\end{prop}

\begin{prop}[\cite{BBKT24}, Propositions 5.2--5.3]\label{P:BBKTmixedLocal}
Let $\widetilde\Phi:\mathfrak H^n\to\cM$ lift the period map of an
admissible graded-polarized $\bZ$-VMHS on $(\Delta^*)^n$ with unipotent
monodromies. On each strip $\mathfrak H^n_{c,t}$ defined in
\eqref{E:PeriodMapStrip}, $\widetilde\Phi$
is $\bR_{\mathrm{an,exp}}$-definable and its image lies in a finite
union of sets $r_{\mathrm{Sch}}^{-1}(\fF_j\cdot F_{0,j})$.
\end{prop}

\begin{remark}
The bound on the splitting coordinates in
Proposition~\ref{P:BBKTmixedLocal} uses Schmid's splitting
\cite[Corollary 2.34]{BP13}.
\end{remark}

The following is \cite[Theorem~4.4]{BBKT24}, whose proof applies equally
to arbitrary arithmetic subgroups containing the monodromy, in view of
\cite[Proposition~2.5]{BBKT24}.

\begin{theorem}\label{T:BBKTmixed}
Let $\Gamma\leq\bG_\bQ$ be an arithmetic subgroup.
Let $B$ be a reduced complex algebraic variety and let $\cV$ be an
admissible graded-polarized $\bZ$-VMHS on $B$ with monodromy in
$\Gamma$. Then its period map $\Phi:B\to\Gamma\bs\cM$ is
$\bR_{\mathrm{an,exp}}$-definable.
\end{theorem}

\subsubsection{\texorpdfstring{The domain of $N$-polarized LMHS}{The domain of N-polarized LMHS}}\label{SS:LMHSDomain}

Fix a one-dimensional nilpotent cone $\s=\bR_{>0}N$ with $N\in\fg_\bQ$.
By Theorem~\ref{T:NilpotentOrbitLMHS}, the space $\cM_N$ of
Section~\ref{S:KUmainthms} is the mixed period domain of $N$-polarized
limiting mixed Hodge structures $(W(N)[-l],F,N)$ with $F\in\check D$.
Since $\exp(\bi yN)$ is polynomial in $y$,
the nilpotent orbit condition is semialgebraic. Thus $\cM_N$ has
finitely many connected components, and over each component, the mixed Hodge numbers are constant.

Let $\cM\supset\cM_N$ denote the disjoint union of the ambient mixed
period domains for the graded Hodge types occurring in $\cM_N$.

\begin{theorem}[Structure of the $N$-LMHS domain]\label{T:NLMHSStructure}
Let $\cZ(N)$ be the centralizer of $N$ in $G$ and $\cU(N)$ its
unipotent radical. Every connected component $\cC\subset\cM_N$ meets
$\cM_{N,\bR}$. If $F_0\in\cC_\bR:=\cC\cap\cM_{N,\bR}$, then
\[
 \cC_\bR=\cZ(N)_\bR^\circ\cdot F_0,\ \cC=\cU(N)_\bC\cdot\cC_\bR.
\]
Both are smooth semialgebraic homogeneous spaces, and $r_{\mathrm{Sch}}$
restricts to a $\cZ(N)_\bR$-equivariant retraction
$\cM_N\to\cM_{N,\bR}$.
\end{theorem}
\begin{proof}
The orbit descriptions follow from \cite[Sec.~4]{KP16}, since the
identity component acts transitively on each connected component.
The last assertion follows from Proposition~\ref{P:SchmidRealSplitting}~(2)
and $\cZ(N)\leq\bG$.
\end{proof}

We now specialize the construction of fundamental sets in
Proposition~\ref{P:MixedHodgeVarietyDef} to the domain $\cM_N$ of
$N$-polarized limiting mixed Hodge structures.
Fix a connected component $\cC\subset\cM_N$ and $F_0\in\cC_\bR$.
Put $Y_0:=Y_{(W,F_0)}-l\cdot\tId$,
where $W=W(N)[-l]$ and $Y_{(W,F_0)}$ is the grading element of
Definition~\ref{D:MHSGradingElement}. The projection
$\pi_N:\cZ(N)\to\cL(N):=\cZ(N)/\cU(N)$ identifies the real Levi
subgroup $\cL(N)_{F_0}:=\cZ(N)_\bR\cap\cZ(Y_0)$ with $\cL(N)_\bR$.
Let $\Gamma_{\cZ(N)}\leq\cZ(N)_\bQ$ be a neat arithmetic subgroup and let
$\Gamma_\cC$ be the stabilizer of $\cC$ in $\Gamma_{\cZ(N)}$.

Set $\Gamma_\cC^+:=\Gamma_\cC\cap\cZ(N)_\bR^\circ$. Choose a bounded
open semialgebraic fundamental set $\Omega_N\subset\cU(N)_\bR$ for
$\Gamma_{\cU(N)}:=\Gamma_{\cZ(N)}\cap\cU(N)_\bQ$. Choose a fundamental set
\[
 \fL_N^{\mathrm{quot}}=\bigcup_{i=1}^{s_N}\fS_{N,i}^{\mathrm{quot}}
 \subset\cL(N)_\bR^\circ
\]
for $\pi_N(\Gamma_\cC^+)$, where the $\fS_{N,i}^{\mathrm{quot}}$ are
open semialgebraic Siegel sets restricted to the real identity component.
For $1\leq i\leq s_N$, let
\[
 \fS_{N,i}:=\left(\pi_N|_{\cL(N)_{F_0}^\circ}\right)^{-1}
 (\fS_{N,i}^{\mathrm{quot}}).
\]
As in \eqref{E:FundSetMixPerDomain}, put
\begin{equation}\label{E:FundSetNLMHS}
 \fL_N:=\bigcup_{i=1}^{s_N}\fS_{N,i}\subset\cL(N)_{F_0}^\circ,\ \fF_N:=\Omega_N\cdot\fL_N.
\end{equation}
The common maximal compact factor of the lifted Siegel sets before
restriction is obtained by intersecting $K_{\exp(\bi N)F_0}$ with
the Levi lift of $\cL(N)^\circ$. We take both $\Omega_N$ and $\fL_N$
to contain the identity.

To apply Proposition~\ref{P:MixedHodgeVarietyDef}, let $h_F(z_1,z_2)$
act by $z_1^pz_2^q$ on $I^{p,q}_{(F,W)}$. Since $N$ is of type
$(-1,-1)$ and $Q:V\otimes V\to\bQ(-l)$ is a morphism of mixed
Hodge structures, $g=h_F(z_1,z_2)$ satisfies
\[
 gNg^{-1}=\mu^{-1}N,\ Q(gu,gv)=\mu^l Q(u,v),\ \mu=z_1z_2.
\]
Let $\widetilde{\cZ}(N)$ be the $\bQ$-group of $g\in\mathrm{GL}(V_\bQ)$
satisfying the first two equalities for some $\mu=\mu(g)$.
The character $\mu$ has kernel $\cZ(N)$. Write
$\bfP=\widetilde{\cZ}(N)^\circ$ and let $X_{N,\cC}$ be the
$\bfP(\bR)\cU(N)_\bC$-conjugacy class of $h_{F_0}$.

\begin{corollary}\label{P:LMHSHodgeVarietyDef}
The quotient $\Gamma_\cC\bs\cC$ is a connected graded-polarizable
mixed Hodge variety for $(\bfP,X_{N,\cC})$. Choose one representative
$\cC$ of each $\Gamma_{\cZ(N)}$-orbit of components and write
$E_\cC:=\fF_N\cdot F_0\subset\cC_\bR$ as in \eqref{E:FundSetNLMHS}
on each such component. Then
\[
 \cE_N:=\bigcup_{\cC} E_\cC,\qquad r_{\mathrm{Sch}}^{-1}(\cE_N)
\]
are semialgebraic fundamental sets for $\Gamma_{\cZ(N)}$ on $\cM_{N,\bR}$ and $\cM_N$,
respectively. The latter induces the $\bR_{\mathrm{alg}}$-definable
analytic structure of Proposition~\ref{P:MixedHodgeVarietyDef}
on $\Gamma_{\cZ(N)}\bs\cM_N$.
\end{corollary}
\begin{proof}
The kernel of the action of $\bfP$ on $\operatorname{Gr}^W V_\bQ$
is unipotent, hence contained in $\ker\mu=\cZ(N)$, and by
\cite[\S2.3, after (2.14)]{DR23} it is $\cU(N)$. Thus
$R_u(\bfP)=\cU(N)$ and $W_{-1}\operatorname{Lie}\bfP=\operatorname{Lie}\cU(N)$.
Since $F_0$ is $\bR$-split, $h_{F_0}$ is real, and its weight
cocharacter is rational modulo $\cU(N)$ as it acts by $t^k$ on
$\operatorname{Gr}_k^W$. Since $h_{F_0}(t,t)$ fixes $F_0$ and has multiplier
$t^2$, Theorem~\ref{T:NLMHSStructure} gives
$\bfP(\bR)^\circ\cU(N)_\bC\cdot F_0=\cC$.
Neatness gives $\Gamma_\cC\leq\bfP(\bQ)$, and $\Gamma_\cC$ is
arithmetic in $\bfP$ since $[\Gamma_{\cZ(N)}:\Gamma_\cC]<\infty$
and $\mu$ has finite image on arithmetic subgroups.
Under the splitting determined by $F_0$, we have
$E_\cC=(\fL_N\cdot F_0)\times\Omega_N$ as in
\eqref{E:FundSetMixPerDomain}. Its $\Gamma_\cC^+$-translates cover
$\cC_\bR$. By \cite[Lemma~2.20~(iv)]{DR23}, the stabilizer of $F_0$
in $(\cZ(N)^\circ)_\bR$ lies in the common compact factor of the
lifted Siegel sets before restriction to the real identity component.
Since these sets use the same Levi lift, finite overlap under
$\Gamma_\cC$ follows from \cite[Lemma~6.10~(1)]{DR23}, even after
enlarging $\Omega_N$ to any bounded open semialgebraic subset of
$\cU(N)_\bR$. Proposition~\ref{P:MixedHodgeVarietyDef}
now applies on each component.
\end{proof}

\subsubsection{The space of nilpotent orbits}\label{SS:OrbitQuotient}

Put $\bfA=\exp(\mathbb G_aN)$. Since $\bfP$ normalizes $\bfA\leq\cU(N)$,
we have the quotient of mixed Hodge data
\begin{equation}\label{E:QuotientHodgeData}
 \phi:(\bfP,X_{N,\cC})\longrightarrow
 (\bfP',X')=(\bfP/\bfA,\phi\circ X_{N,\cC})
\end{equation}
of \cite[Sec.~5.1]{GK24}. The multiplier on $\widetilde{\cZ}(N)/\bfA$
has kernel $\cZ(N)/\bfA$, and
$\bfP'=(\widetilde{\cZ}(N)/\bfA)^\circ$. The reductive quotient of $\bfP'$ is unchanged
and its unipotent radical is $\cU(N)/\bfA$. The quotient datum is
graded-polarizable since any representation of $\bfP'$ pulls back
to one of $\bfP$.

\begin{lemma}[Descent to nilpotent orbits]\label{L:DescentNilpOrbits}
Assume that $\Gamma_{\cZ(N)}\cap\exp(\bR N)=\exp(\bZ N)$, and let
$\pi:\cM_N\to\cB(N)$ be the projection.
\begin{enumerate}
    \item For every $F\in\cM_N$ and $c\in\bC$,
    \[
    r_{\mathrm{Sch}}(\exp(cN)F)=\exp(\operatorname{Re}(c)N)\cdot r_{\mathrm{Sch}}(F).
    \]
    Consequently $r_{\mathrm{Sch}}$ descends to a $\cZ(N)_\bR$-equivariant retraction $r_{\cB}:\cB(N)\to\cB_\bR(N)$, and $\pi(r_{\mathrm{Sch}}^{-1}(\mathcal E))=r_{\cB}^{-1}(\pi(\mathcal E))$ for every subset $\mathcal E\subset\cM_{N,\bR}$.
    \item The image $\pi(\cC)$ is the connected mixed Hodge domain
    of $(\bfP',X')$ through the image of $F_0$.
    The group $\Gamma_{\cZ(N)}/\exp(\bZ N)$ acts freely and properly
    discontinuously on the semialgebraic complex manifold $\cB(N)$
    with semialgebraic fundamental set
    $\pi(r_{\mathrm{Sch}}^{-1}(\cE_N))$.
    \item Consequently, $\Gamma_{\cZ(N)}\bs\cB(N)$ carries an $\bR_{\mathrm{alg}}$-definable analytic structure for which the projection
    \[
    \Gamma_{\cZ(N)}\bs\cM_N\longrightarrow\Gamma_{\cZ(N)}\bs\cB(N)
    \]
    is $\bR_{\mathrm{alg}}$-definable. On each connected component it is the structure of Proposition~\ref{P:MixedHodgeVarietyDef} for the quotient datum.
\end{enumerate}
\end{lemma}
\begin{proof}
(1) Write $c=a+\bi b$ with $a,b\in\bR$. For $b=0$, since
$\exp(aN)\in\cZ(N)_\bR$, Theorem~\ref{T:NLMHSStructure} gives
\[
 r_{\mathrm{Sch}}(\exp(aN)F)=\exp(aN)\cdot r_{\mathrm{Sch}}(F).
\]
Applying this identity to $\exp(\bi bN)F$, we are reduced to the case
$a=0$. Put $\hat F=r_\d(F)$ and $\d=\d(F,W)$. Since $N$ commutes
with $\d$ and has type $(-1,-1)$ for $\hat F$, we have
\[
 \exp(\bi bN)F=\exp\bigl(\bi(\d+bN)\bigr)\hat F.
\]
By uniqueness in Proposition~\ref{P:DeltaSplitting},
$\hat F$ is unchanged and $\d$ is replaced by $\d+bN$. Comparing
types in $[N,\d]=0$ gives $[N,\d^{p,q}]=0$ for every component
relative to $\hat F$. Hence replacing $\d$ by $\d+bN$ leaves all
brackets in the Lie polynomials for $\z$ unchanged. The only linear
term that could change has type $(-1,-1)$, and
$\z^{-1,-1}=0$ by Proposition~\ref{P:SchmidRealSplitting}.
Thus $r_{\mathrm{Sch}}(\exp(\bi bN)F)=r_{\mathrm{Sch}}(F)$, proving
the formula.

(2) Let $p:\cC\to\cD'$ be the map of connected domains
induced by $\phi$ in \eqref{E:QuotientHodgeData}. Since
$\ker\phi=\bfA\leq\cU(N)$, $p$ is surjective and, as in the proof of
\cite[Proposition~5.1~(ii)]{GK24},
\[
 p^{-1}(p(F))=\bfA(\bC)\cdot F=\exp(\bC N)\cdot F
 \ \text{for all } F\in\cC.
\]
Thus $p$ identifies $\pi(\cC)$ with $\cD'$. By normalization,
$\phi(\Gamma_\cC)=\Gamma_\cC/\exp(\bZ N)$. This subgroup of $\bfP'$
is arithmetic by \cite[Remark~8.11]{Bor19} and neat since every
rational representation of $\bfP'$ pulls back to one of $\bfP$.

The translates of $\pi(E_\cC)$ cover $\pi(\cC_\bR)$. To check finite
overlap, suppose $\pi(\gamma x)=\pi(y)$ for $x,y\in E_\cC$ and
$\gamma\in\Gamma_\cC$. Since $\gamma x$ and $y$ are $\bR$-split,
(1) gives $\gamma x=\exp(aN)y$ for some $a\in\bR$. The representative
$\gamma'=\exp(-\lfloor a\rfloor N)\gamma$ of the same coset satisfies
\[
 \gamma' E_\cC\cap\exp([0,1]N)E_\cC\ne\varnothing.
\]
Replacing $\Omega_N$ by $\exp([0,1]N)\Omega_N$ enlarges only the
bounded unipotent factor. Thus only finitely many such $\gamma'$ occur
by the proof of Corollary~\ref{P:LMHSHodgeVarietyDef}.

Taking the union over the component representatives and applying (1)
gives the open semialgebraic fundamental set
\[
 r_\cB^{-1}(\pi(\cE_N))=\pi(r_{\mathrm{Sch}}^{-1}(\cE_N)).
\]
The action is therefore properly discontinuous
\cite[Remark~2.2]{BBKT24}, and the finite stabilizers are trivial
by neatness.

(3) Apply Proposition~\ref{P:MixedHodgeVarietyDef} to $\phi$ on each
component. By (1) the induced splitting on $\pi(\cC)$ is $r_\cB$.
\end{proof}

Finally, the first assertion of the following lemma is a special case of
\cite[Theorem~6.4]{BBKT24}, which establishes the definability of
morphisms between mixed Hodge varieties.

\begin{lemma}[Comparison with \cite{BBKT24}]\label{L:CompareBBKT}
Let $\Gamma_{\bG}\leq\bG_\bQ$ be an arithmetic subgroup containing
$\Gamma_{\cZ(N)}$. Then the natural map
\[
j:\Gamma_{\cZ(N)}\bs\cM_N\longrightarrow\Gamma_{\bG}\bs\cM
\]
is holomorphic and $\bR_{\mathrm{alg}}$-definable for the structures of
Corollary~\ref{P:LMHSHodgeVarietyDef} and \cite[Definition~3.14]{BBKT24}, respectively.
The fibers of $j$ are finite. Moreover, $j$
is locally injective if $\Gamma_{\bG}$ is torsion-free.
\end{lemma}
\begin{proof}
Let $\widetilde{\bG}$ be the group preserving $W$ and acting on each $\operatorname{Gr}_k^W$
by similitudes of multiplier $\nu^k$ for a common $\nu$.
For $g\in\bfP$, put $\mu=\mu(g)$. For $u,v\in P_{l+s}$, we have
\[
 Q_s^{\mathrm{prim}}(gu,gv)=\mu^{l+s}Q_s^{\mathrm{prim}}(u,v),\ gN^r=\mu^{-r}N^rg.
\]
Therefore, by Definition~\ref{D:NpolarizedLMHS}, the multiplier on $N^rP_{l+s}\subset\operatorname{Gr}_k^W$
is $\mu^{l+s-2r}=\mu^k$. Hence $\bfP\hookrightarrow\widetilde{\bG}^\circ$
induces a morphism of mixed Hodge data compatible with the inclusion
$\Gamma_{\cZ(N)}\leq\Gamma_{\bG}$. Working componentwise and passing
to arithmetic subgroups of finite index when necessary, we obtain a
morphism of connected mixed Hodge varieties in the sense of
\cite[Definition~6.2~(3)]{BBKT24}. The first assertion follows from
\cite[Theorem~6.4, Proposition~2.5 and Remark~6.3]{BBKT24}.

Each fiber of $j$ is represented by points of a single $\Gamma_{\bG}$-orbit,
hence is countable and therefore finite by definability.
If $\Gamma_{\bG}$ is torsion-free, it acts freely and properly on
$\cM$ by \cite[Corollary~3.8]{BBKT24}, so $j$ is locally injective.
\end{proof}

%% file: sections/sec4-fundamental-domains-for-the-space-of-nilpotent-orbits.tex
\section{Fundamental domains for the space of nilpotent orbits}\label{S:sec04}

In this section we construct a family of distinguished neighborhoods
$T(0;N,F_0)\subset E_N$ of $(0,F_0)\in E_N$ in the logarithmic period torsors introduced in
Section~\ref{S:KUtorsor}. Our main goal is to establish their asymptotic
Siegel properties. More precisely, we show that finitely many such
neighborhoods can be chosen so that their boundary parts together give
the fundamental set of Section~\ref{S:sec03} for the corresponding
component of $\cM_N$, while the image of each open part under
$\Theta_N$ is contained in the image of a Siegel set of $D$. Every
distinguished neighborhood is open in $E_N$ for the strong topology.

Throughout this section, $\Gamma\leq G(\bZ)$ is a neat arithmetic subgroup and $\Gamma_{\cZ(N)}:=\Gamma\cap\cZ(N)$. For $N\ne0$, we assume that $N\in\fg_\bQ$ generates a one-dimensional nilpotent cone and is normalized with respect to $\Gamma$ as in Section \ref{S:KUtorsor}, that is, $\Gamma\cap\exp(\bR N)=\exp(\bZ N)$. In the discussion of Siegel triples we also write $\bfG$ for the algebraic group $\operatorname{Aut}(V_\bQ,Q)$ and $G$ for its real points.

\subsection{Adaptive Siegel sets}\label{SS:Adaptive}

Given a $1$-dimensional nilpotent orbit $(N;F)$, we review the construction in \cite[Sec. 5]{Sch73} of a Siegel set associated to $(N;F)$, which we will call an $(N;F)$-adaptive Siegel set.

Let $(N;\tilde{F})$ be the $\tSL_2$-orbit\footnote{In one variable,
$Z\in\cB(N)$ admits an $\tSL_2$-orbit representative if and only if
$Z\cap\cM_{N,\bR}\neq\emptyset$ \cite[(3.12)]{KPR19}. In several variables,
the existence of an $\bR$-split representative does not suffice, since
$N_1,\ldots,N_k$ need not extend to pairwise commuting
$\mathfrak{sl}_2$-triples (cf.\ \cite[\S3.3]{KPR19}).}
associated to $(N;F)$ via Proposition \ref{P:SchmidRealSplitting} and the splitting map $r_{\mathrm{Sch}}$, and let $Y\in \fg_\bR$ be the grading element of $(N;\tilde{F})$, normalized by the convention following Definition \ref{D:NpolarizedLMHS}. Let $\bfP_W\leq \bfG$ (with $P_W:=\bfP_W(\bR)$) be the $\bQ$-parabolic subgroup stabilizing the weight filtration $W=W(N)[-l]$. Its Lie algebra is the sum of the $\mathrm{ad}_Y$-eigenspaces with non-positive eigenvalues. Let $(P,A,K)$ be a Siegel triple of $G$ as in Definition~\ref{D:Siegelset}.

\begin{definition}\label{D:AdaptiveSiegel}
 A Siegel triple $(P, A, K)$ is said to be $(N;F)$-adaptive if:
      \begin{enumerate}
            \item $K=K_{\exp(\bi N)\tilde F}$ is the maximal compact subgroup defined by the Weil operator of $\exp(\bi N)\tilde F\in D$;
            \item $A\leq G$ contains $\exp(\bR Y)$ (equivalently, $\exp(Y)\in A$);
            \item $P\leq P_W$; equivalently, $\mathfrak{P}:=\mathrm{Lie}(P)$ is contained in the sum of the $\mathrm{ad}_Y$-eigenspaces with non-positive eigenvalues.
      \end{enumerate}
      In this case, we also call a Siegel set $\fS\subset G$ or $\fS\cdot (\exp(\bi N))\tilde{F}\subset D$ an $(N;F)$-adaptive Siegel set.
\end{definition}

Such triples always exist and correspond to Siegel triples of the reductive $\bQ$-quotient $\bfL_W:=\bfP_W/\bfU_W$, where $\bfU_W:=R_u(\bfP_W)$ and $\pi_W:\bfP_W\to\bfL_W$ is the projection. Indeed, the image $\overline{Y}$ of $Y$ in $\operatorname{Lie}(\bfL_W)$ acts on $\operatorname{Gr}_m^W V_\bQ$ as $(m-l)\tId$, hence lies in the $\bQ$-split center of $\operatorname{Lie}(\bfL_W)$, while the Cartan involution $\theta_K$ of $K=K_{\exp(\bi N)\tilde{F}}$ satisfies $\theta_K(Y)=-Y$ and therefore stabilizes the $\bR$-Levi lift $L_{W,\tilde{F}}:=\cZ_{G(\bR)}(Y)$ of $L_W:=\bfL_W(\bR)$, with maximal compact subgroup $K_W:=K\cap L_{W,\tilde{F}}$. For any Siegel triple $(P_L,A,K_W)$ of $\bfL_W$ lifted to $L_{W,\tilde{F}}$, the $\theta_K$-stable torus $A\leq L_{W,\tilde{F}}$ lifts the maximal $\bQ$-split torus of $\bfP_L/R_u(\bfP_L)$ and hence contains the central $\bQ$-split one-parameter subgroup $\exp(\bR Y)$, so $(\pi_W^{-1}(P_L),A,K)$ is an $(N;F)$-adaptive Siegel triple of $G$ (cf.\ \cite[\S\S III.1.9, III.1.16]{BJ06book}).

For an $(N;F)$-adaptive Siegel triple $(P,A,K)$, we recall Schmid's
Lemma~(5.25) with the normalization $o=\exp(\bi N)\tilde F$ and
$g(\infty)=1$ of \cite[Theorem~(5.13)(h)]{Sch73}
(cf.\ Proposition~\ref{P:SchmidRealSplitting}~(2)).
Since $Y\in\operatorname{Lie}(A)$ and $\bfU_W(\bR)\leq U$, an Iwasawa
decomposition of $M$ refines $UMAK$ to an Iwasawa decomposition of $G$
satisfying \cite[(9.67)]{Sch73}. Regrouping the $M$-factors in
\cite[Lemma~(9.68)]{Sch73} gives the following statement.
\begin{lemma}\label{L:SchmidComponent}
There exists $y_0>0$ such that for any $y>y_0$, we may write:
\begin{equation}\label{E:SchmidComponent}
      \exp(\bi yN)\cdot F=u(y)m(y)a(y)k(y)\cdot (\exp(\bi N)\cdot\tilde{F})
\end{equation}
with $u(y), m(y), a(y), k(y)$ being $C^\infty$ maps taking values in the corresponding horospherical components, and 
\begin{equation}\label{E:SchmidComponentLimit}
\lim_{y\rightarrow \infty} u(y)=\lim_{y\rightarrow \infty}m(y)=\lim_{y\rightarrow \infty}\exp(\frac{1}{2}\log(y)Y)a(y)=\lim_{y\rightarrow \infty}k(y)=\mathrm{id}.     
\end{equation}
\end{lemma}

Let $\fS\subset G$ be a Siegel set corresponding to some $(N;F)$-adaptive Siegel triple $(P,A,K)$. The following proposition almost immediately follows from Lemma \ref{L:SchmidComponent}:
\begin{prop}\label{P:AdaptiveSiegelContainsOrbit}
      Suppose $\fS=\Omega A_t K$ is a Siegel set adaptive to a nilpotent orbit $(N;F)$ with its $\tSL_2$-orbit $(N;\tilde{F})$, such that $\Omega$ is an open neighborhood of the identity and $0<t< 1$. Then there exists $M>0$ such that
      \begin{equation}
            \exp(\bi yN)\cdot F\in \fS\cdot (\exp(\bi N)\cdot \tilde{F}), \ \forall y>M.
      \end{equation}
\end{prop}
\begin{proof}
      By Equation \eqref{E:SchmidComponent} and \eqref{E:SchmidComponentLimit}, we have $u(y)m(y)\in\Omega$ for all large $y$ because $\Omega$ is an open neighborhood of the identity. The only remaining thing to be proved is $a(y)\in A_t$ for all large $y\gg0$. This follows from $a(y)\sim \exp(-\frac{1}{2}\log(y)Y)$ in Lemma \ref{L:SchmidComponent} and (3) of Definition \ref{D:AdaptiveSiegel}: a simple root $\chi$ with $\chi(\exp(-Y))>1$ satisfies $\chi(a(y))\rightarrow\infty$, while a simple root with $\chi(\exp(Y))=1$ satisfies $\chi(a(y))\rightarrow 1>t$.
\end{proof}

\subsection{Distinguished neighborhoods: The construction}\label{S:StrOpenConstr}

We fix an $\bR$-split LMHS $(N;F_0)$ of the prescribed type and let $Y_0\in \fg_\bR$ be the associated grading element as in Definition \ref{D:MHSGradingElement}, normalized by the convention following Definition \ref{D:NpolarizedLMHS}. Set
\[
\varphi_0:=\exp(\bi N)\cdot F_0\in D, \ \fS_0\cdot \varphi_0\subset D
\]
as the corresponding base point and an adaptive Siegel set as in Definition \ref{D:AdaptiveSiegel}. The goal of this section is to construct a certain neighborhood $T(0;N,F_0)$ of $(0, F_0)\in E_N$ open under the strong topology of $E_N$.

Now let $K_0\leq G$ be the maximal compact subgroup attached to $\varphi_0\in D$. Moreover, given some $(N;F_0)$-adaptive Siegel triple $(P_0,A_0,K_0)$ with unipotent and reductive horospherical factors $U_0$ and $M_0$, we assume $(\fS_0^-, \fS_0^+)$ is a pair of associated open semialgebraic $(N;F_0)$-adaptive Siegel sets of $G$ of the form
\begin{equation}\label{E:SiegelPair}
\fS_0^\pm=\Omega^\pm A_{0,t_\pm}K_0,
\ \Omega^\pm\subset U_0M_0,
\ \overline{\Omega^-}\subset\Omega^+,
\ 0<t_+<t_-<1.
\end{equation}
Since $M_0\cap K_0$ commutes with $A_0$, we may and do assume that $\Omega^\pm$ are stable under right multiplication by $M_0\cap K_0$. We take $\Omega^\pm$ to be open relatively compact semialgebraic neighborhoods of the identity in $U_0M_0$.

For $q\in\bC^*$, write
\[
y(q):=-\frac{1}{2\pi}\log|q|.
\]
For $N\neq 0$, we define $T(0;N,F_0)^*\subset \bC^*\times\check{D}$ as
\begin{equation}\label{E:OpenStrataNBH}
T(0;N,F_0)^*:=
\Bigl\{(q,F)\in \bC^*\times\check{D}:\ 0<|q|<e^{-2\pi},\
\exp(\bi y(q)N)\cdot F\in \fS_0^+\cdot \varphi_0\Bigr\}.
\end{equation}
If $q=\exp(2\pi\bi z)$ with $z=x+\bi y$, then $y=y(q)$ and $\exp(zN)F=e^{xN}\exp(\bi y(q)N)F$ with $e^{xN}\in G(\bR)$. Hence $T(0;N,F_0)^*\subset E_N^*$ by \eqref{E:KUPeriodTorsorOneDim}, and the condition in \eqref{E:OpenStrataNBH} imposes no restriction on the argument of $q$. For a generalized Siegel fundamental set $\fF_N\cdot F_0\subset\cM_{N,\bR}$ as in \eqref{E:FundSetNLMHS}, define $T(0;N,F_0)^0\subset E_N$ as
\begin{equation}\label{E:BoundaryStrataNBH}
T(0;N,F_0)^0:=\{0\}\times\cA_{N,F_0},
\ \cA_{N,F_0}:=\left(r_{\mathrm{Sch}}^{-1}(\fF_N\cdot F_0)\cap(\fS_0^-\cdot\varphi_0)^{\mathrm{asy}}\right)^\circ,
\end{equation}
where the superscript $\circ$ means the relative interior in $\cM_N$, and the set $(\fS_0^-\cdot\varphi_0)^{\mathrm{asy}}$ is defined as:
\begin{equation}\label{E:AsySiegelSet}
      (\fS_0^-\cdot\varphi_0)^{\mathrm{asy}}:=\{F\in \check{D}, \ \exists M>0, \ \forall y>M, \ \exp(\bi yN)F\in \fS_0^-\cdot \varphi_0\}.
\end{equation}
Finally, we define:
\begin{equation}\label{E:FullNBH}
      T(0;N,F_0):=T(0;N,F_0)^*\sqcup T(0;N,F_0)^0\subset E_N.
\end{equation}
To show $T(0;N,F_0)$ contains $(0,F_0)$, we need the following lemma.
\begin{lemma}\label{L:AsymptoticInterior}
Let $N\ne 0$. For any $(N;F_0)$-adaptive open Siegel set
$\fS_0^-=\Omega^- A_{0,t_-}K_0$ with $1\in\Omega^-$ and $0<t_-<1$,
there exist an open neighborhood $V$ of $F_0$ in $\cM_N$ and $M>0$
such that
\[
 \exp(\bi yN)\cdot V\subset\fS_0^-\cdot\varphi_0\ \text{for all } y>M.
\]
In particular, $F_0\in\bigl((\fS_0^-\cdot\varphi_0)^{\mathrm{asy}}\cap\cM_N\bigr)^\circ$.
\end{lemma}
\begin{proof}
Shrinking $\Omega^-$ about $1$ in $U_0M_0$, we may assume it is
semialgebraic. Replacing it by $\Omega^-(M_0\cap K_0)$ leaves the
resulting Siegel set unchanged.
Choose a smaller $\fS_0^{--}=\Omega^{--}A_{0,t_{--}}K_0$ with
$1\in\Omega^{--}$ and $t_-<t_{--}<1$ such that
$(\fS_0^{--},\fS_0^-)$ satisfies \eqref{E:SiegelPair}.
By Proposition~\ref{P:AdaptiveSiegelContainsOrbit},
$F_0\in(\fS_0^{--}\cdot\varphi_0)^{\mathrm{asy}}$.
Apply Lemma~\ref{L:UniformSiegelEstimate} to this pair with $F_*=F_0$.
Since $d(F',\overline V)=0$ for every $F'\in V$, the assertion
follows from \eqref{E:UniformSiegelEstimate}.
\end{proof}

Since $r_{\mathrm{Sch}}(F_0)=F_0$ and $\fF_N\cdot F_0$ is open in
$\cM_{N,\bR}$ and contains $F_0$, Lemma~\ref{L:AsymptoticInterior}
and \eqref{E:BoundaryStrataNBH} give $F_0\in\cA_{N,F_0}$.
Thus $(0,F_0)\in T(0;N,F_0)^0$ for $N\ne 0$.

\begin{definition}\label{D:strongnbh}
We call $T(0;N,F_0)\subset E_N$ a distinguished $(\fS_0^-,\fS_0^+,\fF_N)$-neighborhood of $(0,F_0)\in E_N$ or simply a distinguished neighborhood when there is no need to emphasize the underlying triple.
\end{definition}

\begin{remark}\label{R:ZeroConeNeighborhood}
For $N=0$, the toric variety of the zero cone consists of a single point,
so $E_0=\{0\}\times D\simeq D$. Since $\exp(\bi yN)=1$ and $\varphi_0=F_0$, the Siegel condition in
\eqref{E:OpenStrataNBH} reduces to $F\in\fS_0^+\cdot F_0$.
Thus $T(0;0,F_0)=\fS_0^+\cdot F_0$ is simply an open
semialgebraic Siegel set in $D$ containing $F_0$.
\end{remark}

\subsection{Asymptotic Siegel properties}

Keep the $\bR$-split nilpotent orbit $(N;F_0)$ in mind, and let $\cC\subset\cM_N$ be the connected component containing $F_0$ with $\bR$-split locus $\cC_\bR:=\cC\cap\cM_{N,\bR}$ and stabilizer $\Gamma_\cC\leq\Gamma_{\cZ(N)}$. Recall the decomposition $E_N=E_N^*\sqcup E_N^0$ as in Equation \eqref{E:KUPeriodTorsorOneDim}. The main result of this section is the following.

\begin{theorem}\label{T:SiegelPropertyStrongNBH}
      For $N\ne 0$, fix a $\Gamma_\cC$-fundamental set $\fF_N\cdot F_0\subset\cC_\bR\subset\cM_{N,\bR}$ as in Corollary~\ref{P:LMHSHodgeVarietyDef}. There exist finitely many distinguished $(\fS_k^-,\fS_k^+,\fF_N)$-neighborhoods $T_k=T_k(0;N,F_0)\subset E_N$ of $(0,F_0)$ satisfying (1) and (2) below.
      \begin{enumerate}
      \item For every $k$, the image of $T_k\cap E_N^*$ in $\Gamma_N\backslash D$ under the $\bC N$-torsor map $\Theta_N$ in Equation \eqref{E:1dimtorsormap} is the image of $e^{[0,1]N}\fS_k^+\cdot\varphi_0$ under the projection $D\rightarrow\Gamma_N\backslash D$. In particular, it is contained in the image of a Siegel set of $D$.
      \item The image of $(\bigcup_{k}T_k)\cap E_N^0$ in $\cM_N$ under the coordinate projection $\pi_2:E_N^0\rightarrow \cM_N$ is the $\Gamma_\cC$-fundamental set $r_{\mathrm{Sch}}^{-1}(\fF_N\cdot F_0)$ in $\cC\subset\cM_N$.
      \item Every distinguished neighborhood $T(0;N,F_0)$ is open in $E_N$ for the strong topology. This also holds for $N=0$.
      \end{enumerate}
\end{theorem}

\begin{remark}
For any family of distinguished neighborhoods $T_k=T_k(0;N,F_0)$ of
$(0,F_0)\in E_N$, write
\[
T_k^*:=T_k\cap E_N^*, \ T_k^0:=T_k\cap E_N^0.
\]
By Definition~\ref{D:strongnbh}, each $T_k$ is associated to a triple
$(\fS_k^-,\fS_k^+,\fF_N^k)$ with
\begin{equation}\label{E:FundSetPair}
\fS_k^-\cdot \varphi_0\subset \fS_k^+\cdot \varphi_0\subset D, \ \fF^k_{N}\cdot F_0\subset \cC_\bR\subset \cM_{N,\bR}.
\end{equation}
In parts (1) and (2) of Theorem~\ref{T:SiegelPropertyStrongNBH} we take $\fF_N^k=\fF_N$ for all $k$.
\end{remark}

We prove parts (1) and (2) of Theorem~\ref{T:SiegelPropertyStrongNBH}
in this section. For (2) we use only the case $F'\in V$ of
Lemma~\ref{L:UniformSiegelEstimate}. The proof of (3) in
Section~\ref{SS:ProofStrongOpenness} uses the full distance estimate.

\begin{proof}[Proof of Theorem~\ref{T:SiegelPropertyStrongNBH}~(1)]
Let $p:D\to\Gamma_N\bs D$ be the projection. For $(q,F)\in T_k^*$,
write $q=\exp(2\pi\bi(x+\bi y))$ with $x\in[0,1)$ and $y=y(q)$.
By \eqref{E:1dimtorsormap},
\[
\Theta_N(q,F)=p\bigl(e^{xN}\exp(\bi yN)\cdot F\bigr).
\]
For fixed $q$, the point $\exp(\bi yN)\cdot F$ ranges over
$\fS_k^+\cdot\varphi_0$ by \eqref{E:OpenStrataNBH}. Since
$e^N\in\Gamma_N$, we obtain
\[
\Theta_N(T_k^*)=p\bigl(e^{[0,1)N}\fS_k^+\cdot\varphi_0\bigr)
=p\bigl(e^{[0,1]N}\fS_k^+\cdot\varphi_0\bigr).
\]
Write $\fS_k^+=\Omega_k^+ A_{k,t_k^+}K_0$ and let $U_k$ and $M_k$
be the corresponding horospherical factors. By Definition~\ref{D:AdaptiveSiegel},
$e^{\bR N}\leq\bfU_W(\bR)\leq U_k$. Thus $e^{[0,1]N}\Omega_k^+$
is a relatively compact open subset of $U_kM_k$, so
$e^{[0,1]N}\fS_k^+$ is a Siegel set for the same triple.
\end{proof}

\begin{remark}
For fixed $N\ne 0$, the images of $\Theta_N(T_k^*)$ in $\Gamma\bs D$
need not cover the open stratum. To cover $\Gamma\bs D$, we simply
choose finitely many additional distinguished neighborhoods for $N=0$.
By Remark~\ref{R:ZeroConeNeighborhood}, these are just ordinary open
semialgebraic Siegel sets $T(0;0,F_0)=\fS_0^+\cdot F_0\subset D$.
\end{remark}

The next proposition is the main step in the proof of Theorem~\ref{T:SiegelPropertyStrongNBH}~(2).

\begin{prop}
  For\label{P:ZeroSliceImage} a $\Gamma_\cC$-fundamental set $\fF_N\cdot F_0=\Omega_N\cdot\fL_N\cdot F_0\subset\cC_\bR\subset\cM_{N,\bR}$ as in \eqref{E:FundSetNLMHS}, there exist finitely many $(N;F_0)$-adaptive Siegel sets $\{\fS_k^-\cdot\varphi_0\subset D\}$ such that 
  \[
  r_{\mathrm{Sch}}^{-1}(\fF_N\cdot F_0)\subset \bigcup_k(\fS_k^-\cdot\varphi_0)^{\mathrm{asy}}\subset \check{D}.   
  \]
\end{prop}

\subsection{Proof of Proposition~\ref*{P:ZeroSliceImage} and Theorem~\ref*{T:SiegelPropertyStrongNBH}~(2)}

We prove Proposition~\ref{P:ZeroSliceImage} in two steps. We first
cover $\fF_N\cdot F_0\subset \cM_{N,\bR} $ by finitely many asymptotic Siegel sets and then
show that the same sets cover $r_{\mathrm{Sch}}^{-1}(\fF_N\cdot F_0)\subset \cM_{N}$.

\subsubsection{Step 1. \texorpdfstring{The $\bR$-split locus $\cM_{N,\bR}$}{The R-split locus M(N,R)}}

We start by noting that as in Section \ref{S:sec02}, the $\bR$-split LMHS $(N;F_0)$ and its semisimple grading element $Y_0\in \fg_\bR$ give an $\bR$-Levi decomposition 
\begin{equation}\label{E:LeviDecompF0}
P_W=U_W\rtimes L_{W,0}, \ L_{W,0}:=\cZ(Y_0).
\end{equation}
Given an $(N;F_0)$-adaptive Siegel triple $(P_0,A_0,K_0)$, Definition \ref{D:AdaptiveSiegel} implies $P_0\leq P_W$ and $A_0\leq L_{W,0}$. Let 
\[\fS_{P_W}:=\Omega_W\cdot\fS_{W,0}, \ \Omega_W\subset U_W, \ \fS_{W,0}\subset L_{W,0}\] 
be a generalized Siegel set of $P_W$ where $\fS_{W,0}\subset L_{W,0}$ is the lift of some Siegel set $\fS_W\subset L_W$ of the reductive quotient $L_W:=P_W/U_W$ in $L_{W,0}$. Moreover, setting
\[
    P_{L_{W,0}}:=P_0\cap L_{W,0}, \ K_{W,0}:=K_0\cap L_{W,0},  
\]
by the discussion following Definition \ref{D:AdaptiveSiegel}, $(P_{L_{W,0}}, A_0, K_{W,0})$ is the lift of a Siegel triple of $\bfL_W$ in $L_{W,0}$, and we assume $\fS_{W,0}\subset L_{W,0}$ is a Siegel set with respect to $(P_{L_{W,0}}, A_0, K_{W,0})$.
\begin{lemma}\label{L:SiegelsetRescale}
       There exists an $(N;F_0)$-adaptive Siegel set $\fS_0^-\subset G$ corresponding to the Siegel triple $(P_0,A_0,K_0)$ and of the form
       \[\fS_0^-=\Omega_0 A_{0,t}K_0, \ \Omega_0\subset U_0M_0, \ 0<t<1,\]
       with $\Omega_0$ an open relatively compact semialgebraic neighborhood of the identity, and right-$(M_0\cap K_0)$-invariant, such that for any $g\in \fS_{P_W}$ there exists some $M=M(g)>0$ such that $g\exp(-\frac{1}{2}\log(y)Y_0)\in \fS_0^-$ for all $y>M$.
\end{lemma}
\begin{proof}
      We may assume that $\fS_{W,0}\subset L_{W,0}\leq P_W$ takes the form 
      \[
      \fS_{W,0}=\Omega_{W,0} \cdot A_{0,t,W}\cdot K_{W,0}     
      \]
      for some $0<t<1$, where $\Omega_{W,0}\subset U_{P_{L_{W,0}}}M_0$ is open and relatively compact. Here we use the real Levi lift $L_{W,0}$. We have $U_0=U_W\rtimes U_{P_{L_{W,0}}}$ and the factor $M_0$ is the same for the two decompositions. Any relatively compact $A_0$-factor in the choice of $\Omega_{W,0}$ may be absorbed by decreasing $t$. The set $A_{0,t,W}$ is defined by
      \[
      A_{0, t, W} = \{a\in A_0, \ \chi(a)>t \ \text{for any} \ \chi\in \Delta_W\}
      \]
      where $\Delta_W\subset\Delta$ is the subset of the simple roots for $(P_0,A_0)$ belonging to the Levi subgroup $L_{W,0}$, i.e., those which are trivial on $\exp(\bR Y_0)$.

      Since $\Omega_W\cdot\Omega_{W,0}\subset U_0M_0$ is a bounded subset and $K_{W,0}\leq K_0\cap L_{W,0}$, it is enough to show for any $a\in A_{0, t, W}$, there exists some $M=M(a)>0$ such that for all $y>M$, 
      \[
      a\exp(-\frac{1}{2}\log(y)Y_0)\in A_{0, t}.     
      \]
      Note that for any $\chi\in \Delta$, we have
      \[
      \chi(a\exp(-\frac{1}{2}\log(y)Y_0))=\chi(a)\chi(\exp(-\frac{1}{2}\log(y)Y_0)).       
      \]
      By assumption, $\chi(\exp(-\frac{1}{2}\log(y)Y_0))\geq 1$ for $y\geq 1$. If $\chi\in \Delta_W$, then
      \[
        \chi(a\exp(-\tfrac{1}{2}\log(y)Y_0))=\chi(a)>t.
      \]
      Otherwise, we have $\chi(\exp(-Y_0))>1$ and hence
      \[
      \lim_{y\rightarrow \infty} \chi(\exp(-\frac{1}{2}\log(y)Y_0))=\infty,     
      \]
      and since $\chi(\exp(-\frac{1}{2}\log(y)Y_0))$ is non-decreasing in $y$, there must be some $M=M(a)>0$ with $\chi(a\exp(-\frac{1}{2}\log(y)Y_0))>t$ for all $y>M$.
      To sum up, we may take 
      \[\fS_0^-=\Omega_0 A_{0,t} K_0\subset G\] 
      with respect to the Siegel triple $(P_0,A_0,K_0)$ of $G$. For $\Omega_0$ take an open relatively compact semialgebraic neighborhood of $\{1\}\cup\overline{\Omega_W\cdot\Omega_{W,0}}$ in $U_0M_0$ and multiply it on the right by $M_0\cap K_0$.
\end{proof}
To finish the first step of proving Proposition \ref{P:ZeroSliceImage}, we will show:
\begin{lemma}\label{L:RsplitFundSet}
For the given $\fF_N\cdot F_0$ in \eqref{E:FundSetNLMHS}, there exist
finitely many $(N;F_0)$-adaptive Siegel sets $\fS_k^-\cdot\varphi_0$ such that
\[
\fF_N\cdot F_0\subset\bigcup_k(\fS_k^-\cdot\varphi_0)^{\mathrm{asy}}.
\]
\end{lemma}
\begin{proof}
By \eqref{E:FundSetNLMHS}, we have
\[
 \fF_N\cdot F_0=\Omega_N\fL_N\cdot F_0
 =\bigcup_{i=1}^{s_N}\Omega_N\fS_{N,i}\cdot F_0.
\]
Fix $i$. Following the proof of \cite[Theorem~6.12]{DR23}, we first apply \cite[Theorem~1]{OS23} to the reductive quotients of $\cZ(N)^\circ\leq\bfP_W^\circ$ and lift the comparison to the real Levi subgroups to obtain finitely many generalized
Siegel sets $\fS_{P_W,j}$ in $P_W$ such that
\begin{equation}\label{E:CentralizerToPW}
 \Omega_N\fS_{N,i}\subset\bigcup_{j=1}^m\fS_{P_W,j}.
\end{equation}
Next, for each $j$, Lemma~\ref{L:SiegelsetRescale} gives an
$(N;F_0)$-adaptive Siegel set $\fS_j^-\subset G$ such that
\begin{equation}\label{E:FiniteAsySetContainment}
 \bigl(\cZ(N)_\bR\cap\fS_{P_W,j}\bigr)\cdot F_0
 \subset (\fS_j^-\cdot\varphi_0)^{\mathrm{asy}}.
\end{equation}
Since $\Omega_N\fS_{N,i}\subset\cZ(N)_\bR$, combining the two
inclusions and taking the union over $i$ proves the lemma.

\smallskip
\noindent\emph{Proof of the first inclusion \eqref{E:CentralizerToPW}.}
By \cite[Lemma~2.20~(i)--(ii)]{DR23} applied to $\sigma=\bR_{>0}N$
with $M=N$ and $F=F_0$, the Cartan involution $\theta_{K_0}$
stabilizes $L_{W,0}$ and $\cL(N)_{F_0}$, with respective maximal
compact subgroups
\[
 K_{W,0}=K_0\cap L_{W,0},\ K_{N,0}:=K_{W,0}\cap\cL(N)_{F_0}.
\]
Consider the inclusion
$\bfQ_1=\cZ(N)^\circ\leq\bfQ_2=\bfP_W^\circ$ of connected
$\bQ$-algebraic groups. As in the proof of
Corollary~\ref{P:LMHSHodgeVarietyDef}, $\bfQ_1\cap\bfU_W=\cU(N)$.
Thus the induced embedding of $\bQ$-reductive quotients is
\[
 \bfL_1:=\bfQ_1/\cU(N)=\cL(N)^\circ
 \hookrightarrow \bfL_2:=\bfQ_2/\bfU_W=\bfL_W^\circ,
 \ \pi_N(g)\longmapsto\pi_W(g).
\]
Writing $Q_j=\bfQ_j(\bR)$ and $L_j=\bfL_j(\bR)$ for $j=1,2$,
we obtain from \eqref{E:LeviDecompF0} the compatible real Levi lifts
\[
\begin{aligned}
 L_{2,0}&:=Q_2\cap L_{W,0}
 &&\xrightarrow[\sim]{\pi_W} L_2,\\
 L_{1,0}&:=Q_1\cap\cL(N)_{F_0}=Q_1\cap L_{2,0}
 &&\xrightarrow[\sim]{\pi_N} L_1.
\end{aligned}
\]
Put $K_{2,0}:=K_{W,0}\cap L_{2,0}$. Then
$K_{1,0}:=K_{N,0}\cap L_{1,0}=K_{2,0}\cap L_{1,0}$,
where $K_{1,0}$ is the compact factor used in \eqref{E:FundSetNLMHS}.
Let $\fS_{L,1}\subset L_1$ be a Siegel set for $(P_1,A_1,K_1)$
with $\fS_{L,1}\cap L_1^\circ=\fS_{N,i}^{\mathrm{quot}}$, and put
$A_{1,0}:=(\pi_N|_{L_{1,0}})^{-1}(A_1)$.
Since $\theta_{K_{j,0}}=\theta_{K_0}|_{L_{j,0}}$ for $j=1,2$, we have
\[
 \theta_{K_{2,0}}|_{L_{1,0}}=\theta_{K_{1,0}},\ \theta_{K_{2,0}}(A_{1,0})=\theta_{K_{1,0}}(A_{1,0})=A_{1,0}.
\]
Thus $K_1=\pi_N(K_{1,0})$ and $K_2:=\pi_W(K_{2,0})$ satisfy
$K_2\cap L_1=K_1$ and $\theta_{K_2}(A_1)=A_1$.

For the prescribed $\fS_{L,1}$, the comparison theorem of Orr and Schnell \cite[Theorem~1]{OS23} applied to the rational reductive quotients gives
\[
 \fS_{L,1}\subset\bigcup_{j=1}^m\gamma_j\fS_{L,2},\qquad
 \gamma_j\in\bfL_2(\bQ),\qquad \fS_{L,2}=\Omega_2 A_{2,t}K_2
\]
for a Siegel triple $(P_2,A_2,K_2)$, with $\Omega_2\subset P_2$. Enlarging the bounded factor and decreasing $t$ if necessary, we may take $\Omega_2$ relatively compact, open and semialgebraic in $P_2$.
Write $\gamma_j=k_jp_j$ with $k_j\in K_2$ and $p_j\in P_2$.
Then $k_jP_2k_j^{-1}=\gamma_jP_2\gamma_j^{-1}$ is defined over $\bQ$,
and conjugation by $k_j$ and by $\gamma_j$ induces the same map on
the center of $\bfP_2/R_u(\bfP_2)$. Since $k_jA_2k_j^{-1}$ is
$\theta_{K_2}$-stable, $(\gamma_jP_2\gamma_j^{-1},k_jA_2k_j^{-1},K_2)$
is a Siegel triple. Thus
\[
 \gamma_j\fS_{L,2}
 =(k_jp_j\Omega_2k_j^{-1})(k_j A_{2,t}k_j^{-1})K_2
\]
is a Siegel set for this triple. Lift it to $L_{2,0}$
and enlarge the compact factor to $K_{W,0}$, obtaining $\fS_{W,0,j}$.
Choose a bounded open $\Omega_W\subset U_W$ containing $\Omega_N$.
Compatibility of the lifts gives \eqref{E:CentralizerToPW} with
$\fS_{P_W,j}:=\Omega_W\fS_{W,0,j}$.

\smallskip
\noindent\emph{Proof of the second inclusion \eqref{E:FiniteAsySetContainment}.}
By the discussion following Definition~\ref{D:AdaptiveSiegel}, the
triple of $\fS_{W,0,j}$ determines an $(N;F_0)$-adaptive triple
with parabolic $\pi_W^{-1}(\gamma_jP_2\gamma_j^{-1})$.
Let $\fS_j^-$ be the Siegel set given by
Lemma~\ref{L:SiegelsetRescale} for $\fS_{P_W,j}$.
For $g\in\cZ(N)_\bR\cap\fS_{P_W,j}$, the commutation of $g$ with $N$
and the $\bR$-splitting of $(N;F_0)$ give
\[
 \exp(\bi yN)\cdot(g\cdot F_0)
 =g\exp(\bi yN)\cdot F_0
 =g\exp\left(-\tfrac12\log(y)Y_0\right)\cdot\varphi_0
 \in\fS_j^-\cdot\varphi_0
\]
for all $y>M(g)$. This proves \eqref{E:FiniteAsySetContainment}.
\end{proof}

\subsubsection{Step 2. Extension to \texorpdfstring{$\cM_N$}{M(N)}}

To complete the proof of Proposition \ref{P:ZeroSliceImage}, we will need the following lemma regarding changing base points of Siegel sets. 

\begin{lemma}\label{L:ChangeBasePoint}
Let $\fS\cdot\varphi\subset D$ be a Siegel set, where $\fS\subset G$
has Siegel triple $(P,A_\varphi,K_{\varphi})$. For any $\psi\in\fS\cdot\varphi$, there
exist Siegel sets $\fS_\psi,\fS'_\psi\subset G$ with the same Siegel
triple $(P,A_\psi,K_\psi)$ such that
\[
 \fS_\psi\cdot\psi\subset\fS\cdot\varphi\subset\fS'_\psi\cdot\psi.
\]
Moreover, we may take $\fS_\psi=\Omega_\psi A_{\psi,t'}K_\psi$
with $1\in\Omega_\psi$ and $0<t'<1$.
\end{lemma}
\begin{proof}
    Suppose the set $\fS\subset G$ takes the form
    \[
    \fS=\Omega A_{\varphi,t}K_{\varphi}, \ \Omega\subset P \ \text{bounded}, \  A_{\varphi,t}\subset A_\varphi.
     \]
     Write $\psi=uak\cdot\varphi$ with $u\in \Omega, a\in A_{\varphi,t}, k\in K_{\varphi}$. We have $K_{\psi}=\tAd_{ua}K_{\varphi}$ and $A_\psi=\tAd_{u}A_\varphi$. Hence
    \begin{eqnarray*}
  \fS\cdot \varphi  & = & \Omega A_{\varphi,t}K_{\varphi}\cdot \varphi
  \\
  & = & 
  \Omega(u^{-1}u)A_{\varphi,t}(a^{-1}u^{-1}ua)K_{\varphi}(k^{-1}a^{-1}u^{-1}uak)\cdot\varphi \\
  & = & 
  (\Omega u^{-1})(uA_{\varphi,t}a^{-1}u^{-1})(uaK_{\varphi}a^{-1}u^{-1})(uak\cdot \varphi) \\
  & = &
  (\Omega u^{-1})(uA_{\varphi,t}a^{-1}u^{-1})K_{\psi}\cdot \psi.
\end{eqnarray*}
Here $A_{\varphi,t}a^{-1}=\{b\in A_\varphi:\ \chi(b)>t/\chi(a) \ \text{for any simple root} \ \chi\}$, and $0<t/\chi(a)<1$ because $a\in A_{\varphi,t}$. If the root set is empty we may simply take both thresholds below to be $1/2$. Otherwise we may take $\fS_{\psi}=\Omega_{\psi}A_{\psi, t'}K_{\psi}$ with $\Omega_{\psi}=\Omega u^{-1}\subset P$ and
\[
t':=\max_{\chi}\frac{t}{\chi(a)}<1,
\]
so that $A_{\psi,t'}=\tAd_u\{b\in A_\varphi:\ \chi(b)>t' \ \text{for any simple root} \ \chi\}\subset uA_{\varphi,t}a^{-1}u^{-1}$. Right translation by $u^{-1}$ makes $\Omega_\psi$ a relatively compact open neighborhood of the identity in the same group as $\Omega$, either $P$ or $UM_\varphi$. In the latter case $u\in UM_\varphi$ and $UM_\psi=u(UM_\varphi)u^{-1}=UM_\varphi$. Similarly, $\fS'_\psi:=\Omega_{\psi}A_{\psi, t''}K_{\psi}$ with $t'':=\min_{\chi}t/\chi(a)$ satisfies $\fS\cdot\varphi\subset\fS'_\psi\cdot\psi$. 
\end{proof}

\begin{proof}[Proof of Proposition \ref{P:ZeroSliceImage}]
Take the finite family $\{\fS_k^-\cdot\varphi_0\}_k$ of
Lemma~\ref{L:RsplitFundSet}. For $F\in r_{\mathrm{Sch}}^{-1}(\fF_N\cdot F_0)$,
put $\tilde F:=r_{\mathrm{Sch}}(F)$ and choose $k$ such that
$\tilde F\in(\fS_k^-\cdot\varphi_0)^{\mathrm{asy}}$.
Write $(P_0,A_0,K_0)$ for the adaptive triple of $\fS_k^-$.
For some $y_0>0$ we have
\[
\varphi':=\exp(\bi y_0N)\tilde{F}=\exp(-\tfrac{1}{2}\log(y_0)Y)\exp(\bi N)\tilde{F}\in\fS_k^-\cdot\varphi_0,
\]
where $Y$ denotes the grading element of $(N;\tilde{F})$ as in Lemma \ref{L:SchmidComponent}.
By Lemma \ref{L:ChangeBasePoint} there is a Siegel set $\fS'\cdot \varphi'$ contained in $\fS_k^-\cdot \varphi_0\subset D$. We may write
\[
\fS'=\Omega_{\varphi'}A_{\varphi',t'}K_{\varphi'}\subset G, \ 0<t'<1,
\]
where $(P_0,A_{\varphi'},K_{\varphi'})$ is the
corresponding Siegel triple and $\Omega_{\varphi'}$ contains an open
neighborhood of the identity in $U_{\varphi'}M_{\varphi'}$.

We claim that $\exp(\bR Y)\leq A_{\varphi'}$. Indeed, write
$\varphi'=pk_0\cdot\varphi_0$ with $p\in P_0\leq P_W$ and
$k_0\in K_0$. Then $A_{\varphi'}=pA_0p^{-1}$ and
$K_{\varphi'}=pK_0p^{-1}$ by the proof of Lemma~\ref{L:ChangeBasePoint}.
Both $\tAd_pY_0$ and $Y$ grade $W$ and are sent to their negatives
by $\theta_{K_{\varphi'}}$. For $Y$ this follows from
$\varphi'=\exp(-\frac12\log(y_0)Y)\exp(\bi N)\tilde F$.
Their difference belongs to $\operatorname{Lie}(U_W)$, which
$\theta_{K_{\varphi'}}$ takes to the Lie algebra of an opposite
unipotent radical. Thus $Y=\tAd_pY_0$, proving the claim.
In particular $\exp(-\frac12\log(y_0)Y)\in A_{\varphi'}$, so
$(P_0,A_{\varphi'},K_{\exp(\bi N)\tilde F})$ is
$(N;F)$-adaptive and has the same factors $U_{\varphi'},M_{\varphi'}$.
By \eqref{E:SchmidComponent} and \eqref{E:SchmidComponentLimit},
for all large $y>0$ we have
\begin{eqnarray*}
\exp(\bi yN)F &=& u(y)m(y)a(y)k(y)\cdot \exp(\bi N)\tilde{F} \\
    &=& u(y)m(y)a'(y)k'(y)\cdot \varphi',   
\end{eqnarray*}
where
\[
 a'(y)=a(y) \exp(\frac{1}{2}\log(y_0)Y), \ k'(y)=\tAd_{\exp(-\frac{1}{2}\log(y_0)Y)}k(y)    
\]
take values in $A_{\varphi'}$, $K_{\varphi'}$ respectively. It follows that
\[
\lim_{y\rightarrow \infty} u(y)=\lim_{y\rightarrow \infty}m(y)=\lim_{y\rightarrow \infty}k'(y)=\lim_{y\rightarrow \infty}\exp(\frac{1}{2}\log(y/y_0)Y)a'(y)=1.      
\]
As in the proof of Proposition \ref{P:AdaptiveSiegelContainsOrbit},
each simple root on $a'(y)$ tends to $1$ or to infinity. Since $t'<1$
and $u(y)m(y)\to 1$, for all sufficiently large $y$,
\[
\exp(\bi yN)F\in \fS'\cdot\varphi'\subset\fS_k^-\cdot\varphi_0,
\]
which implies $F\in(\fS_k^-\cdot\varphi_0)^{\mathrm{asy}}$.
Taking the union over $k$ concludes the proof.
\end{proof}

\subsubsection{Proof of Theorem~\ref*{T:SiegelPropertyStrongNBH}~(2)}

\pushQED{\qed}
Denote the Siegel sets of Proposition~\ref{P:ZeroSliceImage} by
$\fS_k^{--}\cdot\varphi_0$. For each $k$, choose $\fS_k^-$ and
$\fS_k^+$ so that both $(\fS_k^{--},\fS_k^-)$ and
$(\fS_k^-,\fS_k^+)$ satisfy \eqref{E:SiegelPair}, and let $T_k$ be
the corresponding distinguished $(\fS_k^-,\fS_k^+,\fF_N)$-neighborhood.

To account for the relative interior in \eqref{E:BoundaryStrataNBH},
apply Lemma~\ref{L:UniformSiegelEstimate} to $(\fS_k^{--},\fS_k^-)$
at each $F_*\in(\fS_k^{--}\cdot\varphi_0)^{\mathrm{asy}}\cap\cM_N$.
For every $F'\in V$, \eqref{E:UniformSiegelEstimate} gives
$\exp(\bi yN)\cdot F'\in\fS_k^-\cdot\varphi_0$ for all $y>y_{\min}$. Thus
\[
(\fS_k^{--}\cdot\varphi_0)^{\mathrm{asy}}\cap\cM_N
\subset \bigl((\fS_k^-\cdot\varphi_0)^{\mathrm{asy}}\cap\cM_N\bigr)^\circ.
\]
Since $\fF_N$ is open in $\cZ(N)_\bR^\circ$ and the orbit map
$\cZ(N)_\bR^\circ\to\cC_\bR$ is open, $r_{\mathrm{Sch}}^{-1}(\fF_N\cdot F_0)$
is open in $\cM_N$. Thus \eqref{E:BoundaryStrataNBH} gives
\begin{equation}\label{E:ZeroSliceInclusion}
r_{\mathrm{Sch}}^{-1}(\fF_N\cdot F_0)\cap
(\fS_k^{--}\cdot\varphi_0)^{\mathrm{asy}}
\subset \pi_2(T_k^0)\subset r_{\mathrm{Sch}}^{-1}(\fF_N\cdot F_0).
\end{equation}
Taking the union over $k$ and applying Proposition~\ref{P:ZeroSliceImage},
we obtain
\[
\pi_2\Bigl(\bigl(\bigcup_k T_k\bigr)\cap E_N^0\Bigr)
=\bigcup_k\pi_2(T_k^0)=r_{\mathrm{Sch}}^{-1}(\fF_N\cdot F_0).
\]
In particular, since $r_{\mathrm{Sch}}$ restricts to the identity on
$\cM_{N,\bR}$, we have
\[
\Bigl(\bigcup_k\pi_2(T_k^0)\Bigr)\cap\cM_{N,\bR}=\fF_N\cdot F_0
\]
and the proof is complete.
\popQED

%% file: sections/sec5-the-definability-result-for-extended-period-maps.tex
\section{The definability result for extended period maps}\label{S:sec05}

The purpose of this section is to establish a definability framework for the Kato--Usui space $\Gamma\backslash D_\Xi$ attached to a fan $\Xi$ of nilpotent cones of dimension at most one with finitely many $\mathrm{Ad}_\Gamma$-conjugacy classes, as well as the extended period maps defined by Kato--Usui.

\subsection{The setting}\label{SS:KUSetting}

Let $\Gamma\leq G(\bZ)$ be a neat arithmetic subgroup, let $\bR_{>0}N_1,\ldots,\bR_{>0}N_k$ be one-dimensional nilpotent cones with $N_j\in\fg_\bQ$, and put
\[
\Xi:=\bigl\{\{0\}\bigr\}\cup\mathrm{Ad}_\Gamma\{\bR_{> 0} N_1,...,\bR_{> 0}N_k\}.
\]
We assume that the rays $\bR_{>0}N_j$ are pairwise not $\mathrm{Ad}_\Gamma$-conjugate and that every $N_j$ is normalized with respect to $\Gamma$ as in Section \ref{S:KUtorsor}, that is, $\Gamma\cap\exp(\bR N_j)=\exp(\bZ N_j)$. Since $\Gamma$ is arithmetic, $\Xi$ is a $\Gamma$-strongly compatible fan in the sense of Section \ref{S:KUmainthms}, with finitely many $\mathrm{Ad}_\Gamma$-orbits, and we may consider the associated Kato--Usui space of nilpotent orbits $\Gamma\backslash D_\Xi$. By Theorem \ref{T:KUmainthmA} it is a Hausdorff logarithmic manifold. We only use its underlying locally ringed space over $\bC$ with the strong topology which is an LAC space in the sense of Definition \ref{def:LAC}, see \cite[Chap. 3]{KU08}.

As a set, $\Gamma\backslash D_\Xi$ is the disjoint union of its strata
\begin{equation}\label{E:KUStrata}
\Gamma\backslash D_\Xi=\mathcal X^\circ\sqcup\mathcal X_{N_1}\sqcup\cdots\sqcup\mathcal X_{N_k},
\ \mathcal X^\circ:=\Gamma\backslash D,
\ \mathcal X_{N_j}:=\Gamma_{\cZ(N_j)}\backslash\cB(N_j),
\end{equation}
where $\Gamma_{\cZ(N_j)}:=\Gamma\cap\cZ(N_j)$ is the stabilizer of the ray $\bR_{>0}N_j$ in $\Gamma$. Indeed, an element stabilizing the ray acts by a positive scaling on $\bR N_j$ and preserves the lattice $\bZ N_j$ by our normalization, so the scaling factor is $1$. We equip $\mathcal X^\circ$ with the $\bR_{\mathrm{alg}}$-definable structure of Theorem \ref{T:BKTmain2} and each $\mathcal X_{N_j}$ with the $\bR_{\mathrm{alg}}$-definable structure of Lemma \ref{L:DescentNilpOrbits}, in both cases extended to $\bR_{\mathrm{an,exp}}$.

Let $\Phi:B\rightarrow\Gamma\backslash D$ be the period map of a
$\bZ$-PVHS on a smooth quasi-projective variety $B$ whose monodromy
group is contained in $\Gamma$ as in \eqref{periodmapgeneralform}.
Let $\olB$ be a smooth projective compactification of $B$ with simple
normal crossings boundary, and let $B^{\leq 1}\subset\olB$ be the Zariski open subset which is the union
of $B$ and the boundary strata whose local monodromy cones have
dimension at most one. We assume that each of the one-dimensional
cones so obtained belongs to $\Xi$.

As a consequence, by Theorem \ref{T:KUmainthmB} we obtain a Kato--Usui type extension map fitting into
the commutative diagram
\begin{equation}\label{E:KUextenddiagram}
\begin{tikzcd}
B \arrow[r, "\Phi"] \arrow[d, hook]
  & \Gamma\backslash D \arrow[d, hook] \\
B^{\leq 1} \arrow[r, "\Phi^{\mathrm{KU}}"]
  & \Gamma\backslash D_\Xi.
\end{tikzcd}
\end{equation}

The main purpose of this section is to realize the entire diagram \eqref{E:KUextenddiagram} in the category of $\bR_{\mathrm{an,exp}}$-definable LAC spaces of Definitions \ref{def:definable-LAC} and \ref{def:definable-LAC-morphism}.
\begin{theorem}\label{T:KUSpaceDef}
    The space $\Gamma\backslash D_\Xi$ admits a structure of $\bR_{\mathrm{an,exp}}$-definable LAC space. Moreover, the restriction of this $\bR_{\mathrm{an,exp}}$-structure to each stratum of $\Gamma\backslash D_\Xi$ is compatible with the $\bR_{\mathrm{an,exp}}$-structures given by \cite{BKT20} and \cite{BBKT24} in Section \ref{S:sec03}:
    \begin{enumerate}
        \item Its restriction to $\mathcal X^\circ=\Gamma\backslash D$ is the structure of Theorem \ref{T:BKTmain2};
        \item Its restriction to each boundary stratum $\mathcal X_{N_j}=\Gamma_{\cZ(N_j)}\backslash\cB(N_j)$ is the structure of Lemma \ref{L:DescentNilpOrbits}.
    \end{enumerate}
    Furthermore, let $\mathscr A$ and $\mathscr A'$ be two finite LAC atlases
    on $\Gamma\backslash D_\Xi$ whose restrictions to the strata in
    \eqref{E:KUStrata} are definable atlases for the structures in (1) and (2).
    Suppose that in both atlases each stratum is realized in chart coordinates
    as a definable locally closed complex submanifold. Then
    $\mathscr A\sim\mathscr A'$ in the sense of
    Definition~\ref{def:definable-LAC}~(3).
\end{theorem}

For a nonzero ray with generator $N$, Lemmas~\ref{L:DescentNilpOrbits} and~\ref{L:CompareBBKT} give two definable maps with a common source,
\[
 \mathcal X_N \xleftarrow{\ \bar\pi\ }
 \Gamma_{\cZ(N)}\bs\cM_N
 \xrightarrow{\ j\ } \Gamma_{\bG}\bs\cM.
\]
The left arrow passes to nilpotent orbits. The right arrow forgets the $N$-polarization and has finite fibers, so it cannot factor through the positive-dimensional fibers of $\bar\pi$.

Theorem~\ref{T:KUSpaceDef} thus gives the Kato--Usui space
$\Gamma\backslash D_\Xi$ a canonical $\bR_{\mathrm{an,exp}}$-definable
LAC structure extending the prescribed definable structures on the
strata in \eqref{E:KUStrata}. Next we have the following theorem on definability of the
extended period map $\Phi^{\mathrm{KU}}$ in \eqref{E:KUextenddiagram}
with respect to this structure.

\begin{theorem}\label{T:KUMapDef}
    The map $\Phi^{\mathrm{KU}}: B^{\leq 1}\rightarrow \Gamma\backslash D_\Xi$ extending $\Phi: B\rightarrow \Gamma\backslash D$ is a morphism of $\bR_{\mathrm{an,exp}}$-definable LAC spaces.
\end{theorem}
We will reduce the proofs of Theorems~\ref{T:KUSpaceDef} and~\ref{T:KUMapDef} to a
local chart construction.

\subsection{Definability of \texorpdfstring{$\Gamma\backslash D_\Xi$}{the Kato--Usui space}}
\label{SS:DefKUSpace}
We start with any $N\in\{N_1,\ldots,N_k\}$, any fixed $\bR$-split LMHS $(N;F_0)$, any pair of $(N;F_0)$-adaptive open $\bR_\mathrm{alg}$-definable Siegel sets $\fS_0^-\cdot \varphi_0, \fS_0^+\cdot \varphi_0\subset D$ satisfying the condition \eqref{E:SiegelPair} of Section \ref{S:StrOpenConstr}, and any generalized fundamental set $\fF_N\cdot F_0\subset \cC_\bR\subset \cM_{N,\bR}$ for the connected component $\cC\subset\cM_N$ containing $F_0$ as in \eqref{E:FundSetNLMHS}.

Suppose $T=T(0;N,F_0)=T^0\sqcup T^*\subset E_N$ is a distinguished neighborhood of $(0,F_0)$ constructed from the above data. It is strongly open in $E_N$ by Theorem~\ref{T:SiegelPropertyStrongNBH}~(3). We also allow $N=0$, in which case $T=T(0;0,F_0)=\fS_0^+\cdot\varphi_0\subset D\simeq E_0$ is an open semialgebraic Siegel set of $D$, and we put $T^*:=T$ and $T^0:=\emptyset$. We will show:
\begin{lemma}\label{L:DefStrT}
    The subset $T\subset E_N\subset\bC\times\check{D}$ is $\bR_{\mathrm{an,exp}}$-definable. For $N=0$, $T^*=T$ is open in $D$. For $N\ne0$, $T^*$ is an $\bR_{\mathrm{an,exp}}$-definable open subset of $\bC^{*}\times\check{D}$, and $T^0$ is an $\bR_{\mathrm{alg}}$-definable open subset of $\{0\}\times \cM_N$.
\end{lemma}
\begin{proof}
    For $N=0$ the set $T$ is semialgebraic by assumption, so we assume $N\neq0$. The set $(\fS_0^-\cdot\varphi_0)^{\mathrm{asy}}$ of \eqref{E:AsySiegelSet} is defined by a first-order formula over the real field in terms of the semialgebraic set $\fS_0^-\cdot\varphi_0$ and the algebraic map $(y,F)\mapsto\exp(\bi yN)\cdot F$, hence it is semialgebraic. The same holds for $\cM_N$, for $r_{\mathrm{Sch}}^{-1}(\fF_N\cdot F_0)$ by Corollary~\ref{P:LMHSHodgeVarietyDef}, and for relative interiors of semialgebraic subsets of $\cM_N$. Therefore the set $T^0$ in \eqref{E:BoundaryStrataNBH} is $\bR_{\mathrm{alg}}$-definable, and it is open in $\{0\}\times\cM_N$ by construction.

    Next, the function $y(q)=-\frac{1}{2\pi}\log|q|$ is $\bR_{\exp}$-definable on $\bC^*$, and $\fS_0^+\cdot\varphi_0$ is a semialgebraic open subset of $\check{D}$. Hence the set $T^*$ in \eqref{E:OpenStrataNBH} is an $\bR_{\mathrm{an,exp}}$-definable open subset of $\bC^*\times\check{D}$.
\end{proof}
Now consider the torsor map $\Theta_N:E_N\rightarrow \Gamma_N\backslash D_N$ and the natural map $\iota_N: \Gamma_N\backslash D_N\rightarrow \Gamma\backslash D_\Xi$. Denote
\begin{equation}\label{E:DistinguishedImage}
\pi_T:=(\iota_N\circ \Theta_N)|_T:T\longrightarrow\Gamma\backslash D_\Xi,
\ \mathcal{W}_T:=\pi_T(T)\subset \Gamma\backslash D_\Xi.
\end{equation}
Since $T$ is strongly open, $\Theta_N$ is a torsor and $\iota_N$ is a local isomorphism, the set $\mathcal{W}_T$ is open in $\Gamma\backslash D_\Xi$. For $N\ne0$, by construction,
\[
\mathcal{W}_T\cap\mathcal X^\circ=\pi_T(T^*),
\ \mathcal{W}_T\cap\mathcal X_N=\pi_T(T^0),
\]
and $\mathcal{W}_T$ does not meet the other strata of \eqref{E:KUStrata}. For $N=0$ only the first equality is needed. The first step is to compare $T$ with the definable structures fixed on the strata.

\begin{lemma}\label{L:StratumMaps}
The restrictions of $\pi_T$ to different strata
\[
\pi_T|_{T^*}:T^*\longrightarrow\mathcal X^\circ,
\ \pi_T|_{T^0}:T^0\longrightarrow\mathcal X_N
\]
are holomorphic and $\bR_{\mathrm{an,exp}}$-definable, where the second map is considered only for $N\ne 0$.
\end{lemma}
\begin{proof}
    Both maps are holomorphic by construction. For $N=0$ the assertion is contained in Theorem \ref{T:BKTmain2}, so we assume $N\neq0$. Let $(q,F)\in T^*$ and write $q=\exp(2\pi\bi(x+\bi y))$ with $x=x(q)\in[0,1)$ and $y=y(q)$. By \eqref{E:1dimtorsormap}, $\pi_T(q,F)$ is the class of
    \[
    e^{x(q)N}\exp(\bi y(q)N)\cdot F\in e^{[0,1]N}\fS_0^+\cdot\varphi_0.
    \]
    The functions $x(q)$ and $y(q)$ are $\bR_{\mathrm{an,exp}}$-definable on $\bC^*$, so the map
    \[
    T^*\longrightarrow D,\ (q,F)\longmapsto e^{x(q)N}\exp(\bi y(q)N)\cdot F
    \]
    is $\bR_{\mathrm{an,exp}}$-definable. Note that the chosen argument $x(q)$ need not be continuous. As in the proof of Theorem~\ref{T:SiegelPropertyStrongNBH}~(1), its image is contained in a Siegel set of $D$ whose projection to $\mathcal X^\circ=\Gamma\backslash D$ is $\bR_{\mathrm{alg}}$-definable by Theorem \ref{T:BKTmain2} and Remark \ref{R:SiegelBasePoint}. Hence $\pi_T|_{T^*}$ is $\bR_{\mathrm{an,exp}}$-definable.

For the boundary part, we have $T^0\subset\{0\}\times r_{\mathrm{Sch}}^{-1}(\fF_N\cdot F_0)$, and the composition
    \[
    r_{\mathrm{Sch}}^{-1}(\fF_N\cdot F_0)\longrightarrow\Gamma_{\cZ(N)}\backslash\cM_N\longrightarrow\Gamma_{\cZ(N)}\backslash\cB(N)=\mathcal X_N
    \]
    is $\bR_{\mathrm{alg}}$-definable by Corollary~\ref{P:LMHSHodgeVarietyDef} and Lemma \ref{L:DescentNilpOrbits} (3).
\end{proof}

For $N\ne0$ the maps of Lemma \ref{L:StratumMaps} are not injective: the fibers of $\pi_T$ contain the intersections of $T$ with the orbits of the action \eqref{Eqn:torsoraction} of $\bC N$ on $E_N$, which are one-dimensional. The charts required by Definition \ref{def:definable-LAC} are provided by the next statement. To avoid a clash with the notation $\varphi$ for base points of $D$, charts of $\Gamma\backslash D_\Xi$ are denoted by $\kappa$.

\begin{prop}[]\label{P:DefLACCharts}
The open set $\mathcal{W}_T$ defined in \eqref{E:DistinguishedImage} is a finite union of open subsets $U\subset\Gamma\backslash D_\Xi$, each admitting a chart
\[
\kappa:(U,\mathcal O_{\Gamma\backslash D_\Xi}|_U)\xrightarrow{\sim}(V,\mathcal O_Z|_V)
\]
with local presentation $V\subset S\subset Z\hookrightarrow\Omega\subset\bC^n$
as in Definition~\ref{def:LAC}, satisfying the following conditions.
\begin{enumerate}
    \item $V$ is an $\bR_{\mathrm{an,exp}}$-definable subset of $\bC^n\simeq\bR^{2n}$.
    \item For every stratum $\mathcal Z\in\{\mathcal X^\circ,\mathcal X_{N_1},\ldots,\mathcal X_{N_k}\}$, the set $\kappa(U\cap\mathcal Z)$ is an $\bR_{\mathrm{an,exp}}$-definable locally closed complex submanifold of $\bC^n$, and
    \[
    \kappa^{-1}:\kappa(U\cap\mathcal Z)\longrightarrow\mathcal Z
    \]
    is an $\bR_{\mathrm{an,exp}}$-definable biholomorphism onto an open subset of $\mathcal Z$.
\end{enumerate}
Moreover, we can choose the cover so that for each $V$ there are
a definable subset $\widehat V$ of a Euclidean space and a continuous
definable surjection $p_V:\widehat V\to V$ with the following property.
For every sequence $v_n\to v$ in $V$ there are a subsequence and lifts satisfying
\begin{equation}\label{E:ChartSequenceLifts}
 \hat v_j\longrightarrow\hat v\ \text{in }\widehat V,\ 
 p_V(\hat v_j)=v_{n_j},\ p_V(\hat v)=v.
\end{equation}
Here $\widehat V$ carries the ordinary topology, and the quotient topology
on $V$ under $p_V$ coincides with the topology induced by the strong
topology of $S$ as in Definition~\ref{def:LAC}~(2).
\end{prop}

\begin{remark}\label{R:ChartLiftModel}
To visualize \eqref{E:ChartSequenceLifts}, consider
$S=(\bC^*\times\bC)\cup\{(0,0)\}$ with the strong topology of
\cite[Example~3.1.3]{KU08}. On the real slice $V\subset S$ given by
$q,z\geq0$ and $r=(q^2+z^2)^{1/2}\leq\tfrac12$, use coordinates $(r,q)$.
In coordinates $(r,\beta)$ on $\sH_V$ as in
Definition~\ref{D:HornSpace}, the auxiliary projection takes the form
\[
 p_V:\sH_V=[0,\tfrac12]\times(0,1]\longrightarrow V,\ 
 (r,\beta)\longmapsto(r,r^{1/\beta}).
\]
The map $p_V$ satisfies \eqref{E:ChartSequenceLifts} and gives an
alternative construction of the strong topology on $V$. Starting with
the ordinary topology on $\sH_V$, we collapse the edge
$\{0\}\times(0,1]$ to the origin of $V$. The resulting quotient topology
is precisely the topology induced on $V$ by the strong topology of $S$
(see Proposition~\ref{P:HornSpace}~(b), restricted to the closed slice $V$).
\end{remark}

Below we will sketch the construction of the charts in Proposition~\ref{P:DefLACCharts}. The full proof of Proposition \ref{P:DefLACCharts} will be deferred to Section~\ref{SS:ProofPropDefLACCharts} after the necessary preparations.

For $N=0$, we use the charts of $\mathcal X^\circ$ given by
Theorem~\ref{T:BKTsummary} and take $p_V=\tId$.
In this case the chart lemma of Bakker--Brunebarbe--Tsimerman
\cite[Proposition~2.57 and Corollary~2.59]{BBT22} also applies directly
to the definable \'etale map $\pi_T:T\to\mathcal X^\circ$ of
Lemma~\ref{L:StratumMaps}. It gives a finite definable open cover
$T=\bigcup_i T_i$ such that each $\pi_T|_{T_i}$ is an open immersion.

For $N\ne0$, we seek slices of the torsor $\Theta_N$ of the form
\[
 \cT\subset E_N\cap(\bC\times\cH),\ 
 \cT\cap E_N^*\ne\emptyset,\ 
 \cT\cap E_N^0\ne\emptyset,
\]
where $\cH$ is a Schubert slice in an open Schubert cell
$\mathscr S\subset\check D$ as in Definition~\ref{D:SchubertSlice}.
Thus $\cH$ meets each $\exp(\bC N)$-orbit in $\mathscr S$ in exactly
one point. We choose $\cT$ so that $\Theta_N|_{\cT}$
is an isomorphism onto an open subset of $\Gamma_N\backslash D_N$, but the local isomorphism $\iota_N$ may still identify distinct points of
$\Theta_N(\cT)$. We therefore seek a finite cover of $\cT$ by definable
strongly open subsets $\cT_i$ such that
$(\iota_N\circ\Theta_N)|_{\cT_i}$ is injective for each $i$. We will leave more details to Section~\ref{S:chart-lemma}. For the remainder of this section we assume Proposition~\ref{P:DefLACCharts}.

To prove Theorem~\ref{T:KUSpaceDef} we need only properties (1) and (2) in Proposition \ref{P:DefLACCharts}.
\eqref{E:ChartSequenceLifts} is used in the proof of Theorem~\ref{T:KUMapDef} when we need to recover the graph of $\Phi^{\mathrm{KU}}$ from that of $\Phi$. We begin with the compatibility lemma of the charts in Proposition \ref{P:DefLACCharts}.

\begin{lemma}[]
\label{L:DefStrOverlap}
Let \(\kappa_a:U_a\rightarrow V_a\), \(a=1,2\), be two charts of
\(\Gamma\backslash D_\Xi\) as in Definition \ref{def:LAC} which satisfy
the properties (1) and (2) of Proposition \ref{P:DefLACCharts}. The
charts may come from distinguished neighborhoods associated with the
same or with different elements of \(\{0,N_1,\ldots,N_k\}\).

Then \(\kappa_a(U_1\cap U_2)\) is an
\(\mathbb R_{\mathrm{an},\exp}\)-definable subset of \(V_a\) for
\(a=1,2\), and the transition map
\[
    \kappa_2\circ\kappa_1^{-1}:
    \kappa_1(U_1\cap U_2)\longrightarrow\kappa_2(U_1\cap U_2)
\]
is \(\mathbb R_{\mathrm{an},\exp}\)-definable. Moreover, for every
stratum \(\mathcal Z\) of \eqref{E:KUStrata}, it restricts to a definable
biholomorphism between the definable locally closed complex
submanifolds \(\kappa_1(U_1\cap U_2\cap\mathcal Z)\) and
\(\kappa_2(U_1\cap U_2\cap\mathcal Z)\).
\end{lemma}

\begin{proof}
We first assume that each \(U_a\) meets at most one boundary stratum
as this is the case for the charts obtained from distinguished neighborhoods
in Proposition~\ref{P:DefLACCharts}. Let \(N,N'\in\{0,N_1,\ldots,N_k\}\)
correspond to \(U_1,U_2\), respectively, taking \(0\) for a chart
contained in \(\mathcal X^\circ\) and \(N_j\) for one meeting
\(\mathcal X_{N_j}\).
Write
\[
    I_1:=\kappa_1(U_1\cap U_2)\subset V_1,\ 
    I_2:=\kappa_2(U_1\cap U_2)\subset V_2.
\]
Put \(\delta:=\kappa_2\circ\kappa_1^{-1}:I_1\to I_2\) and write
\(\kappa_{a,\mathcal Z}:=\kappa_a|_{U_a\cap\mathcal Z}\) for each
stratum \(\mathcal Z\) of \eqref{E:KUStrata}.

\emph{Case 1. \(N\ne N'\).}
By \eqref{E:KUStrata}, no boundary stratum meets both \(U_1\) and
\(U_2\). Hence
\[
    U_1\cap U_2=(U_1\cap\mathcal X^\circ)\cap(U_2\cap\mathcal X^\circ).
\]
By Proposition~\ref{P:DefLACCharts}~(2), the restrictions
\(\kappa_{a,\mathcal X^\circ}\), \(a=1,2\), are
\(\bR_{\mathrm{an,exp}}\)-definable charts for the BKT structure
on \(\mathcal X^\circ=\Gamma\backslash D\) of Theorem~\ref{T:BKTmain2}.
Thus \(U_1\cap U_2\) is definable and open
in \(\mathcal X^\circ\), each \(I_a\) is a definable open subset of
\(\kappa_a(U_a\cap\mathcal X^\circ)\), and
\[
    \delta=\kappa_{2,\mathcal X^\circ}\circ
    \kappa_{1,\mathcal X^\circ}^{-1}:I_1\xrightarrow{\sim}I_2
\]
is a definable biholomorphism.

\emph{Case 2. \(N=N'\).}
For \(N=0\) the preceding argument applies. Suppose \(N\ne0\).
For each \(\mathcal Z\in\{\mathcal X^\circ,\mathcal X_N\}\),
Proposition~\ref{P:DefLACCharts}~(2) gives definable biholomorphisms
\[
    \kappa_{a,\mathcal Z}:U_a\cap\mathcal Z
    \xrightarrow{\sim}\kappa_a(U_a\cap\mathcal Z).
\]
Since \(U_1\cap U_2\cap\mathcal Z\) is the intersection of two
definable open subsets of \(\mathcal Z\), each
\[
    I_{a,\mathcal Z}:=\kappa_a(U_1\cap U_2\cap\mathcal Z)
\]
is definable and open in \(\kappa_a(U_a\cap\mathcal Z)\), hence is a
definable locally closed complex submanifold. Moreover,
\[
    \delta|_{I_{1,\mathcal Z}}=
    \kappa_{2,\mathcal Z}\circ\kappa_{1,\mathcal Z}^{-1}:
    I_{1,\mathcal Z}\xrightarrow{\sim}I_{2,\mathcal Z}
\]
is a definable biholomorphism. Taking the union over the two strata
gives the definability of \(I_a\) and of the graph of \(\delta\).

For arbitrary charts satisfying (1) and (2) of
Proposition~\ref{P:DefLACCharts}, we apply the argument of Case~2 with
\(\mathcal Z\) ranging over the finitely many strata of \eqref{E:KUStrata}.
\end{proof}

\begin{remark}
The two charts in Lemma~\ref{L:DefStrOverlap} are compatible in the
sense of Definition~\ref{def:definable-LAC}. Indeed, by
Definition~\ref{def:LAC}~(4),
\(\delta=\kappa_2\circ\kappa_1^{-1}\) is an
isomorphism of locally ringed spaces for the strong topology on the
entire overlap. The finite stratifications
\(\{I_{a,\mathcal Z}\}_{\mathcal Z}\) constructed in the proof
give the required definable biholomorphisms on the strata.
\end{remark}

To pass from the charts on each $\mathcal W_T$ to a finite atlas, it remains to cover $\Gamma\backslash D_\Xi$ by finitely many such open sets.
\begin{lemma}\label{L:DefKUspace}
    The Kato--Usui space of nilpotent orbits $\Gamma\backslash D_\Xi$ is covered by finitely many sets of the form $\mathcal{W}_T$, where $T$ ranges over distinguished neighborhoods in $E_N$ with $N\in\{0,N_1,\ldots,N_k\}$.
\end{lemma}
\begin{proof}
Fix $N\in\{N_1,\ldots,N_k\}$. Choose one component $\cC\subset \cM_N$ in each
$\Gamma_{\cZ(N)}$-orbit and a point $F_0\in\cC_\bR$ as in
Theorem \ref{T:NLMHSStructure}. We take the
$\Gamma_\cC$-fundamental set $r_{\mathrm{Sch}}^{-1}(\fF_N\cdot F_0)\subset\cC$
as in Corollary~\ref{P:LMHSHodgeVarietyDef}. By Theorem
\ref{T:SiegelPropertyStrongNBH} (2), there exist finitely many
distinguished neighborhoods $T$ such that
\[
 \bigcup_T\pi_2(T^0)=r_{\mathrm{Sch}}^{-1}(\fF_N\cdot F_0)\subset\cC.
\]
On $T^0$ the map $\pi_T$ is the composition of $\pi_2$ with the
projection to $\Gamma_{\cZ(N)}\bs\cB(N)$. Hence, as $\cC$ varies,
Lemma \ref{L:DescentNilpOrbits} (2) shows that the corresponding
sets $\mathcal W_T$ cover $\mathcal X_N$.

Since there are only finitely many ray representatives, we obtain
a finite cover of the boundary. By Theorem~\ref{T:BKTsummary} and
Remark~\ref{R:ZeroConeNeighborhood}, after possibly adding finitely
many open semialgebraic Siegel sets $T(0;0,F_0)\subset D$, the images
$\mathcal W_T$ cover $\Gamma\backslash D_\Xi$. This proves the lemma.
\end{proof}

\begin{proof}[Proof of Theorem \ref{T:KUSpaceDef}]
    By Lemma \ref{L:DefKUspace}, there are finitely many distinguished neighborhoods $T_1,\ldots,T_m$ such that the open sets $\mathcal{W}_{T_i}$ cover $\Gamma\backslash D_\Xi$. By Proposition \ref{P:DefLACCharts}, each of these open sets is covered by finitely many charts with definable images which satisfy the properties (1) and (2). This gives a finite atlas of the LAC space $\Gamma\backslash D_\Xi$, and by Lemma \ref{L:DefStrOverlap} any two of its charts are compatible in the sense of Definition \ref{def:definable-LAC}. Hence $\Gamma\backslash D_\Xi$ is an $\bR_{\mathrm{an,exp}}$-definable LAC space.

    By property (2) of Proposition \ref{P:DefLACCharts}, the restriction of this atlas to each stratum is a finite definable atlas for the structure fixed on that stratum after \eqref{E:KUStrata}. This gives the assertions (1) and (2) of the theorem. Finally, uniqueness follows directly from Lemma \ref{L:DefStrOverlap}, since the union of any two finite atlases of $\Gamma\backslash D_\Xi$ whose charts satisfy properties (1) and (2) of Proposition \ref{P:DefLACCharts} again satisfies the overlap condition of Definition \ref{def:definable-LAC}.
\end{proof}
\subsection{Definability of the Kato--Usui extended period map}
\label{SS:KUextendedmapDef}

We will prove Theorem \ref{T:KUMapDef} in this section, completing the realization of diagram \eqref{E:KUextenddiagram} in the category of $\bR_{\mathrm{an,exp}}$-definable LAC spaces. We first reduce the definability of a morphism to $\Gamma\backslash D_\Xi$ to its stratum-wise definability.

\begin{lemma}\label{L:MorphismCriterion}
Let $S$ be a complex algebraic variety with a finite partition
\[
    S=\bigsqcup_{\alpha=1}^m S_\alpha
\]
into locally closed algebraic subvarieties. Let $f:S\rightarrow\Gamma\backslash D_\Xi$ be a morphism of locally ringed spaces over $\bC$. Suppose that each $f(S_\alpha)$ is contained in a stratum $\mathcal Z_\alpha$ of \eqref{E:KUStrata} and each restriction $f|_{S_\alpha}:S_\alpha\rightarrow\mathcal Z_\alpha$ is $\bR_{\mathrm{an,exp}}$-definable. Then $f$ is a morphism of $\bR_{\mathrm{an,exp}}$-definable LAC spaces with respect to any finite affine atlas of $S$ and the definable structure of Theorem~\ref{T:KUSpaceDef} on $\Gamma\backslash D_\Xi$.
\end{lemma}
\begin{proof}
    Refine each $S_\alpha$ by taking its smooth locus and then successively the smooth loci of the reduced singular loci. The dimension drops at each step, and the restriction of $f$ to each resulting smooth stratum remains definable. Thus we may assume that all $S_\alpha$ are smooth. For a finite affine atlas $\{U_i\}$ of $S$,
    the stratifications
    \[
        U_i\cap U_j=\bigsqcup_\alpha(U_i\cap U_j\cap S_\alpha)
    \]
    satisfy Definition~\ref{def:definable-LAC}~(2) as the transition
    maps are algebraic isomorphisms. Thus $S$ admits a structure of
    $\bR_{\mathrm{an,exp}}$-definable LAC space.

    Let $\kappa:U\rightarrow V$ be one of the charts of $\Gamma\backslash D_\Xi$ used in the proof of Theorem \ref{T:KUSpaceDef}. For every $\alpha$, the set $U\cap\mathcal Z_\alpha$ is a definable subset of $\mathcal Z_\alpha$ and the restriction of $\kappa$ to it is definable, by property (2) of Proposition \ref{P:DefLACCharts}. Hence $f^{-1}(U)\cap S_\alpha=(f|_{S_\alpha})^{-1}(U\cap\mathcal Z_\alpha)$ is a definable subset of $S_\alpha$, and $\kappa\circ f$ is definable on it. Taking the finite union over $\alpha$, the set $f^{-1}(U)$ and the map $\kappa\circ f:f^{-1}(U)\rightarrow V$ are definable, and the same holds after intersecting with the affine charts of $S$. This is the condition of Definition \ref{def:definable-LAC-morphism}.
\end{proof}

When $B$ is a curve, Lemma~\ref{L:MorphismCriterion} applies directly
to $\Phi^{\mathrm{KU}}$ as $\olB\setminus B$ consists of finitely
many points. For general $B$, we prove Theorem~\ref{T:KUMapDef} by
recovering the graph of $\Phi^{\mathrm{KU}}$ from the graph of $\Phi$
on $B$. To this end we apply the following lemma with
$X=B^{\leq 1}$, $E=B$, $Y=\Gamma\backslash D_\Xi$ and $f=\Phi^{\mathrm{KU}}$.
All definability statements below are in $\bR_{\mathrm{an,exp}}$.

\begin{lemma}[]\label{L:GraphExtension}
Let $X$ and $Y$ be Hausdorff spaces with finite open covers and charts
\[
\begin{aligned}
 X&=\bigcup_{i=1}^r U_i, & \varphi_i&:U_i\xrightarrow{\sim}
 V_i:=\varphi_i(U_i)\subset\bR^{m_i},\\
 Y&=\bigcup_{j=1}^s U'_j, & \varphi'_j&:U'_j\xrightarrow{\sim}
 W_j:=\varphi'_j(U'_j)\subset\bR^{n_j}.
\end{aligned}
\]
Assume that $V_i$ and $W_j$ are definable and, with the topologies
transported by $\varphi_i$ and $\varphi'_j$, admit continuous definable
surjections
\[
 p_{V_i}:\widehat V_i\to V_i,\ 
 p_{W_j}:\widehat W_j\to W_j
\]
as in \eqref{E:ChartSequenceLifts}.
Let $f:X\to Y$ be continuous
and $E\subset X$ a subset such that every point of $X$ is the limit
of a sequence in $E$. If the graph of $f|_E$ is definable in each
pair of charts, then so is the graph of $f$.
\end{lemma}
\begin{proof}
Fix $i,j$ and identify $U_i$ with $V:=V_i$ via $\varphi_i$ and
$U'_j$ with $W:=W_j$ via $\varphi'_j$. Put $p=p_V\times p_W$ and
denote the graphs of $f|_E$ and $f$ in $V\times W$ by $G_E$ and $G$,
respectively.
We claim that
\begin{equation}\label{E:GraphClosure}
  G=p\bigl(\overline{p^{-1}(G_E)}^{\,\widehat V\times\widehat W}\bigr),
\end{equation}
where the closure is taken in the usual topology.
Since $Y$ is Hausdorff and $f$ is continuous, $G$ is closed in
$V\times W$. By continuity of $p$, the set $p^{-1}(G)$ is closed in
$\widehat V\times\widehat W$. Since $G_E\subset G$, it contains
$p^{-1}(G_E)$ and hence its closure. Thus
\[
 \overline{p^{-1}(G_E)}^{\,\widehat V\times\widehat W}\subset p^{-1}(G)
 \quad\Longrightarrow\quad
 p\bigl(\overline{p^{-1}(G_E)}^{\,\widehat V\times\widehat W}\bigr)\subset G.
\]
Conversely, given $(x,f(x))\in G$, choose $x_n\in E$ with $x_n\to x$.
Since $f$ is continuous and the chart domains are open, we may assume
that $(x_n,f(x_n))\in G_E$ for all $n$ after discarding finitely many terms.
Applying \eqref{E:ChartSequenceLifts} to $x_n\to x$ and relabeling
the resulting subsequence, we obtain
\[
 \hat x_n\longrightarrow\hat x\ \text{in }\widehat V,\ 
 p_V(\hat x_n)=x_n,\ p_V(\hat x)=x.
\]
Applying \eqref{E:ChartSequenceLifts} to $f(x_n)\to f(x)$ gives
a further subsequence and lifts satisfying
\[
 \hat y_k\longrightarrow\hat y\ \text{in }\widehat W,\ 
 p_W(\hat y_k)=f(x_{n_k}),\ p_W(\hat y)=f(x).
\]
Since $\hat x_{n_k}\to\hat x$, the pairs
$(\hat x_{n_k},\hat y_k)\in p^{-1}(G_E)$ converge to $(\hat x,\hat y)$.
Hence
\[
 (x,f(x))=p(\hat x,\hat y)\in
 p\bigl(\overline{p^{-1}(G_E)}^{\,\widehat V\times\widehat W}\bigr).
\]
This proves \eqref{E:GraphClosure} and the definability follows immediately.
\end{proof}

\begin{proof}[Proof of Theorem \ref{T:KUMapDef}]
By Theorem \ref{T:KUmainthmB}, $\Phi^{\mathrm{KU}}$ is a morphism
of logarithmic manifolds, hence a continuous morphism of locally
ringed spaces over $\bC$. Take affine charts on $B^{\leq 1}$ with
$p_V=\tId$, and the charts of Proposition~\ref{P:DefLACCharts}
on $\Gamma\backslash D_\Xi$.

Every point of $B^{\leq 1}$ is a limit of a sequence in $B$.
The restriction of $\Phi^{\mathrm{KU}}$ to $B$ is the period map
$\Phi$ which is $\bR_{\mathrm{an,exp}}$-definable as a map to
$\mathcal X^\circ$ by Theorem \ref{T:BKTsummary}. By Proposition
\ref{P:DefLACCharts} (2), its graph is definable in each pair
of the chosen charts. Lemma \ref{L:GraphExtension} applied with
$E=B$ gives the same conclusion for $\Phi^{\mathrm{KU}}$.
The theorem now follows from Definition~\ref{def:definable-LAC-morphism}.
\end{proof}

%% file: sections/sec6-uniform-estimates-for-nilpotent-orbits-in-siegel-sets.tex
\section{Uniform estimates for nilpotent orbits in Siegel sets}\label{SS:StrongOpenness}

Starting from Lemma~\ref{L:SchmidComponent}, we prove a uniform estimate
for nilpotent orbits with two applications. On $\cM_N$ it gives the
inclusions used in Lemma~\ref{L:AsymptoticInterior} and
Theorem~\ref{T:SiegelPropertyStrongNBH}~(2). In the ambient space
$\check D$ the same estimate allows us to apply Kato--Usui's criterion
\cite[\S3.1.4 and Proposition~3.1.5~(ii)]{KU08}
to prove that $T(0;N,F_0)$ is strongly open in $E_N$
(Theorem~\ref{T:SiegelPropertyStrongNBH}~(3)).

Throughout this section, assume that $N\ne 0$ and that
$(N;F_0)$ is an $\bR$-split LMHS. Let $Y_0\in\fg_\bR$ and
$L_{W,0}\leq P_W$ be its grading element and the corresponding Levi
subgroup as in \eqref{E:LeviDecompF0}, and set
$\varphi_0:=\exp(\bi N)\cdot F_0\in D$. We have
\[
\begin{aligned}
\exp\left(-\frac{1}{2}\log(y)Y_0\right)\cdot F_0
&=F_0,\\
\operatorname{Ad}\left(
\exp\left(-\frac{1}{2}\log(y)Y_0\right)
\right)N
&=yN,\\
\exp(\bi yN)\cdot F_0
&=
\exp\left(-\frac{1}{2}\log(y)Y_0\right)
\cdot\varphi_0.
\end{aligned}
\]

Fix an $(N;F_0)$-adaptive Siegel triple $(P_0,A_0,K_0)$. Let $U_0$ and $M_0$ denote the corresponding unipotent and reductive horospherical factors as in Section~\ref{S:classicalsiegel}. Choose a pair of open semialgebraic Siegel sets $(\fS_0^-\subset \fS_0^+\subset G)$ as in \eqref{E:SiegelPair}, that is,
\[
\fS_0^\pm=\Omega^\pm A_{0,t_\pm}K_0,
\ \Omega^\pm\subset U_0M_0,
\ \overline{\Omega^-}\subset\Omega^+,
\ 0<t_+<t_-<1.
\]
For $q\neq0$, recall that $y(q)=-\frac{1}{2\pi}\log|q|$ and that the punctured piece defined in
\eqref{E:OpenStrataNBH} is
\[
T(0;N,F_0)^*
=
\left\{
(q,F)\in \bC^*\times\check{D}:
0<|q|<e^{-2\pi},\
\exp(\bi y(q)N)\cdot F
\in\fS_0^+\cdot\varphi_0
\right\}.
\]
We also fix a fundamental set $\fF_N\cdot F_0\subset \cC_\bR\subset \cM_{N,\bR}$, so that $T(0;N,F_0)^0=\{0\}\times\cA_{N,F_0}$ with $\cA_{N,F_0}$ open in $\cM_N$ as in \eqref{E:BoundaryStrataNBH}.

\subsection{A uniform estimate for nilpotent orbits}\label{SS:UniformEstimate}
At a boundary point $(0,F_*)\in T(0;N,F_0)^0$, the orbit
$\exp(\bi yN)\cdot F_*$ eventually lies in $\fS_0^-\cdot\varphi_0$.
We will prove that passing to $\fS_0^+\cdot\varphi_0$ makes this
inclusion uniform on a neighborhood of $F_*$ in $\cM_N$ and allows
perturbations in $\check D$ of size $c y^{-d_0}$.

Fix a Hermitian metric on $V_\bC$ and let $\operatorname{pr}_{F^p}$
denote the orthogonal projector onto $F^p$. We use the embedding
$\Pi$ and the induced semialgebraic distance $d$ on $\check D$ given by
\[
 \Pi(F):=\bigl(\operatorname{pr}_{F^p}\bigr)_p,\qquad
 d(F,F'):=\|\Pi(F)-\Pi(F')\|,
\]
where $p$ ranges over the jumps of the filtration.

\begin{lemma}\label{L:UniformSiegelEstimate}
Let $F_*\in(\fS_0^-\cdot\varphi_0)^{\mathrm{asy}}\cap\cM_N$.
There exist a relatively open neighborhood $V$ of $F_*$ in $\cM_N$
with compact semialgebraic closure $K:=\overline V\subset\cM_N$
and constants $c>0$, $d_0\geq0$ and $y_{\min}>1$ such that for all
$F'\in\check D$ and $y>y_{\min}$,
\begin{equation}\label{E:UniformSiegelEstimate}
 d(F',K)<c y^{-d_0}
 \quad\Longrightarrow\quad
 \exp(\bi yN)\cdot F'\in\fS_0^+\cdot\varphi_0.
\end{equation}
If $F_*\in\cA_{N,F_0}$, we may take $K\subset\cA_{N,F_0}$.
\end{lemma}

We prove Lemma~\ref{L:UniformSiegelEstimate} in three steps. We first
normalize the nilpotent orbits using Schmid's splitting
$r_{\mathrm{Sch}}\colon\cM_N\to\cM_{N,\bR}$. We then prove local
uniform convergence of the horospherical coordinates
after rescaling the $A_0$-factor. Finally, we use semialgebraicity
to bound from below the distance from $K$ to the set of flags
for which the inclusion in \eqref{E:UniformSiegelEstimate} fails.

Fix $F_*$ as in Lemma~\ref{L:UniformSiegelEstimate}. For $F\in\cM_N$ near
$F_*$, put $\widetilde F=r_{\mathrm{Sch}}(F)$ and let $Y(F)$ be the
grading element of $(N;\widetilde F)$. Choosing local real-analytic
sections of $G\to D$ near $\exp(\bi N)\cdot\widetilde F_*$ and of
$M_0\to M_0/(M_0\cap K_0)$, we may write
\[
\exp(\bi N)\cdot\widetilde F
=
u(F)a(F)m(F)k(F)\cdot\varphi_0,
\]
where the factors $u(F)\in U_0$, $a(F)\in A_0$, $m(F)\in M_0$ and
$k(F)\in K_0$ depend real-analytically on $F$. Although $m(F)$ and
$k(F)$ depend on the chosen sections, the coset $m(F)(M_0\cap K_0)$
is intrinsic. By right-$(M_0\cap K_0)$-invariance of $\Omega^\pm$
in \eqref{E:SiegelPair}, membership of $u(F)m(F)$ in $\Omega^\pm$
is independent of the choice of section. Put
\[
 p(F):=u(F)a(F)m(F)\in P_0,\qquad
 s(y):=\exp\left(-\tfrac12\log(y)Y_0\right)\in A_0.
\]
For $y>0$, define the normalized nilpotent orbit by
\begin{equation}\label{E:ExactNonsplitNormalization}
 r(F,y):=s(y)^{-1}p(F)^{-1}\exp(\bi yN)\cdot F\in\check D.
\end{equation}

The following normalization argument is inspired by the proof of
\cite[Lemma~(9.68)]{Sch73}. Using the functorial splittings recalled
in Section~\ref{S:sec03}, we additionally establish real-analytic
dependence on the limiting Hodge filtration $F$.

\begin{lemma}\label{L:OrbitNormalization}
There exist an open neighborhood $V_0\subset\cM_N$ of $F_*$ and
$\epsilon>0$ such that $Y(F)=\operatorname{Ad}(p(F))Y_0$ for all $F\in V_0$
and the map $(F,t)\mapsto r(F,t^{-2})$ on $V_0\times(0,\epsilon)$
extends to a real-analytic map $V_0\times(-\epsilon,\epsilon)\to D$
with value $k(F)\cdot\varphi_0$ at $t=0$.
\end{lemma}
\begin{proof}
We use only the grading argument in the proof of Proposition~\ref{P:ZeroSliceImage}, which is independent of Lemma~\ref{L:UniformSiegelEstimate}. Both $Y(F)$ and
$\operatorname{Ad}(p(F))Y_0$ grade $W(N)[-l]$ and are sent to their
negatives by the Cartan involution of $p(F)K_0p(F)^{-1}$. Their
difference belongs to $\operatorname{Lie}(U_W)$, which this involution
takes to the Lie algebra of the opposite unipotent radical. Hence
$Y(F)=\operatorname{Ad}(p(F))Y_0$ and
\begin{equation}\label{E:UniformSplitOrbit}
 \exp(\bi yN)\cdot\widetilde F
 =\exp\left(-\tfrac12\log(y)Y(F)\right)\exp(\bi N)\cdot\widetilde F
 =p(F)s(y)k(F)\cdot\varphi_0.
\end{equation}
Write $\d=\d(F,W)$ and $\z=\z(F,W)$. By
Propositions~\ref{P:DeltaSplitting} and~\ref{P:SchmidRealSplitting},
\[
 \widehat F:=r_\d(F)=\exp(-\bi\d)\cdot F,\qquad
 \widetilde F=r_{\mathrm{Sch}}(F)=\exp(\z)\cdot\widehat F.
\]
Let $\sigma(F)\colon\operatorname{Gr}^W V_\bC\to V_\bC$ be the splitting
of $W$ induced by the Deligne bigrading. Since $\d$ lowers both indices,
$\exp(-\bi\d)\sigma(F)=\sigma(\widehat F)$ is real. Hence
$\d=\tfrac{\bi}{2}\log(\overline{\sigma(F)}\sigma(F)^{-1})$,
which is a finite sum since $\overline{\sigma(F)}\sigma(F)^{-1}$
is unipotent. As the Deligne bigrading varies real-analytically with
$F$, so do $\d$, $\widehat F$ and the Hodge components $\d^{p,q}$
relative to $(W,\widehat F)$. Each $\z^{p,q}$ is a universal Lie polynomial in
the $\d^{a,b}$ with $a,b<0$. For instance, by \cite[\S1.2.3]{KNU11},
\[
 \z^{-1,-1}=0,\
 \z^{-1,-2}=-\tfrac{\bi}{2}\d^{-1,-2},\
 \z^{-2,-1}=\tfrac{\bi}{2}\d^{-2,-1}.
\]
Thus $F=\exp(\bi\d)\exp(-\z)\cdot\widetilde F$ with both $\d$ and $\z$
real-analytic in $F$.

For $X\in\{\d,\z\}$, compatibility with the polarization $Q$ gives
$X\in\fg_\bR$. Since $X\in\Lambda^{-1,-1}_{(F,W)}$ lowers both
Deligne indices, $X(W_k)\subset W_{k-2}$ for every $k$. It follows that
\[
 \eta(F):=\log\bigl(\exp(\bi\d)\exp(-\z)\bigr)\in W_{-2}\fg_\bC.
\]
By functoriality of the two splittings, $\eta(F)$ commutes with $N$.
Decomposing $\eta(F)$ into eigenspaces of
$\operatorname{ad}Y(F)$, we obtain
\[
F=\exp(\eta(F))\cdot\widetilde F,
\ \eta(F)=\sum_{j\geq2}\eta_{-j}(F),
\]
where $[Y(F),\eta_{-j}(F)]=-j\eta_{-j}(F)$ and each $\eta_{-j}(F)$
is real-analytic in $F$. Thus
\[
 \operatorname{Ad}(s(y)^{-1})\operatorname{Ad}(p(F)^{-1})\eta_{-j}(F)
 =y^{-j/2}\operatorname{Ad}(p(F)^{-1})\eta_{-j}(F).
\]
Since $\eta(F)$ commutes with $N$, we have
$\exp(\bi yN)\cdot F=\exp(\eta(F))\exp(\bi yN)\cdot\widetilde F$.
Substituting \eqref{E:UniformSplitOrbit} into this identity and using
the definition of $r(F,y)$ in \eqref{E:ExactNonsplitNormalization}, we obtain
\[
 r(F,y)=\exp\left(\sum_{j\geq2}
 y^{-j/2}\operatorname{Ad}(p(F)^{-1})\eta_{-j}(F)\right)k(F)\cdot\varphi_0.
\]
Setting $t=y^{-1/2}$, the exponent is a polynomial in $t$ with
coefficients real-analytic in $F$, vanishing at $t=0$. Since $D$ is
open in $\check D$ and $k(F)\cdot\varphi_0\in D$, this gives the
asserted extension after shrinking $V_0$ and $\epsilon$.
\end{proof}

We now use Lemma~\ref{L:OrbitNormalization} to show that, after rescaling
the $A_0$-factor by $s(y)^{-1}$, the horospherical coordinates of
$\exp(\bi yN)\cdot F$ converge locally uniformly in $F$ as $y\to\infty$.
This will allow us to choose a single $y_{\min}$ such that
$\exp(\bi yN)\cdot F\in\fS_0^+\cdot\varphi_0$ for all $y>y_{\min}$ and all
$F$ in a neighborhood of $F_*$ in $\cM_N$.

\begin{lemma}\label{L:UniformHorosphericalLimits}
After shrinking $V_0$ and $\epsilon$ in Lemma~\ref{L:OrbitNormalization},
we may write
\begin{equation}\label{E:NormalizedSchmidCoordinates}
 \exp(\bi yN)\cdot F=u(F,y)a(F,y)m(F,y)k(F,y)\cdot\varphi_0
\end{equation}
with factors in $U_0,A_0,M_0,K_0$, respectively. For $t=y^{-1/2}$,
the tuple
\[
 \bigl(u(F,y),s(y)^{-1}a(F,y),m(F,y),k(F,y)\bigr)
\]
extends jointly real-analytically in $(F,t)$ across $t=0$, with value
$\bigl(u(F),a(F),m(F),k(F)\bigr)$ there. In particular, convergence
as $y\to\infty$ is locally uniform in $F$.
\end{lemma}
\begin{proof}
By Lemma~\ref{L:OrbitNormalization}, $k(F)^{-1}\cdot r(F,t^{-2})$
extends real-analytically to $t=0$ with value $\varphi_0$.
Choose a local real-analytic section of $G\to D$ through $1$ at
$\varphi_0$ and apply it to this map.
Multiplication on the left by $k(F)$ gives a lift with value $k(F)$
at $t=0$ for every $F$. Using also a section of
$M_0\to M_0/(M_0\cap K_0)$ through $1$, we may thus factor
$r(F,y)$ for $(F,y^{-1/2})\in V_0\times(0,\epsilon)$, after shrinking
$V_0$ and $\epsilon$, as
\begin{equation}\label{E:NormalizedFlagFactorization}
r(F,y)
=
\widehat u(F,y)\,\widehat a(F,y)\,\widehat m(F,y)\,\widehat k(F,y)
\cdot\varphi_0,
\end{equation}
where the four factors extend jointly real-analytically in $(F,t)$
across $t=0$, with
\begin{equation}\label{E:Componentwiselimit}
 \lim_{y\to\infty}
 \bigl(\widehat u(F,y),\widehat a(F,y),\widehat m(F,y),\widehat k(F,y)\bigr)
 =\bigl(1,1,1,k(F)\bigr).
\end{equation}
Substituting \eqref{E:NormalizedFlagFactorization} into
$\exp(\bi yN)\cdot F=p(F)s(y)\cdot r(F,y)$ from
\eqref{E:ExactNonsplitNormalization} gives
\eqref{E:NormalizedSchmidCoordinates} with
\begin{equation}\label{E:HorosphericalFactors}
\begin{aligned}
 u(F,y)&=u(F)\operatorname{Ad}_{a(F)m(F)s(y)}\widehat u(F,y),\\
 a(F,y)&=s(y)a(F)\widehat a(F,y),\\
 m(F,y)&=m(F)\widehat m(F,y),\\
 k(F,y)&=\widehat k(F,y).
\end{aligned}
\end{equation}
The assertion for $s(y)^{-1}a(F,y)$, $m(F,y)$ and $k(F,y)$ follows
immediately from \eqref{E:Componentwiselimit} and \eqref{E:HorosphericalFactors}.

For $u(F,y)$ we must account for conjugation by $s(y)$.
Fix $F\in V_0$ and apply Lemma~\ref{L:SchmidComponent} to
$(N;F)$ and the $(N;F)$-adaptive Siegel triple
\[
 (P_0,p(F)A_0p(F)^{-1},p(F)K_0p(F)^{-1}).
\]
Here $p(F)k(F)\cdot\varphi_0=\exp(\bi N)\cdot\widetilde F$ and
$Y(F)=\operatorname{Ad}(p(F))Y_0$. If $\widetilde{u}(F,y)$ denotes the
unipotent factor for this triple, the remaining factors are conjugates
by $p(F)$ of elements of $M_0,A_0,K_0$. Comparing in $G/K_0$ the
factorization \eqref{E:SchmidComponent} for this triple with
\eqref{E:NormalizedSchmidCoordinates} for $(P_0,A_0,K_0)$, we obtain
$u(F,y)=\widetilde{u}(F,y)u(F)$ by uniqueness of the $U_0$-coordinate.
Since $\widetilde{u}(F,y)\to 1$ by \eqref{E:SchmidComponentLimit}, we obtain
\begin{equation}\label{E:ComponentlimitU}
 \lim_{y\to\infty}u(F)^{-1}u(F,y)=1.
\end{equation}

To see that the limit in \eqref{E:ComponentlimitU} is locally uniform
in $F$, note that $\log:U_0\xrightarrow{\sim}\operatorname{Lie}(U_0)$
is a polynomial diffeomorphism. Therefore,
\[
 \operatorname{Ad}_{a(F)m(F)}\log\widehat u(F,t^{-2})
 =\sum_{m\geq1}\xi_m(F)t^m
\]
converges real-analytically on $V_0\times(-\epsilon,\epsilon)$ after
shrinking $V_0$ and $\epsilon$. Decompose $\operatorname{Lie}(U_0)$
into $\operatorname{ad}(Y_0)$-eigenspaces
$\bigoplus_{r=0}^R\mathfrak{u}_{-r}$ with $-r\leq0$ since $P_0\leq P_W$.
The adjoint action of $s(t^{-2})=\exp(\log(t)Y_0)$ multiplies
$\mathfrak{u}_{-r}$ by $t^{-r}$, giving the Laurent expansion
\[
\log\bigl(u(F)^{-1}u(F,t^{-2})\bigr)=\sum_{k=-R+1}^\infty c_k(F)\,t^k
\ \bigl((F,t)\in V_0\times(0,\epsilon)\bigr),
\]
whose positive-power tail is jointly real-analytic and vanishes at
$t=0$. By \eqref{E:ComponentlimitU}, for each $F\in V_0$ this series
tends to $0$ as $t\to0^+$. Hence $c_k(F)=0$ on $V_0$ for all $k\leq0$.
It follows that $u(F,t^{-2})$ extends jointly real-analytically
across $t=0$ with value $u(F)$, as required.
\end{proof}

\begin{proof}[Proof of Lemma~\ref{L:UniformSiegelEstimate}]
Since $F_*\in(\fS_0^-\cdot\varphi_0)^{\mathrm{asy}}$, we have
$e^{\bi yN}F_*\in\fS_0^-\cdot\varphi_0$ for all $y\gg0$.
Passing to the limits of the horospherical coordinates in
Lemma~\ref{L:UniformHorosphericalLimits} and using the
right-$(M_0\cap K_0)$-invariance of $\Omega^-$ (see the convention
following \eqref{E:SiegelPair}), we obtain
$u(F_*)m(F_*)\in\overline{\Omega^-}\subset\Omega^+$ and
$\chi(a(F_*))\geq t_->t_+$ for every simple root $\chi$ with
$\chi(\exp(Y_0))=1$. By continuity of $u(F),m(F),a(F)$ on $V_0$,
we may choose a relatively open neighborhood $V\Subset V_0$ of $F_*$,
an open set $\Omega'\Subset\Omega^+$ and $t'\in(t_+,t_-)$ such that
for all $F\in\overline{V}$,
\begin{equation}\label{E:SiegelComponentLimit}
\begin{aligned}
&u(F) m(F)\in\Omega'\Subset\Omega^+,\\
&\chi(a(F))\geq t'>t_+ \ \text{for every simple root} \ \chi \ \text{with} \ \chi(\exp(Y_0))=1.
\end{aligned}
\end{equation}
For the remaining simple roots $\chi$ we have $\chi(\exp(-Y_0))>1$ and $\inf_{F\in\overline{V}}\chi(a(F))>0$, and hence
\[
\chi\bigl(s(y)a(F)\bigr)\longrightarrow\infty
\ (y\rightarrow\infty)
\]
uniformly for $F\in\overline{V}$.

By the local uniform convergence in Lemma~\ref{L:UniformHorosphericalLimits}
and \eqref{E:SiegelComponentLimit}, there exists $y_1>1$ such that
\[
 \exp(\bi yN)\cdot F\in\fS_0^+\cdot\varphi_0
 \ (F\in\overline V,\ y>y_1).
\]
We may shrink $V$ so that $K:=\overline V$ is a compact semialgebraic
neighborhood of $F_*$ in $\cM_N$. Indeed $\cM_N$ is semialgebraic
and relatively open in $\widecheck{\cM}_N$ by Section~\ref{S:KUtorsor}.
When $F_*\in\cA_{N,F_0}$, take $K\subset\cA_{N,F_0}$.

For $y>y_1$ put
\[
\begin{aligned}
 Z_y&:=\{F'\in\check D:\exp(\bi yN)\cdot F'\notin\fS_0^+\cdot\varphi_0\},\\
 \rho(y)&:=\min\bigl(\{1\}\cup\{d(F,F'):F\in K,\ F'\in Z_y\}\bigr).
\end{aligned}
\]
The family $Z_y$ is semialgebraic since $\exp(\bi yN)$ is polynomial
in $y$. Each $Z_y$ is closed in $\check D$ and disjoint
from $K$, so $\rho$ is a positive semialgebraic function on $(y_1,\infty)$.
By polynomial boundedness applied to $1/\rho$, there exist $c>0$,
$d_0\geq0$ and $y_{\min}\geq y_1$ such that $\rho(y)\geq c y^{-d_0}$ for
$y>y_{\min}$. Thus $d(F',K)<c y^{-d_0}$ implies $F'\notin Z_y$, proving
\eqref{E:UniformSiegelEstimate}.
\end{proof}

\subsection{Proof of strong openness}\label{SS:ProofStrongOpenness}
\begin{proof}[Proof of Theorem~\ref{T:SiegelPropertyStrongNBH}~(3)]
For $N=0$ the assertion follows from Remark~\ref{R:ZeroConeNeighborhood}.
Assume $N\ne 0$.
The set $T(0;N,F_0)^*$ is open in $\bC^*\times\check D$.
Fix $(0,F_*)\in T(0;N,F_0)^0$. By \eqref{E:BoundaryStrataNBH},
$F_*\in\cA_{N,F_0}\subset(\fS_0^-\cdot\varphi_0)^{\mathrm{asy}}\cap\cM_N$.
Apply Lemma~\ref{L:UniformSiegelEstimate} at $F_*$ with
$K\subset\cA_{N,F_0}$.
Choose a coordinate neighborhood $U\subset\check D$ of $F_*$ and put
\[
 Z=\bC\times U,\qquad A=\{0\}\times U,\qquad
 B=\{0\}\times(\widecheck{\cM}_N\cap U).
\]
By \eqref{E:KUPeriodTorsorsE}, $\widetilde{E}_N\cap Z=(Z\setminus A)\cup B$.
Since $\cM_N$ is open in $\widecheck{\cM}_N$, we may shrink $U$ so that
$B\subset\{0\}\times K\subset T(0;N,F_0)^0$.

Write $d_A,d_B$ for the Euclidean distances to $A,B$ in these coordinates.
By \cite[\S3.1.4 and Proposition~3.1.5~(ii)]{KU08}, it remains to show
that for every integer $m\geq1$, all $(q,F')\in Z\setminus A$
sufficiently near $(0,F_*)$ satisfying
\[
 d_B(q,F')^m<d_A(q,F')=|q|
\]
belong to $T(0;N,F_0)^*$.

Recall the projector embedding $\Pi$ defined just before
Lemma~\ref{L:UniformSiegelEstimate}. Identify $U$ with a Euclidean ball
in the chosen coordinates. Since $\Pi$ is smooth, we may shrink $U$
so that for some $C>0$ the operator norm of its differential satisfies
\[
 \|\mathrm{d}\Pi(F)\|_{\mathrm{op}}
 :=\sup_{\|v\|=1}\|\mathrm{d}\Pi(F)[v]\|\leq C
 \qquad(F\in U).
\]
For each $(0,F)\in B$ we have $F\in K$, so the mean value inequality
on the segment from $F$ to $F'$ gives
\[
 \begin{aligned}
 d(F',K)&\leq d(F',F)=\|\Pi(F')-\Pi(F)\|\\
        &\leq C\|F'-F\|
         \leq C\sqrt{|q|^2+\|F'-F\|^2}.
 \end{aligned}
\]
Taking the infimum over $(0,F)\in B$ and using $d_B(q,F')^m<|q|$, we obtain
\[
 d(F',K)\leq C d_B(q,F')<C|q|^{1/m}
 =C\exp(-2\pi y(q)/m)<c\,y(q)^{-d_0}.
\]
For fixed $m$, the exponential decays faster than any negative power
of $y(q)$, so the last inequality holds for $|q|$ sufficiently small.
Taking $y(q)>y_{\min}$, we obtain
$\exp(\bi y(q)N)\cdot F'\in\fS_0^+\cdot\varphi_0$ by
\eqref{E:UniformSiegelEstimate}. Hence $(q,F')\in T(0;N,F_0)^*$
by \eqref{E:OpenStrataNBH}. This proves strong openness in
$\widetilde{E}_N$, hence in $E_N$.
\end{proof}

%% file: sections/sec7-a-chart-lemma-for-definable-lac-spaces.tex
\section{A chart lemma for definable LAC spaces}\label{S:chart-lemma}

In this section we construct a finite $\bR_{\mathrm{an,exp}}$-definable
atlas on the Kato--Usui space $\Gamma\bs D_\Xi$ compatible with the
definable structure on each stratum given in Section~\ref{S:sec03}.
By Lemmas~\ref{L:DefStrOverlap}
and~\ref{L:DefKUspace}, it suffices to construct the charts on each
$\mathcal W_T$ as in Proposition~\ref{P:DefLACCharts}. To prove this
proposition we establish Theorem~\ref{T:ChartLemma}, which generalizes
the chart lemma of Bakker--Brunebarbe--Tsimerman
\cite[Proposition~2.57 and Corollary~2.59]{BBT22}
to definable LAC spaces with the strong topology of the depth-one
models in Definition~\ref{D:DepthOne}.

In Section~\ref{SS:HornCriterion} we describe the strong topology
by means of the horn space. In Section~\ref{SS:ChartLemma} we use
this description to extend charts from the boundary stratum and prove
Theorem~\ref{T:ChartLemma}. The uniform estimate in
Subsection~\ref{SS:SchubertSlices} allows us to choose finitely many
Schubert slices meeting all the boundary orbits represented in $T$.
In Section~\ref{SS:ProofPropDefLACCharts} we apply
Theorem~\ref{T:ChartLemma} to these slices and use the horn space to
obtain the convergent lifts in \eqref{E:ChartSequenceLifts}, completing the proof of
Proposition~\ref{P:DefLACCharts}. Finally, in
Section~\ref{SS:ChartLemmaConsequences} we justify the change of
atlas in Definition~\ref{def:definable-LAC}.

\subsection{Strong topology and the horn space}\label{SS:HornCriterion}

Throughout this section, \emph{definable} means definable in a fixed
o-minimal structure $\mathcal R\supset\bR_{\mathrm{an,exp}}$ unless
otherwise specified.

We single out the following special case of the analytically constructible
subsets considered in \cite[\S3.1.4]{KU08}, which arises naturally in
the study of one-dimensional nilpotent cones and the associated Kato--Usui spaces.

\begin{definition}\label{D:DepthOne}
A \emph{depth-one model} is a triple $(Z,q,B)$, where $Z$ is a reduced
closed analytic subset of an open set $\Omega\subset\bC^n$, $q$ is a
holomorphic function on $\Omega$ such that $A:=Z\cap\{q=0\}$ is nowhere
dense in $Z$, and $B\subset A$ is a closed analytic subset of $Z$. Write
\[
 S=(Z\setminus A)\cup B,\ S^*=Z\setminus A,\ S^0=B.
\]
We endow $S$ with the strong topology in $Z$ and the sheaf
$\mathcal O_S=\mathcal O_Z|_S$ as in Definition~\ref{def:LAC}.
\end{definition}

\begin{definition}\label{D:DefinableDepthOne}
A depth-one model $(Z,q,B)$ is \emph{definable} if $Z$, $B$ and
$q|_Z$ are $\mathcal R$-definable.
\end{definition}

The following construction is motivated by Kato--Usui's description
of strong neighborhoods of $b\in B$ by inequalities of the form
$\operatorname{dist}(x,B)^m<\operatorname{dist}(x,A)$ on $S^*$
\cite[Example~3.1.3, \S3.1.4 and Proposition~3.1.5~(ii)]{KU08}.

\begin{definition}\label{D:HornAtPoint}
Let $(Z,q,B)$ be a depth-one model and let $d_B$ denote the Euclidean
distance to $B$, with $d_B\equiv1$ if $B=\emptyset$. For $x\in S^*$ define
\[
 w(x):=\min\Bigl\{1,
 \ \frac{\log\min\{d_B(x),\tfrac12\}}{\log\min\{|q(x)|,\tfrac12\}}\Bigr\}.
\]
For $b\in B$, $0<\a\leq1$ and $\e>0$, we call the set
\[
 H_\a(b,\e):=\{x\in S^*:|x-b|<\e,\ w(x)\geq\a\}
 \cup\{x\in B:|x-b|<\e\}
\]
the \emph{Kato--Usui horn} at $b$, or simply the \emph{horn} at $b$.
\end{definition}

Note that the function $w:S^*\to(0,1]$ is continuous and is definable if the
model is definable. Moreover, we have
\begin{equation}\label{E:HornInequality}
 w(x)\geq\a\iff
 \min\{d_B(x),\tfrac12\}\leq\min\{|q(x)|,\tfrac12\}^{\a}.
\end{equation}
Thus near $b$ the condition on $S^*$ is $d_B(x)\leq|q(x)|^\a$.

\begin{example}\label{E:QuadraticHorn}
Let $Z=\Delta\times\bC$ with coordinates $(x,z)$, $q(x,z)=x^2+x^4$
and $B=\{(0,0)\}$. For $x\in[0,\tfrac13]\subset\bR$,
\eqref{E:HornInequality} gives
\[
 (x,z)\in H_{1/2}((0,0),\tfrac12)
 \iff x^2+|z|^2\leq x^2+x^4
 \iff |z|\leq x^2.
\]
The shaded region below is the intersection of the horn at $(0,0)$
with the real slice $[0,\tfrac13]\times\bC$. Its cross sections
perpendicular to the $x$-axis are discs of radius $x^2$ in the complex
$z$-plane.
\[
\begin{tikzpicture}[>=stealth,font=\small]
  \definecolor{hornblue}{RGB}{36,86,121}
  \shadedraw[draw=hornblue,thick,top color=hornblue!27,
    middle color=hornblue!6,bottom color=hornblue!55]
    (0,0) .. controls (2.2,0) and (4.4,0.55) .. (6.6,1.65)
    -- (6.6,-1.65) .. controls (4.4,-0.55) and (2.2,0) .. (0,0);
  \foreach \t in {0.35,0.55,0.72,0.87}{
    \begin{scope}[shift={({6.6*\t},0)},scale={\t*\t}]
      \draw[hornblue!55,densely dashed] (0,1.65)
        arc[start angle=90,end angle=-90,x radius=0.54,y radius=1.65];
      \draw[hornblue!85] (0,1.65)
        arc[start angle=90,end angle=270,x radius=0.54,y radius=1.65];
    \end{scope}
  }
  \draw[hornblue,thick,fill=hornblue!13] (6.6,0)
    ellipse [x radius=0.54,y radius=1.65];
  \draw[dashed,thin] (0,0) -- (6.6,0);
  \draw[->] (6.6,0) -- (8,0) node[right] {$x$};
  \fill (0,0) circle (1.3pt) node[left] {$(0,0)$};
  \fill (6.6,0) circle (1pt);
  \draw[->] (6.6,0) -- (6.6,1.65) node[midway,right] {$\tfrac19$};
  \node[below] at (6.6,-1.65) {$x=\tfrac13$};
  \draw[<-] (4.2,0.668) -- (3.65,1.22) -- (3.25,1.22)
    node[left] {$|z|=x^2$};
\end{tikzpicture}
\]
\end{example}

\begin{example}\label{E:KUDepthOne}
For $\s=\bR_{>0}N$, recall from Section~\ref{S:KUtorsor}
and \eqref{E:KUPeriodTorsorsE} that
\[
 \widetilde{E}_N=(\bC^*\times\check D)\sqcup(\{0\}\times\widecheck{\cM}_N).
\]
For an affine open subset $\widecheck{D}'\subset\check D$ we obtain the
semialgebraic depth-one model
\[
 (Z,q,B)=
 (\bC\times\widecheck{D}',q,\{0\}\times(\widecheck{\cM}_N\cap\widecheck{D}')),
 \ S=\widetilde{E}_N\cap Z.
\]
The same holds with $\widecheck{D}'$ replaced by a closed semialgebraic
complex submanifold $\cH\subset\widecheck{D}'$. By
Proposition~\ref{P:KUTorsor}, $E_N$ is strongly open in $\widetilde{E}_N$.
Thus for every strongly open $U\subset E_N$, the set $U\cap S$
is strongly open in $S$ \cite[Proposition~3.1.9]{KU08}.
\end{example}

\begin{lemma}\label{L:StrataTopology}
Let $(Z,q,B)$ and $(Z',q',B')$ be depth-one models and let
$U\subset S$ and $U'\subset S'$ be strongly open.
\begin{enumerate}
\item The evaluation map
\[
 \operatorname{ev}_U:\mathcal O_S(U)\longrightarrow\bC^U,\ 
 s\longmapsto\bigl(s(x)\bigr)_{x\in U}
\]
is injective.
\item Let
\[
 (f,f^\#):(U,\mathcal O_S|_U)\longrightarrow(U',\mathcal O_{S'}|_{U'})
\]
be a morphism of locally ringed spaces over $\bC$. For each $x\in U$
there exist an open neighborhood $W$ of $x$ in $Z$, a strongly open
neighborhood $V\subset U\cap W$ of $x$ and a holomorphic map
$\widetilde f:W\to Z'$ such that
\[
 \widetilde f|_V=f|_V,\ 
 f_y^\#(h)=h\circ\widetilde f\in\mathcal O_{Z,y}
 \quad(y\in V,\ h\in\mathcal O_{Z',f(y)}).
\]
\end{enumerate}
\end{lemma}
\begin{proof}
(1) Let $s\in\ker\operatorname{ev}_U$. Since $Z$ is reduced,
$s|_{U\cap S^*}=0$. Suppose $s_b\ne0$ for some $b\in U\cap B$.
Choose $g\in\mathcal O_Z(W)$ on an open neighborhood $W$ of $b$ in
$Z$ with $g|_V=s|_V$ on a strongly open neighborhood $V\subset U\cap W$
of $b$.
Since $A$ is nowhere dense, $qg$ is not identically zero on some
irreducible component $(Y,b)$ of $(Z,b)$. By analytic Noether
normalization, take a finite projection $(Y,b)\to(\bC^d,0)$.
Normalizing a branch over a general line through $0$ gives
\[
 \gamma:\Delta\longrightarrow Y,\ \gamma(0)=b,\ 
 (qg)(\gamma(t))\ne0\quad(t\in\Delta^*).
\]
Since $\gamma(\Delta)\subset S$, strong openness gives
$\gamma(\Delta)\subset V$ after shrinking $\Delta$. Hence
$g(\gamma(t))=s(\gamma(t))=0$, a contradiction.

(2) Write $Z'\subset\Omega'\subset\bC^{n'}$ with coordinates
$z'_1,\ldots,z'_{n'}$. Since $\mathcal O_S=\mathcal O_Z|_S$, we may
choose $W,V$ as above and $g_j\in\mathcal O_Z(W)$ such that
\[
 g_j|_V=f^\#(z'_j|_{U'}),\quad 1\leq j\leq n'.
\]
Let $h_1,\ldots,h_r$ define $Z'$ near $f(x)$. Since
$g=(g_1,\ldots,g_{n'})$ agrees with $f$ pointwise on $V$, (1) gives
\[
 (h_i\circ g)_x=0\ \text{in }\mathcal O_{S,x}=\mathcal O_{Z,x},
 \ 1\leq i\leq r.
\]
Therefore, after shrinking $W$ and $V$, $\widetilde f:=g$ maps $W$ into $Z'$.
The two pullbacks of any local section of
$\mathcal O_{Z'}$ agree pointwise on $V$ wherever defined, hence agree
as sections by (1).
\end{proof}

The following proposition is a reformulation of
\cite[\S3.1.4 and Proposition~3.1.5~(ii)]{KU08} in terms of the horns
$H_\a(b,\e)$ of Definition~\ref{D:HornAtPoint}.

\begin{prop}\label{P:HornCriterion}
A subset $U\subset S$ is strongly open if and only if
\begin{enumerate}
 \item[(i)] $U\cap S^*$ is open in $Z$, and
 \item[(ii)] for each $b\in U\cap B$ and each $0<\a\leq1$ there exists
 $\e>0$ such that $H_\a(b,\e)\subset U$.
\end{enumerate}
\end{prop}
\begin{proof}
Write $d_A(x)=\operatorname{dist}(x,A)$. Since $S\cap A=B$,
\cite[\S3.1.4 and Proposition~3.1.5~(ii)]{KU08} implies that $U$ is
strongly open if and only if (i) holds and for each $b\in U\cap B$
and $m\in\bZ_{>0}$ there exists $\e>0$ such that
\[
 \{x\in S^*:|x-b|<\e,\ d_B(x)^m<d_A(x)\}
 \cup\{x\in B:|x-b|<\e\}\subset U.
\]
Fix $b\in U\cap B$. By the \L ojasiewicz inequality
\cite[Theorem~6.4]{BM88} and local Lipschitz continuity of $q$, we have
$c\,d_A^k\leq |q|\leq C\,d_A$ near $b$ for some $c,C>0$ and $k\geq1$.
Hence on $S^*$ sufficiently near $b$,
\[
 \begin{aligned}
 d_B\leq |q|^\a &\ \Longrightarrow\ d_B^m\leq (C\,d_A)^{m\a}<d_A
 &&\text{if }m\a>1,\\
 d_B^m<d_A &\ \Longrightarrow\ d_B^{km}<c^{-1}|q|\leq |q|^{km\a}
 &&\text{if }km\a<1.
 \end{aligned}
\]
Thus for each $\a$ we may take $m>1/\a$, and conversely for each $m$
we may take $0<\a<1/(km)$. The result follows from \eqref{E:HornInequality}.
\end{proof}

\begin{definition}\label{D:HornSpace}
We call the space
\[
 \sH_S=\{(x,w(x)):x\in S^*\}\cup\bigl(B\times(0,1]\bigr)
 \subset Z\times(0,1]
\]
with the usual subspace topology the \emph{Kato--Usui horn space}
of $(Z,q,B)$, or simply the \emph{horn space}. We denote the projection
$(x,\beta)\mapsto x$ by $p_S:\sH_S\to S$.
For any $V\subset S$, write
\[
 \sH_V:=p_S^{-1}(V)\subset\sH_S,\ 
 p_V:=p_S|_{\sH_V}:\sH_V\longrightarrow V.
\]
\end{definition}

\begin{remark}
The terminology is explained by the observation that the horns of
Definition~\ref{D:HornAtPoint} are precisely the projections
\begin{equation}\label{E:HornProjection}
 H_\a(b,\e)=p_S\bigl(\{(x,\beta)\in\sH_S:
 |x-b|<\e,\ \beta\geq\a\}\bigr).
\end{equation}
\end{remark}

\begin{prop}\label{P:HornSpace}
\begin{enumerate}
 \item[(a)] $\sH_S$ is closed in $Z\times(0,1]$. In particular it
 is locally compact and metrizable, and is definable if the model is
 definable.
 \item[(b)] $U\subset S$ is strongly open if and only if
 $\sH_U$ is open in $\sH_S$.
\end{enumerate}
\end{prop}
\begin{proof}
(a) Let $(x_j,\beta_j)\to(x,\beta)$ in $Z\times(0,1]$ with
$(x_j,\beta_j)\in\sH_S$. If $x\in S^*$ use continuity of $w$.
If $x\in A$, then $q(x_j)\to0$ and $\beta_j\geq\beta/2$ eventually.
By \eqref{E:HornInequality}, $d_B(x_j)\to0$, so $x\in B$.

(b) Over $S^*$ the assertion follows from continuity of $w$.
For $b\in U\cap B$, $\sH_U$ is a neighborhood of the fiber
over $b$ if and only if for every $0<\a\leq1$ there is $\e>0$ with
\begin{equation}\label{E:HornFiberInclusion}
 \{(x,\beta)\in\sH_S:|x-b|<\e,\ \beta\geq\a\}
 \subset\sH_U.
\end{equation}
Indeed, use compactness of $\{b\}\times[\a,1]$ in one direction
and take $\a<\beta$ at each $(b,\beta)$ in the other.
By \eqref{E:HornProjection}, the inclusion \eqref{E:HornFiberInclusion} is equivalent to
$H_\a(b,\e)\subset U$. The result follows from
Proposition~\ref{P:HornCriterion}.
\end{proof}

\begin{corollary}\label{C:HornLifts}
A sequence $x_j\in S^*$ converges strongly to $b\in B$ if and only if
$x_j\to b$ in $Z$ and $\liminf_j w(x_j)>0$.
Moreover, for every strongly open $V\subset S$, the restriction
$p_V:\sH_V\to V$ satisfies
\eqref{E:ChartSequenceLifts}.
\end{corollary}
\begin{proof}
By Proposition~\ref{P:HornCriterion}~(ii), to prove that $x_j\to b$
strongly, it suffices to show that $x_j\to b$ in the subspace topology
on $S\subset Z$ and that $\liminf_j w(x_j)>0$.
Indeed, fix $0<\a<\liminf_j w(x_j)$. For any strongly open $U\subset S$
containing $b$, choose $\e>0$ such that $H_\a(b,\e)\subset U$, then $x_j\in H_\a(b,\e)\subset U$ for all sufficiently large $j$.

Conversely, strong convergence implies convergence in the subspace topology.
If $w(x_{j_k})\to0$, put $E=\{x_{j_k}:k\geq1\}$. Then
$\sH_E$ is closed in $\sH_S$.
By Proposition~\ref{P:HornSpace}~(b) the set $E$
is strongly closed and misses $b$, contradicting the strong convergence.

To prove \eqref{E:ChartSequenceLifts}, let $v_n\to v$ in $V$.
If $v\in S^*$, then $v_n\in S^*$ for all sufficiently large $n$ and
$(v_n,w(v_n))\to(v,w(v))$ by continuity of $w$.
Now suppose $v\in B$. If infinitely many $v_n$ belong to $B$, take a subsequence
$v_{n_j}\in B$ and lift it to $(v_{n_j},1)\to(v,1)$.
Otherwise, after discarding finitely many terms, we have $v_n\in S^*$,
so the first assertion gives $\liminf_n w(v_n)>0$.
Passing to a subsequence with $w(v_{n_j})\to\beta\in(0,1]$ gives
$(v_{n_j},w(v_{n_j}))\to(v,\beta)$ in $\sH_V$.
\end{proof}

\subsection{Statement and proof of Theorem~\ref*{T:ChartLemma}}\label{SS:ChartLemma}

In this subsection we extend the chart lemma of
Bakker--Brunebarbe--Tsimerman
\cite[Proposition~2.57 and Corollary~2.59]{BBT22}
to certain quotients arising from definable depth-one models
(Definitions~\ref{D:DepthOne} and~\ref{D:DefinableDepthOne}).
The main idea is to use the horn space to extend charts on the boundary
stratum to strongly open neighborhoods while preserving the injectivity
of the quotient map on each such neighborhood.

\begin{definition}\label{D:PreQuotient}
Let $\cT$ be a definable strongly open subset of $S$ for a definable
depth-one model $(Z,q,B)$. Put $\cT^*=\cT\cap S^*$ and $\cT^0=\cT\cap B$.
We call $(\cT,R)$ a \emph{definable depth-one pre-quotient} if
$R\subset\cT\times\cT$ is an equivalence relation such that
\begin{enumerate}
 \item[(R1)] $R$ is definable,
 \item[(R2)] $R\subset(\cT^*\times\cT^*)\cup(\cT^0\times\cT^0)$,
 \item[(R3)] $R$ is closed for the product of the strong topologies,
 \item[(R4)] for each $(x,x')\in R$ there are strongly open
 neighborhoods $O\ni x$, $O'\ni x'$ in $\cT$ such that
 $R\cap(O\times O')$ is the graph of an isomorphism
 $(O,\mathcal O_S|_O)\xrightarrow{\sim}(O',\mathcal O_S|_{O'})$
 of locally ringed spaces over $\bC$.
\end{enumerate}
In particular, we say $U\subset\cT$ is \emph{$R$-injective} if
$R\cap(U\times U)=\Delta_U$.
\end{definition}

\begin{remark}
Conditions (R3) and (R4) are the analogs, for the strong topology, of
the closedness and \'etaleness conditions, respectively, on the equivalence
relation $R\rightrightarrows\cT$ in \cite[\S2.11, Proposition~2.57]{BBT22}.
Indeed, with the graph structure in (R4), the two projections give
isomorphisms of locally ringed spaces
\[
 O\xleftarrow[\sim]{\operatorname{pr}_1}R\cap(O\times O')
 \xrightarrow[\sim]{\operatorname{pr}_2}O'.
\]
For instance, if $\pi:\cT\to Y$ is a local isomorphism of locally
ringed spaces over $\bC$ and $Y$ is Hausdorff, then
$R=\cT\times_Y\cT$ satisfies (R3) and (R4).
\end{remark}

\begin{lemma}\label{L:PreQuotientBasic}
Let $(\cT,R)$ be a definable depth-one pre-quotient.
\begin{enumerate}
 \item[(a)] $R\setminus\Delta_\cT$ is closed in $\cT\times\cT$.
 \item[(b)] For $j\in\{*,0\}$, $R^j=R\cap(\cT^j\times\cT^j)$ is a
 closed \'etale definable equivalence relation on the reduced definable
 complex analytic space $\cT^j$.
\end{enumerate}
\end{lemma}
\begin{proof}
(a) Applying (R4) at $(x,x)$ gives
$R\cap(O\cap O')^2=\Delta_{O\cap O'}$. Thus $\Delta_\cT$ is open
in $R$, and (R3) gives the assertion.

(b) By the definition of the strong topology, $\cT^*$ and $\cT^0$
are open in $Z\setminus A$ and $B$, respectively. Thus for $j\in\{*,0\}$,
$\cT^j$ is locally closed in $\bC^n$. Writing $\overline{\cT^j}$ for
its Euclidean closure in $\bC^n$, put
\[
 \Omega_j:=\bC^n\setminus(\overline{\cT^j}\setminus\cT^j).
\]
Then $\Omega_j$ is definable and open, and
$\cT^j=\Omega_j\cap\overline{\cT^j}$ is a closed analytic subset of
$\Omega_j$. By \cite[Proposition~2.45]{BBT22}, $\cT^j$ therefore carries
a reduced definable complex analytic structure.

For $(x,x')\in R^j$, let $f:O\xrightarrow{\sim}O'$ be the isomorphism
in (R4). By (R2), $f(O\cap\cT^j)=O'\cap\cT^j$. By
Lemma~\ref{L:StrataTopology}~(2), both maps
\[
 \begin{aligned}
 f_j&:=f|_{O\cap\cT^j}:O\cap\cT^j\longrightarrow O'\cap\cT^j,\\
 f_j^{-1}&=f^{-1}|_{O'\cap\cT^j}:O'\cap\cT^j\longrightarrow O\cap\cT^j
 \end{aligned}
\]
are holomorphic. Thus $f_j$ is an isomorphism of reduced complex analytic
spaces with graph $R^j\cap(O\times O')$. Since $R^j$ is definable and closed by (R1)
and (R3), applying \cite[Proposition~2.45]{BBT22} to $R^j$ gives
the assertion.
\end{proof}

We now state the main result of this section. It generalizes the chart
lemma of Bakker--Brunebarbe--Tsimerman
\cite[Proposition~2.57 and Corollary~2.59]{BBT22} to definable
depth-one pre-quotients.\footnote{We recover their chart lemma as the
\emph{depth-zero} case by taking $A=B=\emptyset$ in
Definition~\ref{D:DepthOne} on each reduced chart.}
On each of the open sets supplied by the theorem, the quotient map is an isomorphism onto its image. Its inverse gives a chart on the quotient.

\begin{theorem}\label{T:ChartLemma}
Let $(\cT,R)$ be a definable depth-one pre-quotient. Then $\cT$ is a
finite union of definable, strongly open, $R$-injective subsets.
\end{theorem}

The main step is to extend a definable, relatively open, $R$-injective
subset $U^0\subset\cT^0$ to a definable strongly open subset
$U\subset\cT$ while preserving $R$-injectivity.

\begin{lemma}[]\label{L:Thickening}
Let $(\cT,R)$ be a definable depth-one pre-quotient and let
$U^0\subset\cT^0$ be definable, relatively open and $R$-injective.
There exists a definable, strongly open, $R$-injective subset
$U\subset\cT$ with $U\cap\cT^0=U^0$.
\end{lemma}
\begin{proof}
Since $\cT^0$ is closed in $\cT$, the set $V:=\cT^*\cup U^0$
is strongly open. Let $\sH_S$ and $p_S:\sH_S\to S$ be the horn space
and the projection map of Definition~\ref{D:HornSpace}. We have
\[
 \sH_V=p_S^{-1}(V),\
 p_V=p_S|_{\sH_V}:\sH_V\longrightarrow V.
\]
By Proposition~\ref{P:HornSpace}, $p_V$ is a quotient map and
$\sH_V$ is locally closed and definable in a Euclidean space.
Define $h:\sH_V\to\bR_{\geq0}$ by
\[
 h(u):=\|u\|+\operatorname{dist}
 \bigl(u,\overline{\sH_V}\setminus\sH_V\bigr)^{-1},
\]
omitting the second term if $\sH_V$ is closed.
Since $\sH_V$ is locally closed, $\overline{\sH_V}\setminus\sH_V$
is closed, so $h$ is continuous and definable.
For $c>0$, every $u\in K_c:=h^{-1}([0,c])$ satisfies $\|u\|\leq c$
and, if $\overline{\sH_V}\setminus\sH_V\neq\emptyset$,
\[
 \operatorname{dist}\bigl(u,\overline{\sH_V}\setminus\sH_V\bigr)
 \geq 1/c,
\]
hence the Euclidean closure of $K_c$ is compact and contained in $\sH_V$.
By continuity of $h$, $K_c$ is closed in $\sH_V$ and thus compact.
This proves that $h$ is proper.

Now consider
\[
 D_h=\{(u,v)\in\sH_V^2:(p_V(u),p_V(v))\in R\setminus\Delta_\cT,
 \ h(v)\leq h(u)\}.
\]
By Lemma~\ref{L:PreQuotientBasic}~(a), $D_h$ is closed in $\sH_V^2$.
Its first projection is closed in $\sH_V$. Indeed, if
$(u_j,v_j)\in D_h$ and $u_j\to u\in\sH_V$, the $v_j$ lie in a
common compact sublevel set of $h$. Passing to a subsequence gives
$(u,v)\in D_h$ for some $v\in\sH_V$.

Put $O=\sH_V\setminus\operatorname{pr}_1D_h$ and $U=p_V(O)$.
By (R2) and the $R$-injectivity of $U^0$, $\sH_{U^0}\subset O$.
All fibers of $p_V$ over $V\setminus U^0$ are singletons, so $\sH_U=O$.
Thus $U$ is definable, strongly open and
$U\cap\cT^0=U^0$. If two distinct $R$-equivalent points belonged to
$U$, choose lifts $u,v\in O$ ordered so that $h(v)\leq h(u)$.
Then $u\in\operatorname{pr}_1D_h$, a contradiction.
\end{proof}

\begin{proof}[Proof of Theorem~\ref{T:ChartLemma}]
By Lemma~\ref{L:PreQuotientBasic}~(b) and
\cite[Corollary~2.58]{BBT22}, the quotients $\cT^j/R^j$ exist as
definable complex analytic spaces and the quotient maps are \'etale.
By \cite[Corollary~2.59]{BBT22}, each $\cT^j$ has a finite definable
open cover by $R$-injective sets. Those covering $\cT^*$ are already
strongly open in $\cT$. Apply Lemma~\ref{L:Thickening} to each member
of the cover of $\cT^0$.
\end{proof}

\subsection{Schubert slices and the uniform estimate}\label{SS:SchubertSlices}

For $N\ne0$, recall that $T=T(0;N,F_0)=T^0\sqcup T^*\subset E_N$ is a
distinguished neighborhood of $(0,F_0)$ as in Definition~\ref{D:strongnbh}.
The fibers of $\pi_T$ contain the intersections of $T$
with the one-dimensional orbits of the torsor action \eqref{Eqn:torsoraction},
hence the equivalence relation defined by $\pi_T$ on $T$ fails (R4) of
Definition~\ref{D:PreQuotient}. In this subsection we construct finitely
many Schubert slices meeting every $\exp(\bC N)$-orbit represented in
$T^0$ and prove the uniform estimate needed to choose representatives
definably near $T^0$.

In the proof of Proposition~\ref{P:DefLACCharts}, we use these Schubert slices
to construct strongly open subsets of the depth-one models of
Example~\ref{E:KUDepthOne} on which $\Theta_N$ is injective.
We can then apply Theorem~\ref{T:ChartLemma} to separate the points
still identified by $\iota_N$.

Fix an $\bR$-split nilpotent orbit $(N;F_0)$ with $N\ne0$ and put
$W=W(N)[-l]$.

\begin{definition}\label{D:SchubertSlice}
Following \cite[\S2.5, (2.19)]{GGR21}, the \emph{open Schubert cell}
determined by the Deligne splitting of $(W,F_0)$ is
\[
 \mathscr S_0:=\Bigl\{F\in\check D:
 F^p\oplus\bigoplus_{a<p,\,b}I^{a,b}_{(F_0,W)}=V_\bC
 \ \text{for all }p\Bigr\}.
\]
Let $\mathscr S\subset\check D$ be an $\exp(\bC N)$-invariant open
Schubert cell. We call $\cH:=\tau^{-1}(0)$ a \emph{Schubert slice}
for the $\exp(\bC N)$-action on $\mathscr S$ if
$\tau:\mathscr S\to\bC$ is a regular function satisfying
\begin{equation}\label{E:TauEquivariance}
 \tau(\exp(zN)F)=\tau(F)+z
 \ (F\in\mathscr S,\ z\in\bC).
\end{equation}
\end{definition}

By \eqref{E:TauEquivariance}, the orbit of $F\in\mathscr S$ meets
$\cH$ at the unique point $\exp(-\tau(F)N)F$. The formula for the
torsor action \eqref{Eqn:torsoraction} with $a=\tau(F)N$ defines a retraction
\[
 \bC\times\mathscr S\longrightarrow\bC\times\cH,\,
 (q,F)\longmapsto
 \bigl(e^{2\pi\bi\tau(F)}q,\exp(-\tau(F)N)F\bigr).
\]
The second component is algebraic, while the first is
$\bR_{\mathrm{an,exp}}$-definable on $|\operatorname{Re}\tau(F)|\leq C$
for any $C>0$.

\begin{remark}
Let $\mathscr S$, $\cH$ and $\tau$ be as in Definition~\ref{D:SchubertSlice}.
For $g\in G(\bC)$, $g\mathscr S$ is an open Schubert cell and $g\cH$
is a Schubert slice for the action of $\exp(\bC N_g)$ on $g\mathscr S$,
where $N_g:=\tAd(g)N$. Indeed, for $\tau_g:=\tau\circ g^{-1}$ we have
\[
 g\cH=\tau_g^{-1}(0),\ \tau_g(\exp(zN_g)gF)=\tau(\exp(zN)F)=\tau_g(gF)+z.
\]
In particular, $N_g=N$ for $g\in\cZ_{G(\bC)}(N)$.
\end{remark}

\begin{lemma}\label{L:SchubertSliceBound}
It is possible to choose a finite family $\{\mathscr S_\nu\}_{\nu=1}^m$ of
$\exp(\bC N)$-invariant open Schubert cells in $\check D$ and regular
functions $\tau_\nu:\mathscr S_\nu\to\bC$ satisfying
\eqref{E:TauEquivariance} with the following property.
For every compact subset $\Omega\subset\cU(N)_\bR$ there exists a
constant $C(\Omega)>0$ such that for every $F\in\cM_N$ with
\[
 r_{\mathrm{Sch}}(F)\in\Omega\cdot\cL(N)_{F_0}^\circ\cdot F_0
\]
there is an index $\nu$ with
\[
 F,\ r_{\mathrm{Sch}}(F)\in\mathscr S_\nu,
 \ |\operatorname{Re}\tau_\nu(F)|\leq C(\Omega).
\]
For each $\nu$, the Schubert slice $\cH_\nu:=\tau_\nu^{-1}(0)$ is
isomorphic to $\bC^{d-1}$, where $d=\dim_\bC D$, and we have an
algebraic isomorphism
\begin{equation}\label{E:SchubertSliceProduct}
 \mathscr S_\nu\xrightarrow{\sim}\bC\times\cH_\nu,
 \ F\longmapsto\bigl(\tau_\nu(F),\exp(-\tau_\nu(F)N)F\bigr).
\end{equation}
\end{lemma}

\begin{proof}
\emph{Choice of the slices.}
Let $(N,Y_0,N^+)$ be the real $\fsl_2$-triple attached to
$(W,F_0,N)$, where $Y_0=Y_{(W,F_0)}-l\tId$.
In the Deligne bigrading $\fg_\bC=\bigoplus\fg_{W,F_0}^{p,q}$,
$N$ and $N^+$ have types $(-1,-1)$ and $(1,1)$, respectively
\cite[Sec.~3]{CKS86}. Put
\[
 L=\cZ_{G(\bC)}(N,Y_0,N^+)^\circ,
 \ \mathcal K_{\mathrm{gr}}=L\cdot F_0.
\]
Every element of $\cL(N)_{F_0}=\cZ(N)_\bR\cap\cZ(Y_0)$ centralizes
$N^+$ by uniqueness of the completion of $(N,Y_0)$ to an
$\fsl_2$-triple. Hence $\cL(N)_{F_0}^\circ\subset L$.

The cocharacter $\lambda_{\mathrm{gr}}(t)|_{I^{r,s}_{(F_0,W)}}=t^{r-s}\tId$ preserves
$Q$ and centralizes $(N,Y_0,N^+)$. On each $Y_0$-eigenspace the filtration
by the $\lambda_{\mathrm{gr}}$-weights $r-s$ gives $F_0$ up to reindexing, since $r+s$
is fixed. Thus $\tStab_L(F_0)$ is the parabolic subgroup associated
to $\lambda_{\mathrm{gr}}$ \cite[Theorem~25.1]{Milne17}, and $\mathcal K_{\mathrm{gr}}$
is projective.

Since $F_0\in\mathscr S_0$, choose a small open ball $B$ about $F_0$
in local coordinates on $\check D$ with $\overline B\subset\mathscr S_0$.
Put $K_*:=B\cap\mathcal K_{\mathrm{gr}}$. As $L$ acts transitively on
$\mathcal K_{\mathrm{gr}}$, the translates $gK_*$, $g\in L$, form a
relatively open cover of $\mathcal K_{\mathrm{gr}}$. By compactness
choose a finite subcover $K_\nu:=g_\nu K_*$, $1\leq\nu\leq m$. Then
\[
 \mathcal K_{\mathrm{gr}}=\bigcup_{\nu=1}^m K_\nu,
 \ \overline{K_\nu}=g_\nu\overline{K_*}
 \subset g_\nu\mathscr S_0=:\mathscr S_\nu.
\]

Put $F_\nu=g_\nu F_0$, $\mathfrak f_0^\perp=\bigoplus_{p<0,\,q}\fg_{W,F_0}^{p,q}$
and $\mathfrak f_\nu^\perp=\tAd(g_\nu)\mathfrak f_0^\perp$.
By \cite[\S2.9, (2.55), (2.60) and \S2.9.2]{GGRinf25} and
\cite[Theorem~13.33~(d) and Proposition~14.32]{Milne17}, we have
algebraic isomorphisms
\[
 \lambda_\nu:\mathscr S_\nu\xrightarrow{\sim}\mathfrak f_\nu^\perp
 \simeq\bC^d,\ \exp(X)F_\nu\longmapsto X.
\]
Since $[N^+,N]=Y_0$, $[Y_0,N]=-2N$ and $Y_0$ is nonzero and
diagonalizable over $\bR$, we have
$\operatorname{tr}(N^+N)=\tfrac12\operatorname{tr}(Y_0^2)>0$.
Define
\[
 \ell_+(X)=\frac{\operatorname{tr}(N^+X)}{\operatorname{tr}(N^+N)},
 \ \tau_\nu=\ell_+\circ\lambda_\nu.
\]
In the bigrading transported by $g_\nu$, $\ell_+$ vanishes on every
type except $(-1,-1)$, hence on
$[\mathfrak f_\nu^\perp,\mathfrak f_\nu^\perp]$. Thus
$\exp(X)\mapsto\ell_+(X)$ is a homomorphism
(cf.~\cite[\S2.9.2~(ii) and \S5.2]{GGRinf25}).
Since $N\in\mathfrak f_\nu^\perp$ and $\ell_+(N)=1$, the cell is
$\exp(\bC N)$-invariant and \eqref{E:TauEquivariance} holds.
Now $\lambda_\nu(\cH_\nu)=\ker(\ell_+|_{\mathfrak f_\nu^\perp})$
is a hyperplane, and the inverse of \eqref{E:SchubertSliceProduct} is
$(z,H)\mapsto\exp(zN)H$.

\smallskip
\noindent\emph{The uniform estimate.}
Fix a nonempty compact subset $\Omega\subset\cU(N)_\bR$.
For any $F\in\cM_N$ satisfying the hypothesis, write
\[
 \widetilde F=r_{\mathrm{Sch}}(F)=u_\bR F_L,
 \ u_\bR\in\Omega,\ F_L\in\cL(N)_{F_0}^\circ\cdot F_0.
\]
Here $F_L\in\check D$ is the lift of $\operatorname{Gr}F$ determined by
the splitting of $W$ given by $F_0$ as in Section~\ref{S:generalizedsiegel}.
Since $\cL(N)_{F_0}^\circ\cdot F_0\subset\mathcal K_{\mathrm{gr}}$,
we may choose $\nu$ with $F_L\in K_\nu$.
Put $\d=\d(F,W)$ and $\z=\z(F,W)$. By
Propositions~\ref{P:DeltaSplitting} and~\ref{P:SchmidRealSplitting}
and \cite[Lemma~4.4~(iii)]{KPR19}, we have
\begin{equation}\label{E:SchubertSplittingWeights}
 F=\exp(\bi\d)\exp(-\z)\widetilde F,
 \ \d\in W_{-2}\fg_\bR,\ \z\in W_{-3}\fg_\bR.
\end{equation}

Next, for $t>0$ put $a_t=t^{-Y_0}$. It fixes $\mathcal K_{\mathrm{gr}}$
pointwise and preserves $\mathscr S_\nu$ since $g_\nu$ commutes
with $Y_0$ and $\mathfrak f_0^\perp$ is graded by $Y_0$. Moreover
\[
 \lambda_\nu(a_t H)=\tAd(a_t)\lambda_\nu(H),
 \ \tau_\nu(a_t H)=t^2\tau_\nu(H)
 \ (H\in\mathscr S_\nu).
\]
For $u\in\bfU_W(\bC)$ we have $a_tua_t^{-1}\to1$ as $t\to0^+$,
since $\operatorname{Lie}\bfU_W(\bC)=W_{-1}\fg_\bC$.
Thus $a_tuF_L\to F_L$, and openness and
$a_t$-invariance of the cell give
$\bfU_W(\bC)F_L\subset\mathscr S_\nu$.
Since $u_\bR\in\Omega\subset\cU(N)_\bR\subset\bfU_W(\bR)$ and
$\d,\z\in W_{-1}\fg_\bR$, this applies to both $F$ and $\widetilde F$.

For $X\in\fg_\bC$ we claim that
\begin{equation}\label{E:TauDifferential}
 \left.\frac{d}{ds}\right|_{s=0}
 \tau_\nu(\exp(sX)F_L)=\ell_+(X).
\end{equation}
For $X\in\mathfrak f_\nu^\perp$ this follows from the homomorphism
property of $\exp(X)\mapsto\ell_+(X)$. For
$X\in F_L^0\fg_\bC
=\operatorname{Lie}\tStab_{G(\bC)}(F_L)$, we have
$\exp(sX)F_L=F_L$. Since $F_L\in L\cdot F_0$
and $L$ centralizes $N^+$, we have $N^+\in F_L^1\fg_\bC$.
Thus $N^+X$ strictly raises the filtration $F_L$, so
$\operatorname{tr}(N^+X)=0$. Hence both sides of \eqref{E:TauDifferential} vanish.

Note that $\exp(\mathfrak f_\nu^\perp)$
acts simply transitively on $\mathscr S_\nu$ via $\lambda_\nu$. Differentiating
$u\mapsto uF_L$ at the identity gives
\[
 \mathfrak f_\nu^\perp\xrightarrow{\sim}T_{F_L}\mathscr S_\nu
 =T_{F_L}\check D
 \simeq\fg_\bC/F_L^0\fg_\bC,\ X\longmapsto X\bmod F_L^0\fg_\bC
\]
which implies $\fg_\bC=\mathfrak f_\nu^\perp\oplus F_L^0\fg_\bC$ and the claim is proved.

Let $\d_{-2}$ be the component of $\d$ of $Y_0$-weight $-2$.
Since $\tAd(a_t)X=t^{-j}X$ whenever $[Y_0,X]=jX$, applying $a_t$
to \eqref{E:SchubertSplittingWeights} gives, for fixed $F$,
\[
 a_tF=\exp\bigl(\bi t^2\d_{-2}+O(t^3)\bigr)a_t\widetilde F.
\]
Apply the first-order Taylor expansion in $X$ of $(X,H)\mapsto\tau_\nu(\exp(X)H)$ near $(0,F_L)$. The remainder is $O(\lVert X\rVert^2)$ uniformly for $H$ near $F_L$, and the differential in $X$ depends continuously on $H$. Since $a_t\widetilde F\to F_L$, Equation \eqref{E:TauDifferential} with
$X=\bi\d_{-2}$ gives
\[
 \tau_\nu(F)-\tau_\nu(\widetilde F)
 =\lim_{t\to0^+}\frac{\tau_\nu(a_tF)-\tau_\nu(a_t\widetilde F)}{t^2}
 =\bi\ell_+(\d_{-2})\in\bi\bR.
\]
In particular,
\[
 \operatorname{Re}\tau_\nu(F)
 =\operatorname{Re}\tau_\nu(r_{\mathrm{Sch}}(F)).
\]

The bound is uniform over the entire Levi orbit
$\cL(N)_{F_0}^\circ\cdot F_0$. Indeed, for every $\nu$ with $F_L\in K_\nu$,
\[
 r_{\mathrm{Sch}}(F)=u_\bR F_L\in
 \Omega\cdot\overline{K_\nu}\subset\mathscr S_\nu.
\]
To see the last inclusion, let $u\in\Omega$ and $H\in\overline{K_\nu}$.
Then $a_tuH=(a_tua_t^{-1})H\to H\in\mathscr S_\nu$ as $t\to0^+$.
Since $\mathscr S_\nu$ is open and $a_t$-invariant, $uH\in\mathscr S_\nu$.
Each $\overline{K_\nu}$ is compact in $\mathcal K_{\mathrm{gr}}$, so
$\Omega\cdot\overline{K_\nu}$ is compact in $\mathscr S_\nu$.
By continuity of $\tau_\nu$, we may take
\[
 C(\Omega)>\max_{1\leq\nu\leq m}\ \max_{H\in\Omega\cdot\overline{K_\nu}}
 |\operatorname{Re}\tau_\nu(H)|.\qedhere
\]
\end{proof}

\subsection[Proof of Proposition~\ref*{P:DefLACCharts}]{Proof of \texorpdfstring{\hyperref[P:DefLACCharts]{Proposition~\ref*{P:DefLACCharts}}}{Proposition \ref*{P:DefLACCharts}}}\label{SS:ProofPropDefLACCharts}

We are now ready to prove Proposition~\ref{P:DefLACCharts}.
We first consider the case $N=0$. Then $T=T^*$ and
$\pi_T:T\to\mathcal X^\circ$ is definable by Lemma~\ref{L:StratumMaps}
and \'etale since it is the restriction of $D\to\Gamma\bs D$.
By \cite[Corollary~2.59]{BBT22}, there is a finite definable open cover
$T=\bigcup_i T_i$ such that each $\pi_T|_{T_i}$ is an open immersion.
In definable complex coordinates on the $T_i$, the inverses
$(\pi_T|_{T_i})^{-1}$ give charts on $\mathcal W_T$ satisfying (1) and (2),
and \eqref{E:ChartSequenceLifts} holds with $p_V=\tId$.

The rest of this subsection is devoted to the case $N\ne0$.
On the open definable subset $\mathcal W_T\cap\mathcal X^\circ=\pi_T(T^*)$
of $\mathcal X^\circ$ (Lemma~\ref{L:StratumMaps}), we restrict the finite
atlas of Theorem~\ref{T:BKTsummary} and take $p_V=\tId$. It remains to construct
finitely many charts on $\mathcal W_T$ covering
$\mathcal W_T\cap\mathcal X_N=\pi_T(T^0)$.

\begin{proof}[Proof for $N\ne0$]
We first construct finitely many slices
$\cT_\nu\subset E_N\cap(\bC\times\cH_\nu)$ whose images cover
$\pi_T(T^0)$ and prove that each $\cT_\nu$ is definable and strongly open
in $S_\nu=\widetilde{E}_N\cap(\bC\times\cH_\nu)$.
We then show that each projection
$\pi_\nu:\cT_\nu\to\mathcal W_T$ is a local isomorphism and apply
Theorem~\ref{T:ChartLemma} to cover $\cT_\nu$ by finitely many
definable subsets $V\subset\cT_\nu$ that are strongly open in $S_\nu$
and on which $\pi_\nu$ is injective.

\smallskip
\noindent\emph{Step 1. Slices meeting the boundary.}
By \eqref{E:FundSetNLMHS},
\[
 \fF_N\cdot F_0=\Omega_N\cdot\fL_N\cdot F_0
 \subset\overline{\Omega_N}\cdot\cL(N)_{F_0}^\circ\cdot F_0.
\]
Since $\Omega_N$ is bounded, we may apply Lemma~\ref{L:SchubertSliceBound}
with $\Omega=\overline{\Omega_N}$. Choose $c>C(\overline{\Omega_N})$ and put
\begin{equation}\label{E:SliceDomain}
 D_\nu=\{(q,F)\in T:F\in\mathscr S_\nu,
 \ |\operatorname{Re}\tau_\nu(F)|<c\}.
\end{equation}
By Definition~\ref{D:strongnbh},
$T^0\subset\{0\}\times r_{\mathrm{Sch}}^{-1}(\fF_N\cdot F_0)$,
so the $D_\nu$ cover $T^0$. Keep only those $\nu$ for which
$D_\nu\cap T^0\ne\emptyset$. For $Z_\nu=\bC\times\cH_\nu$ consider
the retraction
\[
 \begin{aligned}
 r_\nu:\bC\times\mathscr S_\nu&\longrightarrow Z_\nu,\\
 (q,F)&\longmapsto
 \bigl(e^{2\pi\bi\tau_\nu(F)}q,\exp(-\tau_\nu(F)N)F\bigr).
 \end{aligned}
\]
By \eqref{Eqn:torsoraction}, writing
$z\cdot(q,F)=(e^{2\pi\bi z}q,\exp(-zN)F)$, we have
$r_\nu(q,F)=\tau_\nu(F)\cdot(q,F)$. By \eqref{E:TauEquivariance}
this is the unique point of the orbit in $Z_\nu$. Put
\[
 S_\nu=\widetilde{E}_N\cap Z_\nu,\ \cT_\nu=r_\nu(D_\nu),
 \ \pi_\nu=(\iota_N\circ\Theta_N)|_{\cT_\nu}.
\]
Then $\cT_\nu\subset E_N\cap Z_\nu$ and
\begin{equation}\label{E:BoundaryCoveredBySlices}
 \pi_\nu(\cT_\nu)=\pi_T(D_\nu)\subset\mathcal W_T,
 \ \bigcup_\nu\pi_\nu(\cT_\nu^0)=\pi_T(T^0)=\mathcal W_T\cap\mathcal X_N,
\end{equation}
where $\cT_\nu^j=\cT_\nu\cap E_N^j$ for $j\in\{*,0\}$.

\smallskip
\noindent\emph{Step 2. Definability and strong openness.}
The sets $D_\nu$ defined in \eqref{E:SliceDomain} are $\bR_{\mathrm{an,exp}}$-definable by
Lemma~\ref{L:DefStrT}. For $\tau_\nu(F)=a+\bi b$ we have
\[
 e^{2\pi\bi\tau_\nu(F)}
 =e^{-2\pi b}\bigl(\cos(2\pi a)+\bi\sin(2\pi a)\bigr).
\]
On $D_\nu$ the trigonometric functions are restricted to a bounded
interval since $|a|<c$. Also $\exp(-\tau_\nu(F)N)$ is polynomial in
$\tau_\nu(F)$. Thus both $r_\nu|_{D_\nu}$ and $\cT_\nu$ are
$\bR_{\mathrm{an,exp}}$-definable. Moreover, we have
\begin{equation}\label{E:SliceStratumGraph}
 \operatorname{Graph}(\pi_\nu|_{\cT_\nu^j})
 =\{(r_\nu(x),\pi_T(x)):x\in D_\nu\cap T^j\},\ j\in\{*,0\}.
\end{equation}
Indeed, $r_\nu(D_\nu\cap T^j)=\cT_\nu^j$ for $j\in\{*,0\}$ and
$\Theta_N\circ r_\nu=\Theta_N$ on $D_\nu$. Hence both graphs are
definable by Lemma~\ref{L:StratumMaps}.

By Theorem~\ref{T:SiegelPropertyStrongNBH}~(3) and
Proposition~\ref{P:KUTorsor}, $D_\nu$ is strongly open in $\widetilde{E}_N$.
For each $z\in\bC$, the action of $zN$ in \eqref{Eqn:torsoraction}
extends to a holomorphic automorphism of $\bC\times\check D$ preserving
$\widetilde{E}_N$. Hence $\bigcup_{z\in\bC}z\cdot D_\nu$ is strongly
open in $\widetilde{E}_N$. The holomorphic inclusion
$Z_\nu\hookrightarrow\bC\times\check D$ induces a continuous map
$\iota_{S_\nu}:S_\nu\hookrightarrow\widetilde{E}_N$ for the strong topologies.
By uniqueness of the representative in $Z_\nu$,
\[
 \cT_\nu=S_\nu\cap\bigcup_{z\in\bC}z\cdot D_\nu
 =\iota_{S_\nu}^{-1}\Bigl(\bigcup_{z\in\bC}z\cdot D_\nu\Bigr).
\]
Thus $\cT_\nu$ is strongly open in the model $S_\nu$ of
Example~\ref{E:KUDepthOne}. Since $\cT_\nu^0\ne\emptyset$ by construction,
choose $(0,F)\in\cT_\nu^0$. The holomorphic map
$f_F:\Delta\to Z_\nu$, $q\mapsto(q,F)$, satisfies $f_F(\Delta)\subset S_\nu$.
By Definition~\ref{D:StrongTopology},
$f_F^{-1}(\cT_\nu)$ is an open neighborhood of $0$ in $\Delta$.
Hence $(q,F)\in\cT_\nu^*$ for $0<|q|\ll1$.

\smallskip
\noindent\emph{Step 3. The local isomorphism.}
We show that
\[
 \pi_\nu=(\iota_N\circ\Theta_N)|_{\cT_\nu}:\cT_\nu\longrightarrow\mathcal W_T
\]
is a local isomorphism of locally ringed spaces.
The map $\Theta_N|_{\cT_\nu}:\cT_\nu\to\Theta_N(D_\nu)$ is clearly bijective.
Given $y=r_\nu(x)$ with $x\in D_\nu$, take a local section $s$ of
$\Theta_N$ through $x$ with image in $D_\nu$
(Proposition~\ref{P:KUTorsor}). Then $r_\nu\circ s$ is the local
inverse of $\Theta_N|_{\cT_\nu}$ near $\Theta_N(y)$. Indeed, the
identities $\Theta_N\circ r_\nu=\Theta_N$ and
$r_\nu(z\cdot x)=r_\nu(x)$ hold as morphisms by the torsor action
and \eqref{E:TauEquivariance}. Since $s\circ\Theta_N$ differs locally
from the identity by a torsor translation, $r_\nu\circ s\circ\Theta_N$
restricts to the identity on the slice. Thus $\Theta_N|_{\cT_\nu}$ is
an isomorphism onto the open set $\Theta_N(D_\nu)$. Since $\iota_N$ is
a local isomorphism by Theorem~\ref{T:KUmainthmA}, so is $\pi_\nu$.

\smallskip
\noindent\emph{Step 4. Application of Theorem~\ref{T:ChartLemma}.}
Recall the notations $\mathcal X^\circ$ and $\mathcal X_N$ from \eqref{E:KUStrata}.
The equivalence relation on $\cT_\nu$ defined by $\pi_\nu$ is
\[
 R_\nu=(\cT_\nu^*\times_{\mathcal X^\circ}\cT_\nu^*)
       \sqcup(\cT_\nu^0\times_{\mathcal X_N}\cT_\nu^0).
\]
Thus (R1) and (R2) of Definition~\ref{D:PreQuotient} follow from
\eqref{E:SliceStratumGraph}. The Hausdorff property of
$\Gamma\bs D_\Xi$ (Theorem~\ref{T:KUmainthmA}) and the local isomorphism $\pi_\nu$ give (R3)
and (R4). By Theorem~\ref{T:ChartLemma}, $\cT_\nu$ admits a finite
cover by definable strongly open $R_\nu$-injective sets $V$.
For each such $V$, put
\[
 U=\pi_\nu(V),\ \kappa=(\pi_\nu|_V)^{-1}:U\xrightarrow{\sim}V.
\]
Then $U$ is open in $\mathcal W_T$ and $\kappa$ is an isomorphism
of locally ringed spaces. As $V\subset S_\nu\subset Z_\nu\simeq\bC^d$,
this gives (1).

The set $V\cap\cT_\nu^*$ is open in $\bC^*\times\cH_\nu$.
A local logarithm $q=e^{2\pi\bi z}$ gives the lift
$(q,F)\mapsto\exp(zN)F$ of $\pi_\nu$ to $D$, a local biholomorphism
by Lemma~\ref{L:SchubertSliceBound}. On the boundary the same product
decomposition gives
\[
 \cM_N\cap\mathscr S_\nu\simeq\bC\times(\cM_N\cap\cH_\nu)
\]
by $\exp(\bC N)$-invariance. Since $\cM_N$ is open in $\widecheck{\cM}_N$
by Section~\ref{S:KUtorsor} and smooth by Theorem~\ref{T:NLMHSStructure},
$\cM_N\cap\cH_\nu$ is a locally closed complex submanifold of $\cH_\nu$.
Projection to the second factor in \eqref{E:SchubertSliceProduct}
induces the biholomorphism
\[
 \exp(\bC N)\bs(\cM_N\cap\mathscr S_\nu)
 \xrightarrow{\sim}\cM_N\cap\cH_\nu,\ 
 [F]\longmapsto\exp(-\tau_\nu(F)N)F.
\]
Thus $\cM_N\cap\cH_\nu$ maps biholomorphically onto an open subset
of $\cB(N)$.
The set $V\cap\cT_\nu^0$ is open in
$\{0\}\times(\cM_N\cap\cH_\nu)$, and the projection
$\cB(N)\to\mathcal X_N$ is locally biholomorphic by
Lemma~\ref{L:DescentNilpOrbits}~(2).
Hence, by injectivity of $\pi_\nu$ on $V$ and \eqref{E:SliceStratumGraph},
$\kappa^{-1}$ restricts to a definable biholomorphism on
$V\cap\cT_\nu^j$ for each $j\in\{*,0\}$.
Since $U$ meets no other stratum, this proves (2).

By \eqref{E:BoundaryCoveredBySlices} these charts and the charts on
$\mathcal W_T\cap\mathcal X^\circ$ give the required finite cover of $\mathcal W_T$.
Finally take
\[
 \sH_V=p_{S_\nu}^{-1}(V),\ p_V=p_{S_\nu}|_{\sH_V}:\sH_V\longrightarrow V
\]
for the horn space $\sH_{S_\nu}$ of $S_\nu$. Since $V$ is strongly open in $S_\nu$,
Proposition~\ref{P:HornSpace}~(b) implies that $W\subset V$ is strongly
open if and only if $\sH_W$ is open in $\sH_V$.
Corollary~\ref{C:HornLifts} gives \eqref{E:ChartSequenceLifts}.
\end{proof}

\subsection{Change of atlas}\label{SS:ChartLemmaConsequences}

Finally, we treat the change of atlas on an arbitrary LAC space by proving
that the relation $\sim$ in Definition~\ref{def:definable-LAC}~(3) is transitive.

\begin{lemma}[]\label{L:ChangeOfAtlas}
For $\mathcal R\supset\mathbb R_{\mathrm{an}}$, the relation $\sim$ of
Definition~\ref{def:definable-LAC} is an equivalence relation on the
finite $\mathcal R$-definable atlases of an LAC space $X$.
\end{lemma}
\begin{proof}
It suffices to prove transitivity. Suppose that
$\mathscr A\sim\mathscr B$ and $\mathscr B\sim\mathscr A'$.
For $(U_i,\varphi_i)\in\mathscr A$ and $(U_j,\varphi_j)\in\mathscr A'$,
\[
 \operatorname{Graph}(g_{ij})
 =\bigcup_{(U_k,\varphi_k)\in\mathscr B}
   \operatorname{Graph}(g_{kj}\circ g_{ik}),
\]
where each composition is taken on $\varphi_i(U_i\cap U_k\cap U_j)$.
Thus $g_{ij}$, $V_{ij}$ and $V_{ji}$ are definable.
On the entire overlap $g_{ij}$ is an isomorphism of locally ringed
spaces by Definition~\ref{def:LAC}~(4).

It remains to stratify $V_{ij}$ and $V_{ji}$ into finitely many definable
locally closed complex submanifolds so that $g_{ij}$ maps corresponding
strata biholomorphically, as required by Definition~\ref{def:definable-LAC}~(2).
For the identity maps $g_{ii}$ and $g_{jj}$, take the stratifications
given by the same definition and put
\[
 P_\alpha=V_{ij}\cap V_{ii,\alpha},\ 
 Q_\beta=V_{ji}\cap V_{jj,\beta}.
\]
By Definition~\ref{D:StrongTopology}, $P_\alpha$ and $Q_\beta$ are open
in $V_{ii,\alpha}$ and $V_{jj,\beta}$, respectively.

To match the two partitions, put
\[
 P_{\alpha\beta}=P_\alpha\cap g_{ij}^{-1}(Q_\beta),\ 
 Q_{\alpha\beta}=Q_\beta\cap g_{ji}^{-1}(P_\alpha).
\]
Pulling back the ambient coordinates by the isomorphism $g_{ij}$ and
its inverse shows that $g_{ij}|_{P_\alpha}:P_\alpha\to\Omega_j$ and
$g_{ji}|_{Q_\beta}:Q_\beta\to\Omega_i$ are holomorphic.
Thus $P_{\alpha\beta}$ and $Q_{\alpha\beta}$ are definable locally
closed analytic subsets, and $g_{ij}|_{P_{\alpha\beta}}:
P_{\alpha\beta}\xrightarrow{\sim}Q_{\alpha\beta}$ is an isomorphism
of reduced complex analytic spaces.

To refine $P_{\alpha\beta}$ and $Q_{\alpha\beta}$ into complex
submanifolds, write $\operatorname{Reg}_d Y$ for the regular points of
local complex dimension $d$ in a reduced analytic space $Y$. Put
$\operatorname{Sing}^0 Y=Y$ and let $\operatorname{Sing}^{k+1}Y$ be the
singular locus of $\operatorname{Sing}^k Y$ with its reduced structure.
We obtain the refinements
\[
 \begin{aligned}
 P_\alpha&=\bigsqcup_\beta P_{\alpha\beta}
 =\bigsqcup_{\beta,k,d}\operatorname{Reg}_d(\operatorname{Sing}^k P_{\alpha\beta}),\\
 Q_\beta&=\bigsqcup_\alpha Q_{\alpha\beta}
 =\bigsqcup_{\alpha,k,d}\operatorname{Reg}_d(\operatorname{Sing}^k Q_{\alpha\beta}).
 \end{aligned}
\]
Only finitely many strata are nonempty since the dimension drops at
each step. They are definable by the local graph criterion in the proof
of \cite[Fact~2.6~(ii)]{PS09}. Since isomorphisms of reduced complex
analytic spaces preserve regular loci and local dimension, $g_{ij}$
induces definable biholomorphisms
\[
 \operatorname{Reg}_d(\operatorname{Sing}^k P_{\alpha\beta})
 \xrightarrow[\sim]{\,g_{ij}\,}
 \operatorname{Reg}_d(\operatorname{Sing}^k Q_{\alpha\beta})
\]
for all $\alpha,\beta,k,d$. This proves $\mathscr A\sim\mathscr A'$.
\end{proof}

%% file: sections/sec8-table-of-notation.tex
\section{Table of notation}\label{A:Notation}

\begingroup
\linespread{1}\small
\setlength{\tabcolsep}{4pt}
\renewcommand{\arraystretch}{1}
\newenvironment{KUtable}{%
  \par\noindent
  \begin{tabular*}{\linewidth}{@{\extracolsep{\fill}}lll@{}}
  \hline
  \makebox[.215\linewidth][l]{\textbf{Notation}} &
  \textbf{Meaning} &
  \makebox[.22\linewidth][l]{\textbf{Used in}}\\[2pt]
  \hline
}{%
  \end{tabular*}\par
}
\newcommand{\KUtopic}[1]{%
  \noalign{\vskip 3pt}%
  \multicolumn{3}{@{}l}{\itshape #1}\\[1pt]}
\newcommand{\KUentry}[3]{\(#1\) & #2 & #3\\}

\noindent The last column points to the main definitions and uses of each symbol.
\par\smallskip

\begin{KUtable}
\KUtopic{Definable spaces and charts}
\KUentry{\mathcal R}{Fixed o-minimal expansion of the real field}{Def.~\ref{def:definable-LAC}, \S\ref{SS:HornCriterion}}
\KUentry{\bR_{\mathrm{alg}}}{Real field with semialgebraic sets}{Thm.~\ref{T:BKTmain2}, Prop.~\ref{P:MixedHodgeVarietyDef}}
\KUentry{\bR_{\mathrm{an,exp}}}{Expansion by restricted analytic functions and $\exp$}{Thms.~\ref{T:KUSpaceDef}--\ref{T:KUMapDef}}
\KUentry{\sA,\,\sA\sim\sA'}{An atlas and equivalence of atlases}{Def.~\ref{def:definable-LAC}, \S\ref{SS:ChartLemmaConsequences}}
\KUentry{\varphi_i:U_i\to V_i}{Chart of an LAC space}{Def.~\ref{def:LAC}}
\KUentry{V_i\subset S_i\subset Z_i}{Chart image, constructible set and analytic space}{Def.~\ref{def:LAC}}
\KUentry{\tau_i,\,\mathcal O_{Z_i}\rvert_{V_i}}{Topology and inverse image sheaf on $V_i$}{Def.~\ref{def:LAC}}
\KUentry{V_{ij},\,g_{ij}}{Overlap in chart $i$ and transition to chart $j$}{Def.~\ref{def:LAC}, \S\ref{SS:ChartLemmaConsequences}}
\KUtopic{Hodge structures and period maps}
\KUentry{V_\bZ,\,V_A}{The lattice and its scalar extension to $A$}{\S\ref{SS:HodgeStructures}}
\KUentry{l,\,Q,\,h^{p,q}}{Weight, polarization and Hodge numbers}{\S\ref{SS:HodgeStructures}}
\KUentry{D,\,\check D}{Pure period domain and its compact dual}{\S\ref{SS:HodgeStructures}, \S\ref{S:classicalsiegel}}
\KUentry{G,\,\fg}{Group of isometries of $Q$ and its Lie algebra}{\S\ref{SS:HodgeStructures}}
\KUentry{\bfG,\,G}{Algebraic isometry group and its real points}{\S\ref{S:sec04}}
\KUentry{\Gamma}{Neat arithmetic group in the main theorems}{\S\ref{SS:KUSetting}}
\KUentry{W,\,F,\,\operatorname{Gr}_m^W}{Weight and Hodge filtrations and graded piece}{\S\ref{SS:HodgeStructures}}
\KUentry{I^{p,q}_{(F,W)},\,Y_{(W,F)}}{Deligne bigrading and its grading element}{Defs.~\ref{D:DeligneSplitting}--\ref{D:MHSGradingElement}}
\KUentry{Q_m}{Polarization on the weight-$m$ graded piece}{Def.~\ref{D:GradedPolarizedMHS}}
\KUentry{B,\,\olB,\,B^{\leq 1}}{Base, compactification and extension locus}{\S\ref{SS:KUSetting}, \eqref{E:KUextenddiagram}}
\KUentry{\cV_\bZ,\,\cF,\,\nabla}{Local system, Hodge filtration and connection}{\S\ref{SS:PeriodMaps}}
\KUentry{\rho,\,T_j,\,N_j}{Monodromy, local operators and $N_j=\log T_j$}{\S\ref{SS:PeriodMaps}}
\KUentry{\Phi,\,\widetilde\Phi,\,\Phi^{\mathrm{KU}}}{Period map, lift and Kato--Usui extension}{\eqref{periodmapgeneralform}, \eqref{E:KUextenddiagram}}
\KUentry{\psi,\,\theta}{Untwisted lift and nilpotent orbit map}{Thm.~\ref{T:SchmidNilpotentOrbit}}
\KUtopic{Nilpotent orbits and fans}
\KUentry{\s,\,\overline\s,\,\s_\bC}{Relatively open cone, closure and complex span}{Def.~\ref{D:NilpotentOrbit}, \S\ref{S:KUmainthms}}
\KUentry{W(\s),\,W(N)[-l]}{Monodromy filtration and its shift to weight $l$}{Thm.~\ref{T:NilpotentOrbitLMHS}}
\KUentry{P_{l+j},\,Q_j^{\mathrm{prim}}}{Primitive part and its form $Q(u,N^jv)$}{Def.~\ref{D:NpolarizedLMHS}}
\KUentry{Y,\,Y_0}{Shifted grading $Y_{(W,F)}-l\tId$ and its value at $F_0$}{\S\ref{SS:HodgeStructures}, \S\ref{S:StrOpenConstr}}
\KUentry{(\s;F),\,(\s;Z)}{Orbit with chosen flag $F$ or with $Z=\exp(\s_\bC)F$}{Def.~\ref{D:NilpotentOrbit}, \eqref{defspaceofnilpotentorbits}}
\KUentry{N,\,(N;F)}{Generator of a ray and orbit based at $F$}{\S\ref{S:KUtorsor}, \S\ref{SS:Adaptive}}
\KUentry{\cM_\s,\,\cB(\s)}{Polarization locus and its $\exp(\s_\bC)$-quotient}{\S\ref{S:KUmainthms}}
\KUentry{\cM_N,\,\cB(N)}{Polarization locus and orbit space for $\bR_{>0}N$}{\S\ref{SS:LMHSDomain}, \S\ref{SS:OrbitQuotient}}
\KUentry{\cM_{N,\bR},\,\cB_\bR(N)}{Real-split flags and orbits containing such flags}{\S\ref{S:KUmainthms}, Lem.~\ref{L:DescentNilpOrbits}}
\KUentry{\Sigma,\,\Xi}{General fan and fan of rays with the zero cone}{Def.~\ref{D:KUfan}, \S\ref{SS:KUSetting}}
\KUentry{D_\Sigma,\,D_\s,\,D_N}{Orbit spaces for a fan, a cone and a ray}{\eqref{defspaceofnilpotentorbits}, \S\ref{S:KUtorsor}}
\KUentry{\Gamma(\s),\,\Gamma_\s}{Monoid $\Gamma\cap\exp(\overline\s)$ and its group completion}{\S\ref{S:KUmainthms}}
\KUentry{\Gamma_N}{Cyclic group $\Gamma\cap\exp(\bR N)=\exp(\bZ N)$}{\S\ref{S:KUtorsor}}
\KUentry{\Gamma\bs D_\Xi}{Kato--Usui space for the chosen fan}{\eqref{E:KUStrata}, Thm.~\ref{T:KUSpaceDef}}
\KUentry{\mathcal X^\circ,\,\mathcal X_N}{Open stratum and boundary stratum for $N$}{\eqref{E:KUStrata}, \S\ref{SS:DefKUSpace}}
\hline
\end{KUtable}

\clearpage
\centerline{\textsc{Table of notation} \textit{(continued)}}
\smallskip
\begin{KUtable}
\KUtopic{Logarithmic period torsors}
\KUentry{\mathrm{toric}_\s,\,\mathrm{torus}_\s}{Toric variety and its dense torus}{\S\ref{S:KUtorsor}}
\KUentry{\s(q),\,\log_\s q}{Face at $q$ and a logarithmic lift of $q$}{\S\ref{S:KUtorsor}, \eqref{E:PeriodTorsorMap}}
\KUentry{\widecheck{E}_\s,\,\widetilde{E}_\s,\,E_\s}{Ambient space, horizontal locus and torsor}{\eqref{E:KUPeriodTorsorsE}, Prop.~\ref{P:KUTorsor}}
\KUentry{\Theta_\s,\,\iota_\s}{Torsor projection and local map to $\Gamma\bs D_\Sigma$}{\eqref{E:PeriodTorsorMap}, \S\ref{S:KUtorsor}}
\KUentry{q,\,z,\,y(q)}{Toric coordinate $q=e^{2\pi\bi z}$ and height $\operatorname{Im}z$}{\eqref{E:1dimtorsormap}, \S\ref{S:StrOpenConstr}}
\KUentry{\widecheck{\cM}_N}{Flags satisfying $NF^p\subset F^{p-1}$ for all $p$}{\S\ref{S:KUtorsor}, Ex.~\ref{E:KUDepthOne}}
\KUentry{\widecheck{E}_N,\,\widetilde{E}_N,\,E_N}{Ambient space, horizontal locus and torsor for $N$}{\S\ref{S:KUtorsor}, Ex.~\ref{E:KUDepthOne}}
\KUentry{E_N^*,\,E_N^0}{Parts of $E_N$ over $q\ne0$ and $q=0$}{\eqref{E:KUPeriodTorsorOneDim}}
\KUentry{\Theta_N,\,\iota_N}{Torsor projection and local map for a ray}{\eqref{E:1dimtorsormap}, \eqref{E:DistinguishedImage}}
\KUtopic{Siegel sets and mixed Hodge domains}
\KUentry{(P,A,K)}{Parabolic, split torus and maximal compact}{Def.~\ref{D:Siegelset}, Def.~\ref{D:AdaptiveSiegel}}
\KUentry{U,\,M}{Unipotent and reductive factors in $P=UMA$}{\S\ref{S:classicalsiegel}}
\KUentry{\Delta,\,A_t}{Simple roots and region $\chi(a)>t$ for $\chi\in\Delta$}{Def.~\ref{D:Siegelset}}
\KUentry{\fS=\Omega A_tK}{Siegel set with relatively compact factor $\Omega$}{Def.~\ref{D:Siegelset}}
\KUentry{\varphi,\,K_\varphi}{Point of $D$ and its associated maximal compact}{\S\ref{S:classicalsiegel}, Lem.~\ref{L:ChangeBasePoint}}
\KUentry{\mathcal F=C\cdot\fS\cdot\varphi}{Fundamental set in $D$ for $\Gamma$}{\S\ref{S:classicalsiegel}, Thm.~\ref{T:BKTmain2}}
\KUentry{\mathfrak H^n_{c,t}}{Product of vertical strips in the upper half-plane}{\eqref{E:PeriodMapStrip}, Prop.~\ref{P:BBKTmixedLocal}}
\KUentry{\cM,\,\cM_\bR,\,\bG}{Mixed domain, split locus and group fixing $W,Q_m$}{\S\ref{SS:SplitRetractions}, Lem.~\ref{L:CompareBBKT}}
\KUentry{\Lambda^{-1,-1}_{(F,W)}}{Endomorphisms lowering both Deligne indices}{\S\ref{SS:SplitRetractions}}
\KUentry{\d,\,r_\d(F)=\widehat F}{Deligne operator and real-split filtration}{Prop.~\ref{P:DeltaSplitting}, Lem.~\ref{L:OrbitNormalization}}
\KUentry{\z,\,r_{\mathrm{Sch}}(F)=\widetilde F}{Lie polynomial correction and Schmid's splitting}{Prop.~\ref{P:SchmidRealSplitting}, \eqref{E:SchubertSplittingWeights}}
\KUentry{F_\infty}{Reduced limit of $\exp(\bi yN)F$ as $y\to\infty$}{Rem.~\ref{R:SchmidSplittingRemarks}}
\KUentry{(\bfP,X_{\bfP}),\,\cD^+}{Mixed Hodge datum and connected domain}{\S\ref{S:generalizedsiegel}}
\KUentry{\bfU,\,\bfL_0,\,\pi_{\mathrm{gr}}}{Unipotent radical, Levi lift and quotient map}{\S\ref{S:generalizedsiegel}}
\KUentry{\cD^+_{\mathrm{quot}},\,\cD^+_{\mathrm{gr}}}{Pure domain of graded flags and its chosen lift}{\S\ref{S:generalizedsiegel}}
\KUentry{\fL^{\mathrm{quot}},\,\fL,\,\fF}{Levi fundamental set, lift and product $\Omega_U\fL$}{\eqref{E:FundSetMixPerDomain}, Prop.~\ref{P:MixedHodgeVarietyDef}}
\KUtopic{The boundary domain and its fundamental sets}
\KUentry{\cC,\,\cC_\bR,\,F_0}{Component of $\cM_N$, split locus and split base flag}{Thm.~\ref{T:NLMHSStructure}}
\KUentry{\cZ(N),\,\cU(N)}{Centralizer of $N$ and its unipotent radical}{Thm.~\ref{T:NLMHSStructure}, \S\ref{S:sec04}}
\KUentry{\cL(N),\,\pi_N}{Reductive quotient of $\cZ(N)$ and projection}{\S\ref{SS:LMHSDomain}, Lem.~\ref{L:RsplitFundSet}}
\KUentry{\cL(N)_{F_0}}{Real Levi subgroup $\cZ(N)_\bR\cap\cZ(Y_0)$}{\S\ref{SS:LMHSDomain}, \S\ref{SS:SchubertSlices}}
\KUentry{\Gamma_{\cZ(N)},\,\Gamma_\cC}{Arithmetic group in $\cZ(N)$ and stabilizer of $\cC$}{\S\ref{SS:LMHSDomain}, \eqref{E:KUStrata}}
\KUentry{\Gamma_\cC^+,\,\Gamma_{\cU(N)}}{$\Gamma_\cC\cap\cZ(N)_\bR^\circ$ and $\Gamma_{\cZ(N)}\cap\cU(N)_\bQ$}{\S\ref{SS:LMHSDomain}}
\KUentry{\Omega_N}{Bounded fundamental set in $\cU(N)_\bR$}{\eqref{E:FundSetNLMHS}, \S\ref{SS:ProofPropDefLACCharts}}
\KUentry{\fS_{N,i}^{\mathrm{quot}},\,\fL_N^{\mathrm{quot}}}{Siegel sets in the quotient and their union}{\S\ref{SS:LMHSDomain}}
\KUentry{\fS_{N,i},\,\fL_N,\,s_N}{Lifted pieces, their union and their number}{\eqref{E:FundSetNLMHS}, Lem.~\ref{L:RsplitFundSet}}
\KUentry{\fF_N=\Omega_N\fL_N}{Product giving the fundamental set $\fF_N\cdot F_0$}{\eqref{E:FundSetNLMHS}, Cor.~\ref{P:LMHSHodgeVarietyDef}}
\KUentry{E_\cC,\,\cE_N}{$E_\cC=\fF_N\cdot F_0$ on $\cC_\bR$ and $\cE_N=\bigcup_\cC E_\cC$}{Cor.~\ref{P:LMHSHodgeVarietyDef}, Lem.~\ref{L:DescentNilpOrbits}}
\KUentry{\widetilde{\cZ}(N),\,\mu}{Group scaling $N$ and $Q$ by $\mu^{-1}$ and $\mu^l$}{\S\ref{SS:LMHSDomain}, Lem.~\ref{L:CompareBBKT}}
\KUentry{\bfP,\,X_{N,\cC}}{Group $\widetilde{\cZ}(N)^\circ$ and conjugacy class of $h_{F_0}$}{Cor.~\ref{P:LMHSHodgeVarietyDef}}
\KUentry{\bfA,\,\phi:\bfP\to\bfP'}{Subgroup $\exp(\mathbb G_a N)$ and quotient by it}{\eqref{E:QuotientHodgeData}, Lem.~\ref{L:DescentNilpOrbits}}
\KUentry{\pi,\,r_{\cB}}{Map $\cM_N\to\cB(N)$ and retraction onto $\cB_\bR(N)$}{Lem.~\ref{L:DescentNilpOrbits}}
\KUentry{j}{Map forgetting the $N$-polarization}{Lem.~\ref{L:CompareBBKT}, Thm.~\ref{T:KUSpaceDef}}
\hline
\end{KUtable}

\clearpage
\centerline{\textsc{Table of notation} \textit{(continued)}}
\smallskip
\begin{KUtable}
\KUtopic{Distinguished neighborhoods and their images}
\KUentry{(N,Y_0,N^+),\,\varphi_0}{Real $\fsl_2$-triple and base point $\exp(\bi N)F_0$}{\S\ref{S:StrOpenConstr}, Lem.~\ref{L:SchubertSliceBound}}
\KUentry{P_W,\,U_W,\,L_{W,0}}{Stabilizer of $W$, unipotent radical and Levi lift}{\eqref{E:LeviDecompF0}, Lem.~\ref{L:RsplitFundSet}}
\KUentry{\pi_W,\,L_W}{Projection from $P_W$ and its reductive quotient}{\S\ref{SS:Adaptive}, Lem.~\ref{L:RsplitFundSet}}
\KUentry{(P_0,A_0,K_0)}{Siegel triple adapted to $(N;F_0)$}{Def.~\ref{D:AdaptiveSiegel}, \S\ref{S:StrOpenConstr}}
\KUentry{\fS_0^\pm,\,\Omega^\pm,\,t_\pm}{Siegel pair, bounded factors and thresholds}{\eqref{E:SiegelPair}, \S\ref{SS:UniformEstimate}}
\KUentry{(\fS\cdot\varphi_0)^{\mathrm{asy}}}{Flags with $e^{\bi yN}F\in\fS\varphi_0$ for all large $y$}{\eqref{E:AsySiegelSet}, Prop.~\ref{P:ZeroSliceImage}}
\KUentry{\cA_{N,F_0}}{Boundary flags of $T$ inside $\cM_N$}{\eqref{E:BoundaryStrataNBH}, \S\ref{SS:ProofStrongOpenness}}
\KUentry{T=T(0;N,F_0)}{Distinguished neighborhood of $(0,F_0)$ in $E_N$}{Def.~\ref{D:strongnbh}, Thm.~\ref{T:SiegelPropertyStrongNBH}}
\KUentry{T^*,\,T^0,\,\pi_2}{Open and boundary parts of $T$ and $E_N^0\to\cM_N$}{\eqref{E:OpenStrataNBH}--\eqref{E:FullNBH}, Thm.~\ref{T:SiegelPropertyStrongNBH}}
\KUentry{\pi_T,\,\cW_T}{Map $(\iota_N\circ\Theta_N)\rvert_T$ and its image}{\eqref{E:DistinguishedImage}, Prop.~\ref{P:DefLACCharts}}
\KUentry{\kappa:U\to V}{Chart on the Kato--Usui space}{Prop.~\ref{P:DefLACCharts}, \S\ref{SS:ProofPropDefLACCharts}}
\KUentry{\widehat V,\,p_V}{Auxiliary space and map for convergent lifts}{\eqref{E:ChartSequenceLifts}, Cor.~\ref{C:HornLifts}}
\KUentry{G_E,\,G,\,p}{Restricted graph, full graph and $p_V\times p_W$}{Lem.~\ref{L:GraphExtension}, \eqref{E:GraphClosure}}
\KUtopic{Uniform estimates}
\KUentry{\Pi(F),\,d(F,F')}{Flag projectors and the distance they induce}{\S\ref{SS:UniformEstimate}, \S\ref{SS:ProofStrongOpenness}}
\KUentry{F_*,\,K,\,c y^{-d_0}}{Reference flag, compact neighborhood and radius}{Lem.~\ref{L:UniformSiegelEstimate}, \eqref{E:UniformSiegelEstimate}}
\KUentry{Y(F),\,p(F),\,s(y)}{Grading of $\widetilde F$, parabolic factor and $y^{-Y_0/2}$}{Lem.~\ref{L:OrbitNormalization}, \eqref{E:UniformSplitOrbit}}
\KUentry{r(F,y),\,t}{Normalized nilpotent orbit and $t=y^{-1/2}$}{\eqref{E:ExactNonsplitNormalization}, Lem.~\ref{L:OrbitNormalization}}
\KUentry{\sigma(F),\,\eta(F)}{Splitting of $W$ and $\log(\exp(\bi\d)\exp(-\z))$}{Lem.~\ref{L:OrbitNormalization}}
\KUentry{u,\,a,\,m,\,k}{Horospherical factors of the moving orbit}{\eqref{E:NormalizedSchmidCoordinates}, Lem.~\ref{L:UniformHorosphericalLimits}}
\KUentry{Z_y,\,\rho(y)}{Excluded flags and distance to $K$ capped at $1$}{Lem.~\ref{L:UniformSiegelEstimate}}
\KUtopic{Strong topology and the chart lemma}
\KUentry{(Z,q,B),\,A}{Depth-one model with $A=Z\cap\{q=0\}$}{Defs.~\ref{D:DepthOne}--\ref{D:DefinableDepthOne}}
\KUentry{S,\,S^*,\,S^0}{Model space $(Z\setminus A)\cup B$ and its two parts}{Def.~\ref{D:DepthOne}, Ex.~\ref{E:KUDepthOne}}
\KUentry{d_A,\,d_B}{Euclidean distances to $A$ and $B$}{\S\ref{SS:ProofStrongOpenness}, Prop.~\ref{P:HornCriterion}}
\KUentry{w(x),\,H_\a(b,\e)}{Height of $x$ and horn at $b$ with threshold $\a$}{Def.~\ref{D:HornAtPoint}, \eqref{E:HornProjection}}
\KUentry{\sH_S,\,p_S}{Horn space and projection onto $S$}{Def.~\ref{D:HornSpace}, Prop.~\ref{P:HornSpace}}
\KUentry{\sH_V,\,p_V}{Preimage of $V$ and restriction of $p_S$}{Def.~\ref{D:HornSpace}, Cor.~\ref{C:HornLifts}}
\KUentry{(\cT,R),\,R^j}{Pre-quotient and relation on $\cT^j$ for $j=*,0$}{Def.~\ref{D:PreQuotient}, Lem.~\ref{L:PreQuotientBasic}}
\KUentry{U^0,\,U}{$R$-injective open set in $\cT^0$ and its extension}{Lem.~\ref{L:Thickening}}
\KUentry{h,\,D_h}{Proper function and pairs of lifts ordered by $h$}{Lem.~\ref{L:Thickening}}
\KUtopic{Schubert slices}
\KUentry{\mathscr S_\nu,\,\tau_\nu,\,\cH_\nu}{Open cell, translation coordinate and zero slice}{Def.~\ref{D:SchubertSlice}, \eqref{E:SchubertSliceProduct}}
\KUentry{L,\,\mathcal K_{\mathrm{gr}}}{Connected complex centralizer and orbit $L\cdot F_0$}{Lem.~\ref{L:SchubertSliceBound}}
\KUentry{\lambda_{\mathrm{gr}}}{Cocharacter acting by $t^{r-s}$ on $I^{r,s}_{(F_0,W)}$}{Lem.~\ref{L:SchubertSliceBound}}
\KUentry{\operatorname{Gr}F,\,F_L}{Graded flag and its lift using $F_0$}{\S\ref{S:generalizedsiegel}, Lem.~\ref{L:SchubertSliceBound}}
\KUentry{K_\nu}{Open patch of $\mathcal K_{\mathrm{gr}}$ with $\overline{K_\nu}\subset\mathscr S_\nu$}{Lem.~\ref{L:SchubertSliceBound}}
\KUentry{\lambda_\nu,\,\mathfrak f_\nu^\perp,\,\ell_+}{Cell coordinates, target and linear form for $\tau_\nu$}{Lem.~\ref{L:SchubertSliceBound}, \eqref{E:TauDifferential}}
\KUentry{a_t,\,C(\Omega)}{Contraction $t^{-Y_0}$ and bound on $\lvert\operatorname{Re}\tau_\nu\rvert$}{Lem.~\ref{L:SchubertSliceBound}}
\KUentry{D_\nu,\,r_\nu}{Region $\lvert\operatorname{Re}\tau_\nu\rvert<c$ in $T$ and slice retraction}{\eqref{E:SliceDomain}, \S\ref{SS:ProofPropDefLACCharts}}
\KUentry{Z_\nu,\,S_\nu,\,\cT_\nu}{Ambient slice, model in it and $r_\nu(D_\nu)$}{\S\ref{SS:ProofPropDefLACCharts}, \eqref{E:BoundaryCoveredBySlices}}
\KUentry{\pi_\nu,\,R_\nu}{Map from $\cT_\nu$ to $\cW_T$ and its fiber relation}{\eqref{E:SliceStratumGraph}, \S\ref{SS:ProofPropDefLACCharts}}
\hline
\end{KUtable}
\endgroup